\documentclass{amsart}
\usepackage[margin = 1in]{geometry}

\usepackage{setspace}
\usepackage{amsmath,amsthm,amssymb,mathrsfs,color,enumerate,accents,amsfonts,bbold,adjustbox,etoolbox,changepage,bbm,adjustbox,witharrows,microtype}
\usepackage{theoremref}

\usepackage{pgfplots}
\pgfplotsset{compat=1.15}
\usepgfplotslibrary{fillbetween} 
\usepackage{tikz-cd}
\usepackage{tikz}
\usetikzlibrary{tqft,knots,decorations.markings,arrows,external,hobby,positioning,decorations.pathreplacing}

\tikzset{arr/.style={->,>={Stealth[scale=1]}}}

\usepackage{graphicx,xcolor,transparent}
\graphicspath{./Pictures/}

\usepackage{hyperref}
\hypersetup{
    colorlinks=true, 
    linktoc=all,     
    linkcolor=blue,  
}

\newtheorem{thm}{Theorem}[section]
\newtheorem*{thm*}{Theorem}
\newtheorem{cor}{Corollary}[section]
\newtheorem{lem}{Lemma}[section]
\newtheorem{prop}{Proposition}[section]

\theoremstyle{definition}
\newtheorem{dff}{Definition}[section]
\newtheorem{xmp}{Example}[section]
\newtheorem{rmk}{Remark}

\newcommand{\mbb}[1]{\mathbb{#1}}
\newcommand{\mcal}[1]{\mathcal{#1}}

\newcommand{\Id}{\mathrm{Id}}

\definecolor{darkgreen}{RGB}{26,190,26}

\title[Invariants of flat 2-bundles over 4-manifolds]{Invariants of flat 2-bundles over 4-manifolds from Involutory Hopf crossed-module (co)algebras}
\author{Nicolas Bridges}
\address{Department of Mathematics and Statistics \\ Utah State University}
\email{nicolas.a.bridges@gmail.com}

\date{\today}

\begin{document}

\begin{abstract}
    We give invariants of closed connected oriented smooth 4-manifolds equipped with a pointed flat principal crossed-module-bundle (a pointed flat principal 2-bundle). We present the 4-manifold as a trisection diagram and define an algorithm to compute the fundamental crossed module of the manifold to combinatorially present the bundle. We use the structure of a Hopf crossed-module-triplet of involutory Hopf crossed-module-coalgebras. This invariant generalizes known trisection invariants and we show that the construction can distinguish different 2-bundles.
\end{abstract}

\maketitle

\tableofcontents

\section{Introduction}
\label{Introduction_Sec}
Since the 1990s, Hopf algebras have proven to be deeply connected to 3-manifolds via quantum invariants. These invariants were first constructed from the representation theory of quantum groups using surgery link presentations of 3-manifolds by Reshetikhin and Turaev \cite{RT} and using triangulations of 3-manifolds by Turaev and Viro \cite{TV}. Another fundamental family of quantum invariants was introduced by Kuperberg using Heegaard diagrams for 3-manifolds \cite{Kup91,kuperberg1997non}. Kuperberg's invariant is closely related to the Turaev-Viro quantum invariant from triangulations. 

These quantum invariants can be generalized by introducing a gauge group $G$. The quantum invariants defined via this generalization lie in the field of homotopy quantum field theory introduced by Turaev \cite{TuraevHQFT1,TuraevHQFT2}, which gives quantum invariants of 3-manifolds with flat principal $G$-bundles. Kuperberg invariants were generalized by Virelizier using Hopf group-coalgebras \cite{V_Ginvariants}.

Another generalization of these invariants is through dimension. The Kuperberg invariants generalizes to an invariant of 4-manifolds presented as trisection diagrams and using Hopf triplets (a tuple of three Hopf algebras and compatible pairings) \cite{CCC22}. This ``CCC'' invariant was generalized by the author and his collaborator to include a gauge group $G$ \cite{BridgesHopfGCoalgebras}, utilizing the algebraic structure of a Hopf $G$-triplet, generalizing that of a Hopf triplet. Hopf triplets and Hopf $G$-triplets strictly generalize the Kuperberg framework for 3-manifolds as well, yielding 3-manifold invariants by restricting to two of the three Hopf algebras in the tuple. 

In higher gauge theory, a group $G$ is replaced by a crossed module, which describes strict 2-groups, categorifying ordinary principal bundles. A crossed module $\chi$ has a classifying space $B\chi$ which gives a bijection from homotopy classes of maps from a CW complex $X$ to $B\chi$ and equivalence classes of maps from the fundamental crossed module $\Pi_2(X,X^1)$ to $\chi$. The fundamental crossed module includes the data of the first two homotopy groups of the space $X$. 

Extending the CCC invariant to an invariant of 4-manifolds with a map to $B\chi$ relies on extending the notion of a trisection diagram to one colored by the crossed module $\chi$. This $\chi$-colored trisection diagram should represent the data of a map $\Pi_2(X,X^1)\to \chi$. To achieve this, we present an algorithm to obtain a presentation of the fundamental crossed module from only the data of the trisection diagram. Additionally, to extend this invariant we extend the notion of a Hopf $G$-triplet to a Hopf $\chi$-triplet using the structure of a Hopf $\chi$-coalgebra introduced by S\"ozer and Virelizier in \cite{vir2023crossedmodulescoalgebras}. 

Our main results (Theorems \ref{thm:diagraminvariant} and \ref{thm:flatbundleinvariance}) define an invariant of $\chi$-colored trisection diagrams and establishes that this invariant extends to an invariant of homotopy classes of maps from a 4-manifold $X$ to $\chi$, and thus it defines an invariant of flat principal $\chi$-bundles over 4-manifolds. We give examples that this invariant is non-trivial and distinguishes bundles. Additionally, we show that the restriction of a Hopf $\chi$-triplet defines an invariant of flat principal $\chi$-bundles over 3-manifolds, recovering the recently defined invariant by S\"ozer and Virelizier \cite{sozer2026quantum}. 

This paper is organized as follows. In Section \ref{sec:topology} we review crossed modules and their classifying spaces. Additionally we recall trisection diagrams. In Sections \ref{sec:FundCrossedModulePresentation} and \ref{sec:ColoredTrisectionDiagrams} we present an algorithm to compute a presentation of the fundamental crossed modules of a 4-manifolds presented as a trisection diagram and use it to define crossed-module-colored trisection diagrams. Section \ref{sec:HopfCrossedModuleCoalgebras} reviews Hopf $\chi$-coalgebras and defines Hopf $\chi$-triplets and Section \ref{sec:ColoredDiagramInvariants} defines an invariant of $\chi$-colored trisection diagrams from Hopf $\chi$-triplets. In Section \ref{sec:Homotopy2TypeInvariant} we show that this invariant defines an invariant of flat principal $\chi$-bundles over 4-manifolds and in Section \ref{sec:3man} we give invariants of flat bundles over 3-manifolds and relate them to \cite{sozer2026quantum}. Finally, Section \ref{sec:Examples} is dedicated to examples and proving this invariant distinguishes bundles.

~

\noindent\textbf{Version 1 AI Disclosure.} AI was not used to construct any arguments in this paper.

\noindent\textbf{Version 2 AI Discolosure.} Claude Opus 5.5 and Fable 5.2 were used to correct several mathematical errors in Section 3, particularly the discussion on whiskers for the relations in the fundamental crossed module and the proof of Theorem 3.4. The author takes full responsibility for the presented arguments.

\section{Crossed modules and homotopy 2-types}
\label{sec:topology}

\subsection{Crossed modules and classifying spaces}

The fundamental algebraic object in this paper is that of a \emph{crossed module}. These algebraic structures have classifying spaces which satisfy a similar classification property to classifying spaces of groups. More precisely, flat principal group bundles are in bijection with maps from the fundamental group, whereas ``flat principal crossed module bundles'' are in bijection with maps from the \emph{fundamental crossed module}, which includes the data of $\pi_2$ as well.

\begin{dff}
    A \emph{crossed module} is a group homomorphism $\chi:E\to G$ together with an action of $G$ on $E$ such that for each $g\in G$, $e,f\in E$, \[\chi({}^ge) = g\chi(e)g^{-1}, \quad \text{and} \quad {}^{\chi(e)}f = efe^{-1}\]

    A \emph{morphism} from a crossed module $\chi:E\to G$ to another crossed module $\chi':E'\to G'$ is a pair $(\psi:E\to E', \phi:G\to G')$ of group homomorphisms satisfying \[\chi'(\psi(e)) = \phi(\chi(e)) \quad \text{and}\quad \psi({}^ge) = {}^{\phi(g)}\psi(e)\] for all elements $e\in E$, $g\in G$. We say a morphism of crossed modules is an \emph{isomorphism} if each of $\psi$ and $\phi$ is an isomorphism. In this case, we call $\chi$ and $\chi'$, \emph{isomorphic}.

    A \emph{homotopy} of morphisms $(\psi,\phi),(\widetilde{\psi},\widetilde{\phi}):(\chi:E\to G)\to (\chi':E'\to G')$ of crossed modules is a map $H:G\to E'$ satisfying:
    \begin{itemize}
        \item $H(gh) = H(g) ({}^{\widetilde{\phi}(g)}H(h))$
        \item $\phi(g) = \chi'(H(g))\widetilde{\phi}(g)$
        \item $\psi(e) = H(\chi(e))\widetilde{\psi}(e)$
    \end{itemize}
\end{dff}

\begin{xmp}
    Let $(M,N,*)$ be a pointed pair of topological spaces. Then $\pi_1(N,*)$ acts on $\pi_2(M,N,*)$ by automorphisms and the homotopy boundary map $\partial:\pi_2(M,N,*)\to \pi_1(N,*)$ is a crossed module. This construction is due to Whitehead.

    In particular, when $M$ is a CW-complex, and $N = M^1$ is the 1-skeleton of $M$, then this crossed module is denoted $\Pi_2(M,M^1)$ and is called the \emph{fundamental crossed module} of $M$.
\end{xmp}

Any crossed module $\chi$ (crossed \emph{complex} in general) has a classifying space $B\chi$ which satisfies the following classification property due to Brown and Higgins:

\begin{thm}[\cite{brownclassifyingcrossedmodules}]\label{thm:classifycrossedmodules}
    If $X$ is a reduced CW-complex, i.e. it has a single 0-cell, with 1-skeleton $X^1$ then there is a natural bijection of homotopy classes \[ [(X,x),(B\chi,*)] \to [\Pi_2(X,X^1), \chi]\]
\end{thm}

When $X$ is reduced, this classifying space $B\chi$ is a connected reduced CW-complex with the following properties (see \cite{brownclassifyingcrossedmodules}): 
\begin{enumerate}
    \item The homotopy groups of $B\chi$ are given by \[\pi_1(B\chi) = \mathrm{coker}(\chi),\quad \pi_2(B\chi) = \mathrm{ker}(\chi),\quad \pi_k(B\chi) = 0 \text{ for }k\geq 3\]
    \item $B\chi$ has a canonical reduced subcomplex $BG$ which is a classifying space of the group $G$, contains all 1-cells of $B\chi$, and satisfies \[\Pi_2(B\chi,BG) = \chi\]
    \item For $X$ a reduced CW-complex and $\Pi = \Pi_2(X,X^1)$ its fundamental crossed module. Then there is a map $X\to B\Pi$ inducing isomorphisms on $\pi_1$ and $\pi_2$.
\end{enumerate}

We will call a triple $(X,x,f)$ consisting of a pointed manifold $(X,x)$ together with a pointed homotopy class of continuous maps $f\in [(X,x),(B_\chi,*)]$ a \emph{pointed $\chi$-manifold}.

Two pointed $\chi$-manifolds $(X,x,f)$ and $(X',x',f')$ are \emph{equivalent} if there is a pointed orientation-preserving diffeomorphism $d:X\to X'$ such that $f'd = f$.

Due to Whitehead (\cite{WhiteheadCombHomII}), the fundamental crossed module $\Pi_2(X,X^1)$ also arises as the quotient of a free crossed module.

\begin{dff}[\cite{WhiteheadCombHomII,knottedsurfacefundamentalcrossedmodule}]
    Let $S$ be a finite set and let $G$ be a group. The \emph{free crossed module} $\mcal{F}(\partial_0:S\to G)$ on a map $\partial_0:S\to G$ is given by $\widetilde{\partial_0}:E\to G$, where $E$ is the quotient of the free group on the set of pairs $(g,s)$, where $g\in G$, $s\in S$, by the relations \[(g,s)(h,t)(g,s)^{-1} = (g\partial_0(s)g^{-1}h, t)\] for each $g,h\in G, s,t\in S$. Then $\widetilde{\partial_0}(g,s) = g\partial_0(s)g^{-1}$ and the action of $G$ on $E$ is given by ${}^g(h,s) = (gh,s)$ for $g,h\in G$, $s\in S$.

    The free crossed module enjoys a universal property which we will need: Let $\phi:G\to G'$ be a homomorphism and let $\chi:E'\to G'$ be a crossed module. Consider a map $\psi_0:S\to E'$ such that $\chi \circ \psi_0 = \phi\circ \partial_0$. There exists a unique group homomorphism $\psi:E\to E'$ extending $\psi_0$ so that $(\phi,\psi)$ is a morphism of crossed modules.

    If $R=\{r_1,\dots ,r_m\}$ is a set of 2-relations, i.e. elements of $E$ such that $\widetilde{\partial_0}(r_i) = 1$ for each $i$, then we may take the quotient of the free crossed module $\mcal F(\partial_0:S\to G)$ by taking the quotient of $E$ by the normal subgroup generated by elements of the form ${}^g r_i$, where $g\in G$. Then there is an induced action of $G$ on the quotient and an induced boundary map. We denote this quotient crossed module by \[\mcal U(\partial_0:S\to G ; r_1,\dots, r_m)\]
\end{dff}

\begin{xmp}\label{xmp:fundcrossedmodule}
The fundamental crossed module of a reduced CW-complex $X$ may also be described as follows (cf. \cite{whitehead1941adding, WhiteheadCombHomII, knottedsurfacefundamentalcrossedmodule}). Suppose $X^2$ is constructed from $X^1$ by attaching the 2-cells $\{e^2_1,\dots, e^2_n\}$. Suppose $X^3$ is constructed from $X^2$ by attaching the 3-cells $\{e^3_1,\dots, e^3_m\}$. Consider the boundary map $\partial_2:\{e^2_1,\dots ,e^2_n\}\to \pi_1(X^1,*)$. Then we may form the free crossed module $\mcal F(\partial_2)$. Then $\mcal F(\partial_2)$ is isomorphic to the crossed module $\Pi_2(X^2,X^1) = \partial:\pi_2(X^2,X^1,*)\to \pi_1(X^1,*)$. Since $\partial(e^3_i) = 1$ for all $i$, we may take the quotient $\mcal U(\partial_2; e^3_1,\dots, e^3_m)$. Then $\Pi_2(X,X^1,*) \cong \mcal U(\partial_2; e^3_1,\dots, e^3_m)$.
\end{xmp}

\subsection{Trisection diagrams}

We will work in the smooth category of manifolds. First, let's review Heegaard diagrams

\begin{dff}
    A (genus $g$) \emph{Heegaard diagram} is a triple $(\Sigma,\alpha,\beta)$, where $\Sigma$ is a closed connected oriented surface of genus $g$, and $\alpha = \{\alpha_1,\dots ,\alpha_g\}$ and $\beta = \{\beta_1,\dots ,\beta_g\}$ are two sets of $g$ simple closed curves embedded in $\Sigma$ such that:
    \begin{itemize}
        \item $\alpha_i\cap \alpha_j = \emptyset$ if $i\neq j$;
        \item $\beta_i \cap \beta_j = \emptyset$ if $i \neq j$;
        \item For any $\alpha_i$, $\beta_j$, their intersection is transversal;
        \item The surface with boundary $\Sigma \setminus \alpha$ and $\Sigma \setminus \beta$ are each homeomorphic to a 2-sphere with $2g$ boundary components.
    \end{itemize}
\end{dff}

A Heegaard diagram defines a closed connected oriented 3-manifold in the following way. Take $\Sigma \times [0,1]$ and attach 2-handles $D^2 \times D^1$ along each $\alpha\times \{0\}$ and 2-handles along each $\beta\times \{1\}$. Then the boundary of this manifold is a number of spheres, which may be filled in with 3-balls $D^3$. Any closed connected oriented 3-manifold may be obtained in this manner from a Heegaard diagram.

Given a 3-manifold $M$, a self-indexing Morse function $f:M\to \mbb R$ defines a Heegaard diagram with surface $\Sigma = f^{-1}(3/2)$.

For $A$, $B$ oriented manifolds with connected boundary, the \emph{boundary sum} of $A$ and $B$, denoted $A\natural B$ is the oriented manifold obtained by gluing $A$ to $B$ via an orientation-reversing diffeomorphism $\phi$ of two codimension-zero balls of the boundaries of $A$ and $B$. Note that $A\natural B$ is well-defined up to orientation-preserving diffeomorphism and $\partial(A\natural B) = \partial A \# \partial B$ (cf. \cite{gompf}).

Define a 3-manifold with boundary $Y_g \cong \natural^g(S^1\times D^2)$ and a 4-manifold with boundary $Z_k \cong \natural^k(S^1\times D^3)$.

\begin{dff}
    A $(g,k)$ \emph{trisection} of a closed 4-manifold $X$ is a decomposition $X = X_1\cup X_2\cup X_3$ such that
    \begin{enumerate}
        \item $X_i\cong Z_{k}$ for $i =1,2,3$
        \item $H_{ij}:= X_i\cap X_j \cong Y_g$ for $i\neq j\in \{1,2,3\}$
        \item $\Sigma:= X_1\cap X_2\cap X_3\cong \Sigma_g$, the surface of genus $g$.
    \end{enumerate}

    The pieces $X_1$, $X_2$, and $X_3$ are called the \emph{sectors} of the trisection, and $\Sigma$ is called the \emph{trisection surface}. The \emph{genus} of the trisection is that of $\Sigma$.
\end{dff}

\begin{dff}
    A $(g,k)$ \emph{trisection diagram} is a tuple $(\Sigma,\alpha,\beta,\kappa)$ where $\Sigma$ is a closed surface of genus $g$ and $\alpha = \{\alpha_i\}$, $\beta = \{\beta_i\}$, and $\kappa = \{\kappa_i\}$ are finite sets of simple closed curves in $\Sigma$ such that
    \begin{enumerate}
        \item All curves from a single set are disjoint, i.e. $\alpha_i\cap \alpha_j$ is nonempty if and only if $i = j$ for example.
        \item There exist no points $p\in \Sigma$ which are triple points with respect to the curve sets.
        \item Each triple $(\Sigma,\alpha,\beta)$, $(\Sigma,\beta,\kappa)$, and $(\Sigma,\kappa,\alpha)$ forms a Heegaard diagram for $\#^{k}S^1\times S^2$.
    \end{enumerate}

    If additionally the curves $\{\alpha_i\}$, $\{\beta_i\}$ and $\{\kappa_i\}$ are endowed with an orientation and a base point different from any crossing, then $T$ is called an \emph{oriented pointed} trisection diagram.

    We will denote by $||T||$ the \emph{length} of the trisection diagram $T$, defined by the total number of crossings among the trisection curves.
\end{dff}

We similarly will refer to a Heegaard diagram which is endowed with arbitrary orientations and base points by an \emph{oriented pointed} Heegaard diagram. Similarly, for a Heegaard diagram $D$, we refer to total number of crossings among the Heegaard curves by the \emph{length} $||D||$ of $D$.

Each trisection diagram $T$ yields a well-defined trisected closed, connected, oriented 4-manifold $X(T)$, and vice-versa, any closed, connected, oriented 4-manifold admits a trisection and trisection diagram.

We say that two trisection diagrams are \emph{(oriented) diffeomorphic} if there is an oriented diffeomorphism of the underlying surfaces which intertwines the curve sets. We can also define the \emph{connect sum} $T\# T'$ of two trisection diagrams $T$ and $T'$ as the connected sum of the underlying surfaces via a disk disjoint from any curve sets.

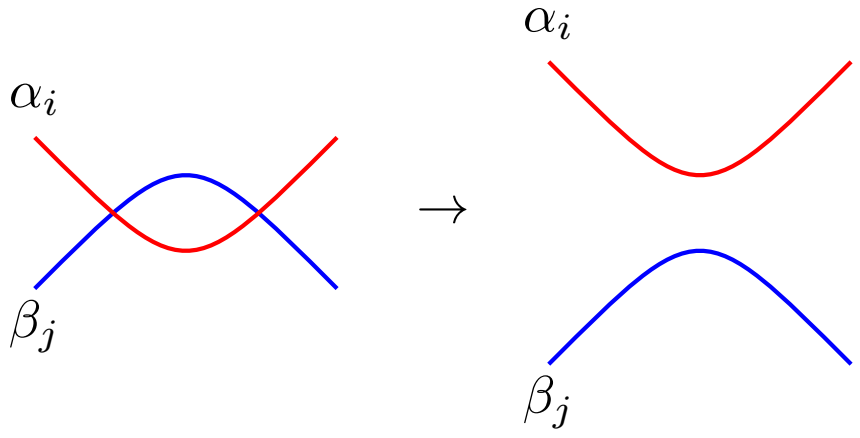
\begin{figure}
\centering
\begin{tikzpicture}
            \node at (0,0.75) {$\alpha_i$};
            \node at (0,-0.75) {$\beta_j$};
            \draw[blue,thick] (0,-0.5) .. controls +(1,1) and +(-1,1) .. (2,-0.5);
            \draw[red,thick] (0,0.5) .. controls +(1,-1) and +(-1,-1) .. (2,0.5);
            \node at (2.7,0) {$\rightarrow$};
            \begin{scope}[shift = {(3.4,0)}]
                \node at (0,1.25) {$\alpha_i$};
            \node at (0,-1.25) {$\beta_j$};
                \draw[blue, thick] (0,-1) .. controls +(1,1) and +(-1,1) .. (2,-1);
                \draw[ red, thick] (0,1) .. controls +(1,-1) and +(-1,-1) .. (2,1);
            \end{scope}
        \end{tikzpicture}
\caption{A two-point move between an $\alpha$ and $\beta$ curve.}
\label{fig:twopointmove}
\end{figure}

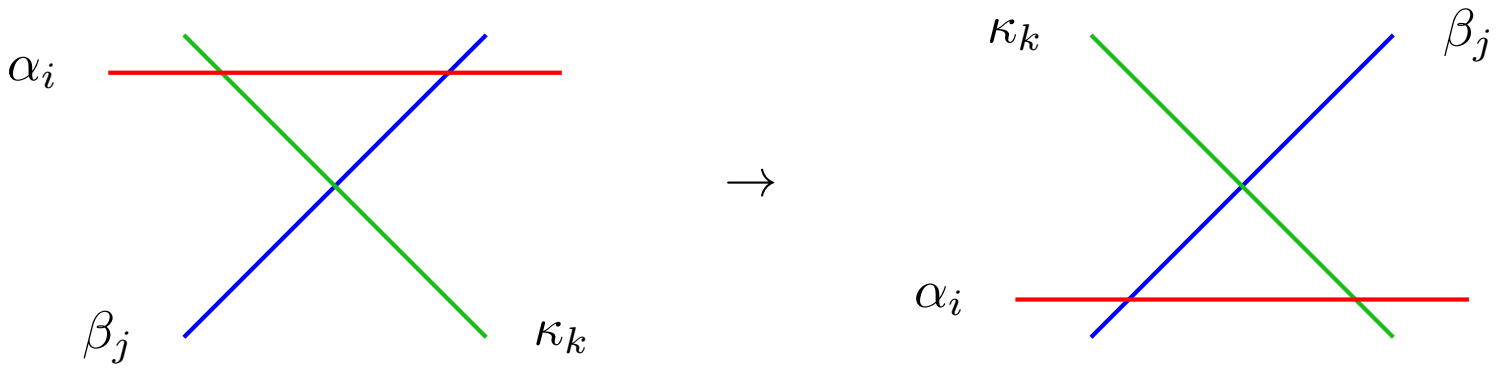
\begin{figure}
\centering
\begin{tikzpicture}
        \node at (-2,0.75) {$\alpha_i$};
        \node at (-1.5,-1) {$\beta_j$};
        \node at (1.5,-1) {$\kappa_k$};
        \draw[blue, thick] (-1,-1) -- (1,1);
        \draw[darkgreen, thick] (1,-1) -- (-1,1);
        \draw[red, thick] (-1.5,0.75) -- (1.5,0.75);
        \node at (2.75,0) {$\rightarrow$};
        \begin{scope}[shift = {(6,0)}]
        \node at (-2,-0.75) {$\alpha_i$};
        \node at (1.5,1) {$\beta_j$};
        \node at (-1.5,1) {$\kappa_k$};
        \draw[blue, thick] (-1,-1) -- (1,1);
        \draw[darkgreen, thick] (1,-1) -- (-1,1);
        \draw[red, thick] (-1.5,-0.75) -- (1.5,-0.75);
        \end{scope}
    \end{tikzpicture}
    \caption{A three-point move}
    \label{fig:threepointmove}
\end{figure}

We define the \emph{trisection moves} on an oriented pointed trisection diagram $T$:
\begin{enumerate}[{Move} 1:]
    \item (Surface Diffeomorphism) Performing an orientation-preserving diffeomorphism of one surface into the other, intertwining the curve sets.
    \item (Orientation Reversal) Flipping the orientation of a curve.
    \item (Base Point Change) Moving the base point of a trisection curve across a crossing in the direction of the curve's orientation.
    \item (Circle Slides) Given two distinct $\alpha$ curves $\alpha_0$ and $\alpha_1$ along with an arc $\gamma$ connected $\alpha_0$ to $\alpha_1$, one may alter $T$ to a new trisection $T'$ by replacing $\alpha_0$ by the handle slide $\alpha_0\#_\gamma \alpha_1$ of $\alpha_0$ over $\alpha_1$ via $\gamma$. Here $\alpha_0 \#_\gamma \alpha_1$ is defined as follows: Let $U\subset \Sigma$ be a ribbon neighborhood of $\alpha_0\cup \gamma \cup \alpha_1$. The boundary $\partial U$ then decomposes into three closed curves: a normal push-off of $\alpha_0$, a normal push-off of $\alpha_1$, and a third piece, which is precisely the handle-slide $\alpha_0\#_\gamma \alpha_1$. We may similarly perform handle slides for $\beta$ and $\kappa$ curves.
    \item (Stabilization) A stabilization $T'$ of $T$ is the trisection diagram given by the connect sum $T\#T_{\mathrm{st}}$ where $T_{\mathrm{st}}$ is the genus 3 stabilized sphere trisection.
    \item (Destabilization) For a trisection $T$ which is diffeomorphic to $T\cong T'\# T_{\mathrm{st}}$, a destabilization is just the summand $T'$.
    \item (Two-Point Move) A two-point move occurs when two curves from different curve sets are slid past each other along a disk in the surface. (See Figure \ref{fig:twopointmove}).
    \item (Three-Point Move) A three-point move occurs when a curve is slid past a crossing formed by the intersection of two curves in the other curve sets along a disk in the surface. (See Figure \ref{fig:threepointmove}).
\end{enumerate}

\begin{figure}
    \centering
    \begin{tikzpicture}
        \draw[closed, thick] (0,0) to[curve through = {(1,-1) .. (2,-0.5) .. (3,-1) .. (4,-0.5) .. (5,-1) .. (6,0) .. (5,1) .. (4,0.5) .. (3,1) .. (2,0.5) .. (1,1)}] (0,0);
        \draw[thick] (0.85,0) ellipse (0.25 and 0.4); 
        \draw[thick] (3,0) ellipse (0.25 and 0.4); 
        \draw[thick] (5.15,0) ellipse (0.25 and 0.4);
        \draw[blue, thick] (0.75,-0.375) arc(90:270:0.2 and 0.32);
        \draw[blue, thick, dashed] (0.75,-0.375) arc(90:-90:0.2 and 0.32);
        \draw[darkgreen, thick] (1,-0.375) arc(90:270:0.2 and 0.32);
        \draw[darkgreen, thick, dashed] (1,-0.375) arc(90:-90:0.2 and 0.32);
        \draw[darkgreen, thick] (2.9,-0.375) arc(90:270:0.2 and 0.31);
        \draw[darkgreen, thick, dashed] (2.9,-0.375) arc(90:-90:0.2 and 0.31);
        \draw[red, thick] (3.15,-0.375) arc(90:270:0.2 and 0.3);
        \draw[red, thick, dashed] (3.15,-0.375) arc(90:-90:0.2 and 0.3);
        \draw[red, thick] (5.05,-0.375) arc(90:270:0.2 and 0.32);
        \draw[red, thick, dashed] (5.05,-0.375) arc(90:-90:0.2 and 0.32);
        \draw[blue, thick] (5.3,-0.375) arc(90:270:0.2 and 0.32);
        \draw[blue, thick, dashed] (5.3,-0.375) arc(90:-90:0.2 and 0.32);
        \draw[red, thick] (0.85,0) ellipse (0.55 and 0.7); 
        \draw[blue, thick] (3,0) ellipse (0.55 and 0.7); 
        \draw[darkgreen, thick] (5.15,0) ellipse (0.55 and 0.7);
    \end{tikzpicture}
    \caption{$T_{\mathrm{st}}$}
    \label{fig:stabilize_diagram}
\end{figure}

\begin{thm}[\cite{GK16}]\label{kirbygay_thm}
    Any two trisection diagrams $T$ and $T'$ of a closed, connected, oriented 4-manifold $X$ are oriented diffeomorphic after a finite series of trisection moves are applied to $T$.
\end{thm}

\begin{thm}[\cite{GK16}]\label{thm:trisectiondiff_iff_4mandiff}
    Two closed connected oriented 4-manifolds are oriented diffeomorphic if and only if they admit oriented diffeomorphic trisection diagrams.
\end{thm}

\section{A presentation for the fundamental crossed module from a trisection diagram}
\label{sec:FundCrossedModulePresentation}

\subsection{Handlebody decompositions from trisection diagrams}

There is currently no algorithm to obtain a presentation for the fundamental crossed module of a 4-manifold given only a trisection diagram. Due to the result by Laudenbach and Poenaru (\cite{laudenbach1972note}), in principle the 3-handle attachments can be obtained from the data. In this section we give such an algorithm.

\begin{prop}\label{prop:trisectiontohandlebody}
    If $T = (\Sigma, \alpha,\beta,\kappa)$ is a $(g,k)$ trisection diagram, then $T$ determines a handlebody decomposition of the 4-manifold $X(T)$ obtained from $T$ with a single 0-handle, $k$ 1-handles, $g$ 2-handles, $2k$ 3-handles, and a single 4-handle.
\end{prop} 

\begin{proof}
    First, let $T = (\Sigma,\alpha,\beta,\kappa)$ be a $(g,k)$ trisection diagram. Then $(\Sigma,\alpha,\beta)$ forms a Heegaard diagram for $\#^k (S^1\times S^2)$. Consider $\kappa$ as a link in this 3-manifold and perform integral surgery where the framing is determined by the blackboard framing of $\kappa$ in $\Sigma$. We claim the result of the surgery is $\#^{2k}(S^1\times S^2)$.

    To see this, denote by $H_\alpha$, $H_\beta$, and $H_\kappa$ the handlebodies defined by $\alpha$, $\beta$, and $\kappa$, respectively in the trisected manifold $X(T)$ considered as attaching 3-dimensional 2-handles to a thickened surface $\Sigma$. Then $H_\alpha\cup H_\beta \cong \#^k (S^1\times S^2)$ is a Heegaard splitting, and the triple intersection is $\Sigma$. Let $X_{\alpha\beta}$ be the 4-dimensional 1-handlebody with boundary $H_\alpha\cup H_\beta$ and consider $X_{\alpha\beta}\cup (H_{\kappa}-D^3)\times [0,1]$, shown diagrammatically in Figure \ref{fig:thickenedkappa}, where $D^3$ denotes the 3-handle in $H_\kappa$. Then $X_{\alpha\beta}\cup (H_\kappa -D^3)\times [0,1]$ has boundary \[\partial (X_{\alpha\beta}\cup (H_\kappa -D^3)\times [0,1] ) =  \partial X_{\alpha\beta} \cup (H_\kappa - D^3)\times \{0\} \cup (H_\kappa - D^3)\times \{1\}\] each copy of $H_\kappa - D^3$ corresponding to the top boundary of the red rectangle in Figure \ref{fig:thickenedkappa} and the other corresponding to the bottom boundary. Each $H_\kappa - D^3$ is a union of 2-handles, each attaching to $\Sigma\times [0,1]$ via $\Sigma \times \{0\}$ and $\Sigma\times \{1\}$, respectively. Now, $H_\alpha$ and $H_\beta$ are similarly built from $\Sigma\times [0,1]$ by attaching 2-handles to $\Sigma \times \{0\}$ and $\Sigma \times \{1\}$, respectively. Thus, \[\partial (X_{\alpha\beta}\cup (H_\kappa -D^3)\times [0,1] ) = (H_\alpha \cup (H_\kappa - D^3)\times \{0\}) \cup (H_\beta\cup (H_\kappa - D^3)\times \{1\})\] Adding back in $D^3\times [0,1]$ corresponds to taking the connected sum of these two to obtain \[(H_\alpha \cup H_\kappa\times \{0\} ) \# (H_\beta\cup H_\kappa\times \{1\}) \cong \#^{2k}(S^1\times S^2)\] Since this entire process corresponds to attaching 4-dimensional 2-handles to $X_{\alpha\beta}$ along $\kappa$, we have our first claim.

    \begin{figure}
        \centering
        \begin{tikzpicture}
            \filldraw[red] (0,0) -- (120:0.28) -- (2.98,0.25) -- (2.98,-0.25) -- (-120:0.28) -- cycle;
            \draw[thick] (0,0) circle (3cm);
            \draw[fill=black] (0,0) circle (0.05cm);
            \node[left] at (0,0) {$\Sigma$};
            \draw[thick] (0,0) --coordinate[pos = 0.5] (alpha) ++(120:3);
            \draw[thick] (0,0) --coordinate[pos = 0.5] (beta) ++(-120:3);
            \draw[thick] (0,0) -- ++(0:3);
            \node[left] at (alpha) {$H_\alpha$};
            \node[left] at (beta) {$H_\beta$};
            \node at (1.5,0.5) {$H_\kappa\times [0,1]$};
            \node at (-2,0) {$X_{\alpha\beta}$};
        \end{tikzpicture}
        \caption{$X_{\alpha\beta}$ and the thickened handlebody $H_\kappa$ shown}
        \label{fig:thickenedkappa}
    \end{figure}
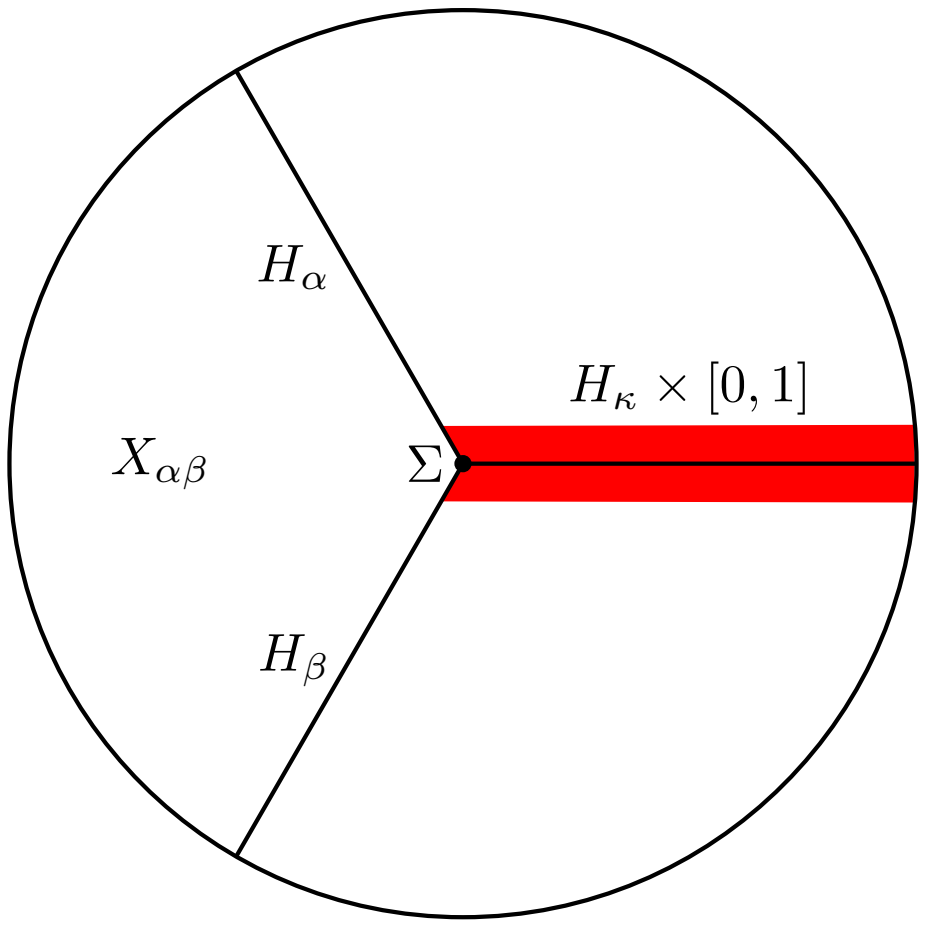

    The trisection diagram $T$ then determines a handlebody decomposition of a 4-manifold $X$ with a single 0-handle, $k$ 1-handles, $g$ 2-handles, $2k$ 3-handles, and a single 4-handle (cf. \cite{meier2016heegaardkirby}). It remains to show that $X$ is diffeomorphic to $X(T)$, the 4-manifold defined by the trisection diagram $T$. Well, the $k$ 1-handles are formed from the 4-dimensional 1-handlebody $X_{\alpha\beta}$, and the $g$ 2-handles attach along the $\kappa$ curves. The complement of $X_{\alpha\beta}\cup (H_\kappa-D^3)\times [0,1]$ is the boundary sum of two 4-dimensional 1-handlebodies whose boundary is the connected sum of $H_\alpha\cup H_\kappa$ and $H_\beta\cup H_\kappa$, respectively. This complement can be thought of as an upside-down union of a 4-handle and $2k$ many 3-handles. The 3-handles attach to the boundary of $X_{\alpha\beta} \cup (H_\kappa-D^3) \times [0,1] \cong \#^{2k} (S^1\times S^2)$.
    
    The boundary 3-manifold obtained by attaching these $g$ 2-handles results in a connected sum of copies of $S^1\times S^2$, and there is a unique way to build a smooth 4-manifold by attaching 3- and 4-handles up to diffeomorphism. Thus proving the result.
\end{proof}

We now focus our attention to giving a presentation of the fundamental crossed module $\Pi_2(X^2,X^1)$ of the 2-skeleton of a 4-manifold $X$ presented from the data of a trisection diagram. The overall strategy will be to use the above proposition to obtain a description of the 1- and 2-handles from a general trisection diagram. Then by the discussion in Example \ref{xmp:fundcrossedmodule}, $\Pi_2(X^2,X^1)$ will be generated by the 2-handle attachments.

Let $T = (\Sigma,\alpha,\beta,\kappa)$ be an oriented pointed $(g,k)$ trisection diagram and let $X$ be the closed connected oriented 4-manifold obtained from $T$. Fix a base point $x$ in $\Sigma$ away from the curve sets.

We also fix a prescription for a positive crossing with each curve. This is (mostly) arbitrary, only changing pre-fixed data. We will use the prescription that for any pair of $\alpha_i$, $\beta_j$, $\kappa_k$ with intersection $p$, $(\mathrm{d}_p(\alpha_i), \mathrm{d}_p(\beta_j))$, $(\mathrm{d}_p(\alpha_i),\mathrm{d}_p(\kappa_k))$, and $(\mathrm{d}_p(\kappa_k), \mathrm{d}_p(\beta_j))$ each form an ordered basis for the tangent space $T_p\Sigma$, where $\mathrm{d}_p\gamma$ is the tangent vector at a point $p$ in the direction of $\gamma$. If this basis is agrees with the orientation of $\Sigma$, we call the crossing positive, otherwise, we call the crossing negative. Pictorially, the following crossings are positive when the plane is given the standard orientation:

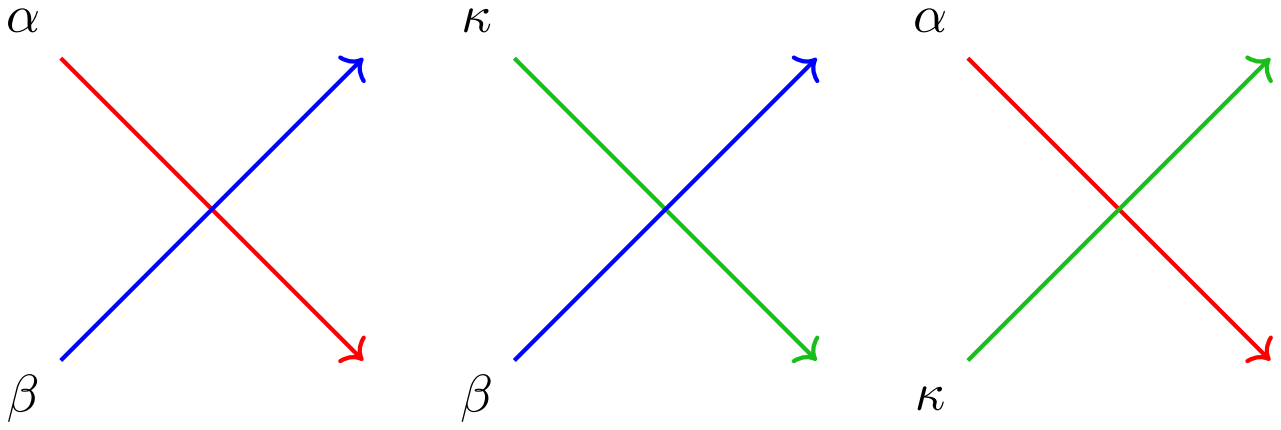
\begin{center}
    \begin{tikzpicture}
        \draw[red,thick, ->] (-1,1) -- (1,-1);
        \draw[blue,thick, ->] (-1,-1) -- (1,1);
        \node at (-1.25,-1.25) {$\beta$};
        \node at (-1.25,1.25) {$\alpha$};
        \draw[darkgreen,thick, ->] (2,1) -- (4,-1);
        \draw[blue,thick, ->] (2,-1) -- (4,1);
        \node at (1.75,-1.25) {$\beta$};
        \node at (1.75,1.25) {$\kappa$};
        \draw[red,thick, ->] (5,1) -- (7,-1);
        \draw[darkgreen,thick, ->] (5,-1) -- (7,1);
        \node at (4.75,-1.25) {$\kappa$};
        \node at (4.75,1.25) {$\alpha$};
    \end{tikzpicture}
\end{center}

\subsection{The 1-handles}\label{subsec:1handles}

From the proof of Proposition \ref{prop:trisectiontohandlebody}, the 1-handlebody of $X$ is determined by the Heegaard diagram $(\Sigma,\alpha,\beta)$. 

Consider the alphabet $A = \{\alpha_1,\alpha_1^{-1},\dots ,\alpha_g,\alpha_g^{-1}\}$. Denote by $w_i^\beta$ the word on $\alpha$ given by $x_1\cdots x_{n_i}$, where $x_j$ corresponds to the $j$th crossing of an $\alpha$ curve encountered by traversing $\beta_i$ from its base point in the direction defined by its orientation. If this crossing is with $\alpha_k$, then define $x_j = \alpha_k^{\eta_k}$, where $\eta_k = 1$ if the crossing is positive, and $\eta_k = -1$ if the crossing is negative.

For any group $G$, consider a set map $A\to G$. If $a_i$ is the image of $\alpha_i$ in $G$, then $a_i^{-1}$ is the image of $\alpha_i^{-1}$. Denote by $w_i^\beta(a_1,\dots ,a_g)$ the element of $G$ given by replacing each letter of $w_i^{\beta}$ with its image in $G$ and taking the product in $G$ (if it is defined). For example, if $w_i^{\beta} = \alpha_1\alpha_2^{-1}$, the corresponding element of $G$ is $w_i^{\beta}(a_1,\dots ,a_g) = a_1a_2^{-1}$.

Then \[\pi_1(X^1,x) \cong \langle \alpha_1,\dots ,\alpha_g ~|~ w_1^\beta(\alpha_1,\dots \alpha_g) = 1,\dots ,w_g^\beta(\alpha_1,\dots ,\alpha_g)=1\rangle\] is a group isomorphism. We remark that the generators are technically the curves geometrically dual to the $\alpha$ curves, but, by an abuse of notation, we use $\alpha_i$ to denote by the Heegaard diagram curve and its geometric dual when the context is clear.
 
 Note that if $T$ is a $(g,k)$ trisection diagram, then $\pi_1(X^1,x)$ is equivalent to $\mbb Z^{*k}$, the free product of $k$-copies of $\mbb Z$.

\subsection{The 2-handles}\label{subsec:2handles}

As above, the 2-handle attaching maps are given by the $\kappa$ circles. Let $U_i$ be the 2-handle $D^2\times D^2$ with attaching sphere $\kappa_i$. Then $U_i$ deformation retracts onto a disk $D(\kappa_i)$ with $\kappa_i = \partial D(\kappa_i)$. For each $i$, choose a path $\gamma_i$ in $\Sigma\setminus \alpha$ from $x$ to the base point $c^\kappa_i$ of $\kappa_i$. This is possible since $\Sigma\setminus\alpha$ is connected. Let $D^\kappa_i\in \pi_2(X^2,X^1,x)$ be the class of the core of $U_i$, oriented by $\kappa_i$ and whiskered by $\gamma_i$. Two such choices of $\gamma_i$ differ by a loop in $\Sigma\setminus\alpha$, which is trivial in $\pi_1(X^1,x)$, so $D^\kappa_i$ does not depend on the choice. The boundary map $\partial_2:\{D^\kappa_1,\dots D^\kappa_g\}\to \pi_1(X^1,x)$ is then as follows. Define $w_i^\kappa$ as the word on the alphabet $A$ as above given by $x_1\cdots x_{n_i}$, where $x_j$ corresponds to the $j$th crossing of an $\alpha$ curve encountered by traversing $\kappa_i$ from its base point in the direction defined by its orientation. If this crossing is with $\alpha_k$, then define $x_j = \alpha_k^{\eta_k}$, where $\eta_k = 1$ if the crossing is positive, and $\eta_k = -1$ if the crossing is negative. Then $\partial_2(D^\kappa_i) = w^\kappa_i$. From Example \ref{xmp:fundcrossedmodule}, $\Pi_2(X^2,X^1)$ is equivalent to the free crossed module $\mcal U(\partial_2)$ induced by $\partial_2$.

\subsection{The 3-handles}\label{subsec:3handles}

\begin{figure}
    \centering
    \begin{tikzpicture}
        \draw[darkgreen, thick] (0,0) ellipse (1.5cm and 2cm);
        \draw[red, thick] (-0.5,0) -- (-2.5,0);
        \draw[red, thick] (-0.5,0.15) -- (-2.5,0.15);
        \draw[red, thick] (-0.5,-0.15) -- (-2.5,-0.15);
        \draw[blue, thick] (0.5,0) -- (2.5,0);
        \draw[blue, thick] (0.5,0.15) -- (2.5,0.15);
        \draw[blue, thick] (0.5,-0.15) -- (2.5,-0.15);
        \node at (1.5,-1.75) {$K$};
        \node at (-2,0.5) {$\alpha$};
        \node at (2,0.5) {$\beta$};
        \node at (4,0) {$\xrightarrow{\text{Surgery along }K}$};
    \begin{scope}[shift = {(8,0)}]
        \draw[blue, thick] (0,0) ellipse (1.5cm and 2cm);
        \draw[red, thick] (-0.5,0) -- (-2.5,0);
        \draw[red, thick] (-0.5,0.15) -- (-2.5,0.15);
        \draw[red, thick] (-0.5,-0.15) -- (-2.5,-0.15);
        \draw[blue, thick] (0.5,0) -- (1,0);
        \draw[blue, thick] (0.5,0.15) -- (1,0.15);
        \draw[blue, thick] (0.5,-0.15) -- (1,-0.15);
        \draw[blue, thick] (2,0) -- (2.5,0);
        \draw[blue, thick] (2,0.15) -- (2.5,0.15);
        \draw[blue, thick] (2,-0.15) -- (2.5,-0.15);
        \draw[draw=black, fill=lightgray] (1,0) circle (0.25);
        \draw[draw=black, fill=lightgray] (2,0) circle (0.25);
        \draw[red, thick] (2,0) circle (0.25);
        \node at (1.5,-1.75) {$K_{\beta}$};
        \node at (-2,0.5) {$\alpha$};
        \node at (0.75,0.5) {$\beta$};
        \node at (2,0.5) {$K_\alpha$};
        \end{scope}
    \end{tikzpicture}
    \caption{A Heegaard Diagram for the surgery manifold $M(K)$}
    \label{fig:SurgeryHeegaardDiagram}
\end{figure}
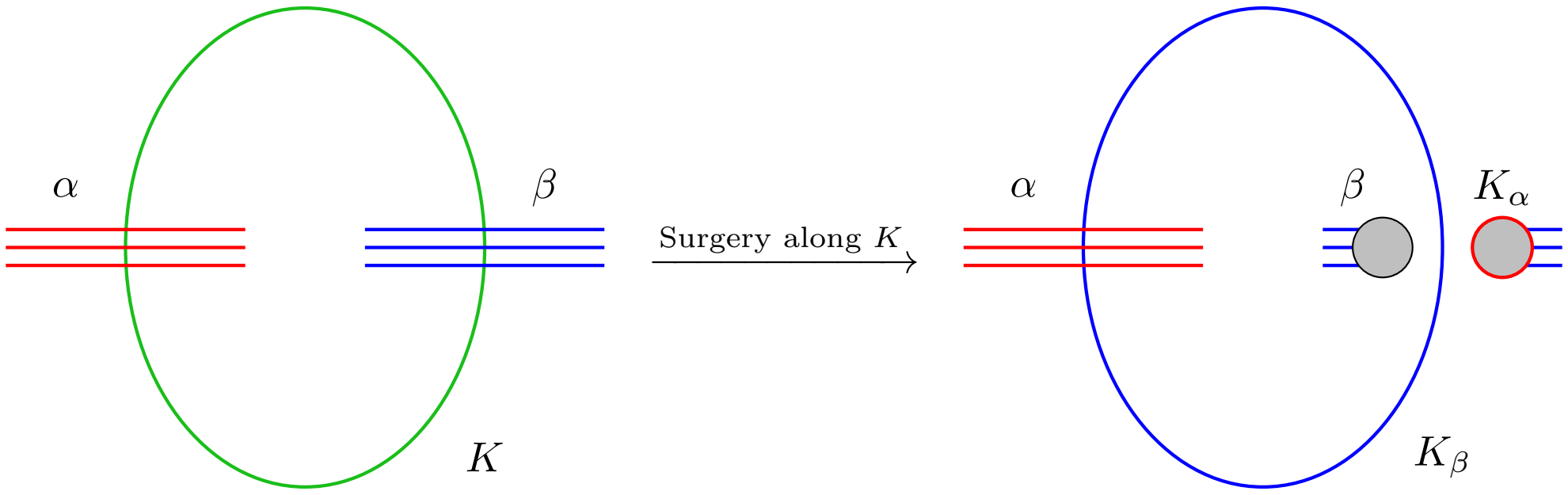

To obtain a presentation for the fundamental crossed module $\Pi_2(X,X^1)$, one needs the data of the attaching spheres of 3-handles. We know from the discussion on a handle decomposition that these spheres are embedded in the 3-manifold obtained by surgery on $H_{\alpha}\cup H_{\beta}$ along $\kappa$ treated as a framed link. In \cite{bridges3manifold}, the authors describe an algorithm to obtain a Heegaard diagram for a surgered 3-manifold from a Heegaard diagram with an embedded link:

\begin{thm}[\cite{bridges3manifold}]\label{thm:surgerydiagram}
    Let $K$ be a framed knot embedded in a 3-manifold $M$. Let $E=(\Sigma,\alpha,\beta,K)$ be a Heegaard-Link diagram (cf. \cite[Definition 3.0.2]{bridges3manifold}) for the pair $(M,K)$ such that the blackboard framing of $K$ in $\Sigma$ agrees with its endowed framing. Then there exists a genus $g(\Sigma)+1$ Heegaard diagram for the 3-manifold $M(K)$ obtained by surgery of $M$ along $K$ which is obtained from $E$ in the following way (see Figure \ref{fig:SurgeryHeegaardDiagram}):
    \begin{enumerate}[1)]
        \item Perform an isotopy of the curve sets $\alpha$ and $\beta$ so that there is a separation of $K$ into two curves $K_1$ and $K_2$ with $|\alpha\cap K_1| = 0$ and $|\beta\cap K_2| = 0$. 
        \item Choose a tubular neighborhood $N$ of $K_1$ in $\Sigma$ and label the components of $N\setminus K_1$ $N'$ and $N''$. Remove two open disks away from $\beta$ from both $N'$ and $N''$.
        \item Attach $I\times S^1$ to $\Sigma$ by identifying the two boundaries with the two boundaries introduced in the previous step.
        \item Add a new circle $K_{\alpha}$ to $\alpha$ and $K_{\beta}$ to $\beta$ such that $K_\beta$ replaces the knot $K$, and $K_\alpha$ is the belt of the attached $I\times S^1$.
        \item Reroute the $\beta$ curves which intersected $K$ across the attached $I\times S^1$ so that it does not traverse the meridian.
    \end{enumerate}
\end{thm}

By the proof of Proposition \ref{prop:trisectiontohandlebody}, the resulting Heegaard diagram after performing surgery is a potentially non-standard Heegaard diagram for $\#^{2k} S^1\times S^2$. Thus we can use a standard result in \cite{harer1986handlebody} which states:

\begin{thm}[{\cite[Theorem 4.1]{harer1986handlebody}}]\label{thm:homology3handles}
    Let $f_i:S^2\to M$, $i = 0,1$ be two smooth embeddings of $S^2$ in $M = \#^r S^1\times S^2$. Suppose $f_0$ and $f_1$ are freely homotopic. Then $f_0$ and $f_1$ are isotopic. Hence when one attaches $r$ 3-handles and a single 4-handle to close $X^2$, where $\partial X^2 \cong \#^r S^1\times S^2$, it is only necessary to insure that the attaching 2-spheres form a basis for $H_2(\partial X^2)$.
\end{thm}

By Theorem \ref{thm:surgerydiagram}, from a trisection diagram $(\Sigma,\alpha,\beta,\kappa)$ for the 4-manifold $X$, we can obtain a Heegaard diagram $(\Sigma',\alpha',\beta')$ for the boundary $\partial X^2 \cong \#^{2k}S^1\times S^2$ of the 2-handlebody defined by the diagram. Additionally, assume that for $i = 1,\dots ,g$, $\alpha_i'$ (resp. $\beta_i'$) came from $\alpha_i$ (resp. $\beta_i$), and for $i = g+1, \dots ,2g$, $\alpha_i'$ and $\beta_i'$ came from $\kappa_{i-g}$. Orient all curves as induced by their orientation coming from the trisection diagram, and endow them with arbitrary base points.

By Theorem \ref{thm:homology3handles}, we need to find embeddings of spheres in $\partial X^2$ which form a basis for $H_2(\partial X^2)$. In fact, we can always find a complete set of these essential spheres presented as Haken spheres, i.e. spheres which intersect the Heegaard surface in a simple closed curve. We call the curves defining these spheres \emph{reducing curves}, and they uniquely determine the Haken sphere up to isotopy. If we have a set of reducing curves whose Haken spheres form a basis for $H_2(\partial X^2)$, then we call this set a \emph{complete set} of reducing curves. Additionally, we can assume the the spheres intersect the belt circles of the 2-handles transversally, and moreover, that the attaching sphere intersected with the 2-handles is a disjoint union of disks, each of which is parallel to the core of the corresponding 2-handle.

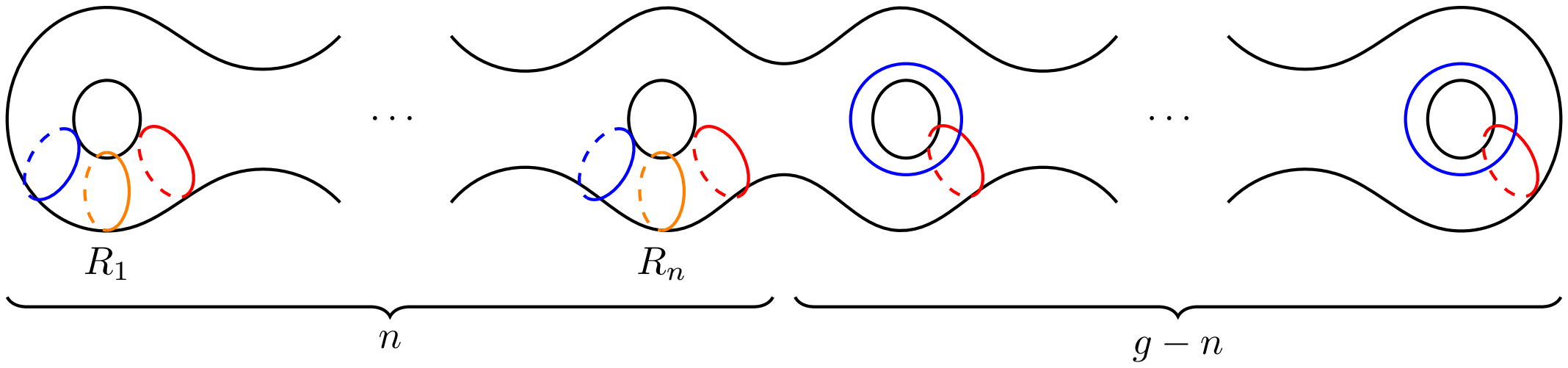
\begin{figure}
        \centering
        \begin{tikzpicture}
            \draw[thick] (3,0.75) to[curve through = {(2,0.5) .. (1,1) .. (0,0) .. (1,-1) .. (2,-0.5)}] (3,-0.75);
            \node at (3.5,0) {$\cdots$};
            \draw[thick] (4,0.75) to[curve through = {(5,0.5) .. (6,1) .. (7,0.5) .. (8,1) .. (9,0.5)}] (10,0.75);            \draw[thick] (4,-0.75) to[curve through = {(5,-0.5) .. (6,-1) .. (7,-0.5) .. (8,-1) .. (9,-0.5)}] (10,-0.75);
            \node at (10.5,0) {$\cdots$};
            \draw[thick] (11,0.75) to[curve through = {(12,0.5) .. (13,1) .. (14,0) .. (13,-1) .. (12,-0.5)}] (11,-0.75);
            \draw[thick] (0.9,0) ellipse (0.3 and 0.35);
            \draw[thick] (5.9,0) ellipse (0.3 and 0.35);
            \draw[thick] (8.1,0) ellipse (0.3 and 0.35);
            \draw[thick] (13.1,0) ellipse (0.3 and 0.35);

            \begin{scope}[rotate = 30, shift = {(1.05,-0.7)}]
            \draw[thick, red] (0,0) arc (90:-90:0.2 and 0.35);
            \draw[thick, red, dashed] (0,0) arc (90:270:0.2 and 0.35);
            \end{scope}

            \begin{scope}[rotate = -30, shift = {(0.55,0.2)}]
            \draw[thick, blue] (0,0) arc (90:-90:0.2 and 0.35);
            \draw[thick, blue, dashed] (0,0) arc (90:270:0.2 and 0.35);
            \end{scope}

            \begin{scope}[shift = {(5,0)}]
                \begin{scope}[rotate = 30, shift = {(1.05,-0.7)}]
            \draw[thick, red] (0,0) arc (90:-90:0.2 and 0.35);
            \draw[thick, red, dashed] (0,0) arc (90:270:0.2 and 0.35);
            \end{scope}

            \begin{scope}[rotate = -30, shift = {(0.55,0.2)}]
            \draw[thick, blue] (0,0) arc (90:-90:0.2 and 0.35);
            \draw[thick, blue, dashed] (0,0) arc (90:270:0.2 and 0.35);
            \end{scope}
            \end{scope}

            \begin{scope}[shift = {(7,0)}]
                \begin{scope}[rotate = 30, shift = {(1.15,-0.75)}]
            \draw[thick, red] (0,0) arc (90:-90:0.2 and 0.35);
            \draw[thick, red, dashed] (0,0) arc (90:270:0.2 and 0.35);
            \end{scope}

            \begin{scope}[shift = {(1.1,0)}]
            \draw[thick, blue] (0,0) circle (0.5);
            \end{scope}
            \end{scope}

            \begin{scope}[shift = {(12,0)}]
                \begin{scope}[rotate = 30, shift = {(1.15,-0.75)}]
            \draw[thick, red] (0,0) arc (90:-90:0.2 and 0.35);
            \draw[thick, red, dashed] (0,0) arc (90:270:0.2 and 0.35);
            \end{scope}

            \begin{scope}[shift = {(1.1,0)}]
            \draw[thick, blue] (0,0) circle (0.5);
            \end{scope}
            \end{scope}

            \begin{scope}[shift = {(0.9,-0.3)}]
                \draw[thick, orange] (0,0) arc (90:-90:0.2 and 0.35);
                \draw[thick, orange, dashed] (0,0) arc (90:270:0.2 and 0.35);
                \node at (0,-1) {$R_1$};
            \end{scope}

            \begin{scope}[shift = {(5.9,-0.3)}]
                \draw[thick, orange] (0,0) arc (90:-90:0.2 and 0.35);
                \draw[thick, orange, dashed] (0,0) arc (90:270:0.2 and 0.35);
                \node at (0,-1) {$R_n$};
            \end{scope}

            \draw [thick, decorate, decoration = {brace, mirror, raise=10pt, amplitude=5pt}] (0,-1.25) --  (6.9,-1.25) node[pos=0.5,below=15pt,black]{$n$};
            \draw [thick, decorate, decoration = {brace, mirror, raise=10pt, amplitude=5pt}] (7.1,-1.25) --  (14,-1.25) node[pos=0.5,below=15pt,black]{$g-n$};
        \end{tikzpicture}
        \caption{A complete set of reducing curves $R_1,\dots ,R_n$ (in orange) in the standard genus $g$ Heegaard diagram for $\#^n S^1\times S^2$}
        \label{fig:reducingcurvesstandard}
    \end{figure}

Finding reducing curves is non-trivial when the diagram is complicated. For our purposes, we only need to know how to find reducing curves for the standard Heegaard diagram for $\#^n S^1\times S^2$. In this case, there is an easy way to obtain a complete set of reducing curves which define a basis for $H_2(\#^n S^1\times S^2)$. Specifically, each parallel pair of $\alpha$ and $\beta$ curves defines a reducing curve. See Figure \ref{fig:reducingcurvesstandard} for an example with the standard diagram.

\begin{thm}\label{thm:minimallengthDiagram}
    Let $D = (\Sigma,\alpha,\beta)$ be an oriented pointed genus $g$ Heegaard diagram for $M = \#^n S^1 \times S^2$. Then there is an algorithm to find a finite sequence of handle slides taking $D$ to a Heegaard diagram diffeomorphic to the standard one.
\end{thm}

\begin{proof}

    We begin by noting that given the standard genus $g$ Heegaard diagram for $M$, its length is minimal.

    When $(\Sigma,\alpha,\beta)$ is not standard, we will use the fact that any Heegaard splitting of $\#^n S^1\times S^2$ is standard, and hence $(\Sigma,\alpha,\beta)$ differs from the standard genus $g$ diagram by a finite sequence of handle slides and 2-point moves. More generally, we will actually only need that the diagram is minimal so that it is diffeomorphic to the standard diagram. From such a diagram, one can use the same procedure as shown in Figure \ref{fig:reducingcurvesstandard} to obtain reducing curves.
    
    It is our goal now to find this sequence. For this we use Nielsen reduction. We begin by defining Nielsen automorphisms and Andrews-Curtis moves.

    \begin{dff}
        Let $F_n$ be the free group of rank $n$ with free basis $X = \{x_1, \dots , x_n\}$. Then an \emph{elementary Nielsen transformation} (see \cite{Nielsen1924-jj}) is an automorphism $\tau$ which maps $X$ to a new basis $Y = \{y_1,\dots ,y_n\}$ by one of the following operations: 

        \begin{enumerate}[\text{N}1.]
            \item Permute $X$ by some $\sigma\in S_n$, i.e. $y_i = x_{\sigma(i)}$ for each $i = 1,\dots ,n$.

            \item Invert some $x_i$, i.e. $y_i = x_i^{-1}$ and $y_j = x_j$ for any $j\neq i$.

            \item Replace some $x_i$ with $x_ix_k$ for some $k\neq i$, i.e. $y_i = x_ix_k$ and $y_j = x_j$ for any $j\neq i$.
        \end{enumerate}

        Note that the inverse of an elementary Nielsen transformation is still an elementary Nielsen transformation.

        An \emph{Andrews-Curtis move} (see \cite{Andrews1965-as}) on a group presentation $\langle x_1, \dots ,x_m ~|~ r_1, \dots ,r_n\rangle$ is a composition of Tietze transformations which transforms the set of relations $\{r_1,\dots ,r_n\}$ to $\{r'_1, \dots r'_n\}$ by one of the following operations:

        \begin{enumerate}[\text{AC}1.]
            \item Permute the labels by some $\sigma\in S_n$. I.e. $r'_i = r_{\sigma(i)}$ for each $i = 1,\dots ,n$.

            \item Invert some $r_i$, i.e. $r'_i = r_i^{-1}$ and $r'_j = r_j$ for any $j\neq i$.

            \item Replace some $r_i$ with $r_kr_i$ for some $k\neq i$, i.e. $r'_i = r_k r_i$ and $r'_j = r_j$ for any $j\neq i$.
        \end{enumerate}
    \end{dff}
    
    Given a finite list of words $(w_1,w_2,\dots ,w_l)$ in $F_n$, Nielsen reduction (c.f. \cite{magnus2004combinatorial}) continuously performs a sequence of Nielsen transformations to reduce the total length of the list of words.
    
    Recall that an oriented pointed Heegaard diagram for $M$ defines a presentation for the fundamental group $\pi_1(M,*)$ as \[\pi_1(M,*) = \langle \alpha_1, \dots ,\alpha_g ~\vert~ w^\beta_1 = \cdots = w^\beta_g = 1\rangle \]
    
    Now, because the diagrams are related by a sequence of handle slides, there exists a finite sequence $\tau_1,\dots, \tau_m$ of elementary Nielsen transformations, Andrews-Curtis moves, and conjugations by generators taking the tuple $(w^\beta_1,\dots,w^\beta_g)$ to $(1,\dots ,1,\alpha_{n+1}, \dots ,\alpha_{g})$. Perform a search of all such sequences breadth-first. This will terminate because such a sequence indeed exists.

    Note that these transformations correspond to relabeling of curves, orientation reversal, handle slides, and base point change, respectively.
\end{proof}

We will call this algorithm \emph{Heegaard reduction}.

For our purposes, Heegaard reduction actually goes the wrong way. We wish to take a minimal length Heegaard diagram and send it to our desired one using the Nielsen transformations and Andrews-Curtis moves. Once we know the finite sequence making our diagram minimal length, then we may reverse the process, which we refer to by \emph{inverse Heegaard reduction}.

We are now ready to take a trisection diagram $T$ for $X$ and represent a complete set of Haken spheres represented as a word in $\pi_2(X^2,X^1)$. To this end, we will use Theorem \ref{thm:minimallengthDiagram} and invert the process to obtain a sequence $\tau_1,\dots ,\tau_m$ of Andrews-Curtis moves and elementary Nielsen transformations which takes the standard Heegaard diagram to the desired original diagram. This allows us to send the word in the presentation of $\pi_2(X^2,X^1)$ from the standard diagram defining the Haken sphere to the word in the presentation of $\pi_2(X^2,X^1)$ from the original diagram obtained from surgery on $\partial X^1$. 

Consider a minimal genus $g$ oriented pointed Heegaard diagram $(\Sigma,\alpha,\beta)$ for $\#^n S^1\times S^2$ diffeomorphic to the standard one obtained after a finite sequence $\tau_1,\dots ,\tau_m$ of Andrews-Curtis moves and elementary Nielsen transformations. Suppose that the parallel pairs of $\alpha$-$\beta$ curves are $(\alpha_i,\beta_i)$, for $i = 1,\dots , n$, so that all other $\beta$ curves intersect exactly one $\alpha$ curve exactly once. Assume, possibly after change of base point, that any handle slides $\alpha_k$ over $\alpha_j$ (resp. $\beta_k$ over $\beta_j$) from the algorithm occur just after the base point of $\alpha_k$ (resp. $\beta_k$) and just before the base point of $\alpha_j$ (resp. $\beta_j$).

\begin{dff}
    A \emph{whisker} for $\beta_i$ is a path $\delta_i$ in $\Sigma$ from the base point $x$ to the base point $c^\beta_i$ for $\beta_i$. 

    Given a whisker $\delta_i$ for $\beta_i$, let $u_i$ be the element in the free group on $\alpha_1,\dots ,\alpha_g$ defined by recording the signed intersection of $\delta_i$ with the $\alpha$ curves. Then define the \emph{whiskered relation} $r_i = u_i w_i^\beta u_i^{-1}$.
\end{dff}

To deal with the whiskers, we consider the crossed module $\partial: \{d_1,\dots ,d_g\}\to F(\alpha_1,\dots ,\alpha_g)$ given by $\partial d_i = r_i$.

Define the words $R^i_0 = d_i$ for each $i = 1,\dots ,n$. Then for each of the given moves present when perform inverse Heegaard reduction from the standard diagram for $\#^n S^1\times S^2$, we obtain a new word $R^i_k$ from $R^i_{k-1}$ by replacing the following substitution for each instance occurring in the words $R^i_{k-1}$ simultaneously. Additionally, update the whiskered relations as listed appropriately. Write $N$ as the total number of moves and set $R^i = R^i_N$.

\begin{enumerate}[N.]
    \item For a Nielsen transformation $\phi$, replace $r_i$ with $\phi(r_i)$ and ${}^f (d_i)^\theta$ with ${}^{\phi(f)} (d_i)^\theta$ for all $i$.
\end{enumerate}
\begin{enumerate}[\text{AC}1.]
    \item This relabels the $\beta$ curves by a permutation $\sigma$. So send $r_i$ to $r_{\sigma(i)}$ and send ${}^f(d_i)^\theta$ to ${}^f (d_{\sigma^{-1}(i)})^\theta$.

    \item This reverses the orientation of $\beta_i$, so send $r_i$ to $r_i^{-1}$ and send ${}^f (d_i)^\theta$ to ${}^f (d_i)^{-\theta}$. Do nothing to the other indices.

    \item This is a handle slide of $\beta_k$ over $\beta_i$ along a path $\gamma$ from $\beta_k$ to $\beta_i$. Suppose $\gamma$ begins just after the base point of $\beta_k$ and just after the base point of $\beta_i$ and that after the handle slide, the local orientations of $\beta_k$ and $\beta_i$ agree. Then let $u$ be the element defined by traversing $\delta_k\gamma \delta_j^{-1}$ and recording the signed intersections with $\alpha$ curves. Then send $r_k$ to $u r_j u^{-1}r_k $ and send ${}^f (d_k)^\theta$ to $({}^{fu} d_j^{-1}\cdot {}^f d_k )^\theta$.
\end{enumerate}
\begin{enumerate}[\text{W}.]
    \item If we change the whisker of $\beta_i$ from $\delta_i$ to $\delta'_i$, let $v$ be the element defined by traversing $\delta'_i \delta_i^{-1}$ and recording the signed intersection with $\alpha$ curves and send $r_i$ to $vr_i v^{-1}$ and ${}^f (d_i)^\theta$ to ${}^{fv^{-1}} (d_i)^\theta$.
\end{enumerate}

\begin{lem}
    For each move above, let $\partial$ and $\partial'$ be the free crossed modules of the diagram before and after the move, and let $\phi$ be the identity for all but the move $N$ above. Then the substitution extends to a unique isomorphism of crossed modules \[(\nu,\phi):\partial \to \partial'\] defined by $\nu({}^f c) = {}^{\phi(f)}\nu(c)$ for $f\in F(\alpha)$, $c\in C$, and $\nu(\mathrm{ker}(\partial)) = \mathrm{ker}(\partial')$.
\end{lem}

\begin{proof}
    Note that each move is invertible and will define the inverse morphism, so we just need to check that this assignment defines a morphism of crossed modules.

    By the universal property of the free crossed module, a family of elements $\nu(d_i)$ extends to a unique morphism $(\nu,\phi)$ provided $\partial'\nu(d_i) = \phi(r_i)$ for all $i$. We verify this:

    \begin{enumerate}[\text{N}.]
        \item $\partial'(d_i) = r_i' = \phi(r_i)$
    \end{enumerate}
    \begin{enumerate}[\text{AC}1.]
        \item $\partial'(d_{\sigma^{-1}(i)}) = r'_{\sigma^{-1}(i)} = r_{\sigma\sigma^{-1}(i)} = r_i$
        \item $\partial' d_i^{-1} = (r'_i)^{-1} = r_i$
        \item $\partial'( {}^u d_i^{-1}\cdot d_k) = u r_i^{-1} u^{-1} r'_k = u r_i u^{-1} u r_i^{-1} u^{-1} r_k = r_k$
    \end{enumerate}
    \begin{enumerate}[\text{W}.]
        \item $\partial'({}^{v^{-1}}d_i) = v^{-1}r'_i v = v^{-1}(vr_i v^{-1})v = r_i$
    \end{enumerate}

    Note that since $\phi$ is an isomorphism, it is injective. Thus if $\partial'\nu(c) = \phi(\partial c) = 1$, then $\partial c = 1$, so $\nu(\mathrm{ker}(\partial)) \subseteq \mathrm{ker}(\partial')$. Using the inverse of the isomorphism $(\nu,\phi)$ we have equality.
\end{proof}

Note that $R^i$ is of the form $R^i = \prod_{l} {}^{f_l}(d_l)^{\theta_l}$. This discussion implies that the words $R^1,\dots ,R^n$ satisfy $\partial R^i = 1$ in the original Heegaard diagram, and they generate the module of relations $\mathrm{ker}(\partial)$ as an $F(\alpha)$-module.

\begin{thm}\label{thm:fundcrossedmodulefromtrisection}
    Let $T = (\Sigma,\alpha,\beta,\kappa)$ be an oriented pointed trisection diagram for a closed connected oriented 4-manifold $X$. Let $(\Sigma',\alpha',\beta')$ be the genus $2g$ Heegaard diagram for $\partial X^2 \cong \#^{2k}S^1\times S^2$ with $\alpha'_{g+j}$ and $\beta'_{g+j}$ coming from $\kappa_j$. 
    
    Let $q:F(\alpha')\to \pi_1(X^1,x)$ be the map which kills the $\alpha$ generators given by the surgery algorithm in Theorem \ref{thm:surgerydiagram}. 

    Let $\gamma_j$ be the image of the element defined by recording signed intersections with $\alpha$ by traversing $\delta_{g+j}$.

    For each $i = 1,\dots , 2k$, let $S_i$ be obtained from $R^i$ by
    \begin{enumerate}
        \item replacing every whisker $f$ by $q(f)$
        \item deleting every letter $d_k$ when $k\leq g$
        \item replacing every letter $d_{g+j}$ by ${}^{\gamma_j}D_j$
    \end{enumerate}

    Then $\Pi_2(X,X^1)\cong \mcal U(\partial_2; S_1,\dots ,S_{2k})$.
\end{thm}

\begin{proof}
     Consider $\partial X^2\setminus B$, where $B$ is an open ball in the interior of the $\beta'$ handlebody $H_{\beta'}$ disjoint from the cores of the handles. Then $\partial X^2 \setminus B$ deformation retracts onto $H_{\alpha'}$ with $2g$ 2-cells attached along the curves $\beta'$. By Whitehead's theorem, $\pi_2(\partial X^2\setminus B, H_{\alpha'},x)$ is the free crossed module over $\pi_1(H_{\alpha'},x) = F(\alpha')$ on these cells, each whiskered by $\delta_i$. The boundary of the $i$-th cell is the class of $\delta_i \beta'_i \delta_i^{-1}$, or $r'_i$.
     
     Note that $\partial:\pi_2(\partial X^2\setminus B, H_{\alpha'},x) \to \pi_1(H_{\alpha'})$ is equivalent to the crossed module $\{d_1,\dots, d_{2g}\}\to F(\alpha')$ and by the exact sequence of the pair, we have the image of $\pi_2(\partial X^2\setminus B, x)$ is the kernel $I = \mathrm{ker}(\{d_1,\dots, d_{2g}\}\to F(\alpha'))$.

    ~

    The inclusion $\partial X^2\setminus B \subset \partial X^2 \subset X^2$ maps $H_{\alpha'}$ into $X^1$, and thus induces a morphism of crossed modules \[(\Psi,q):(\{d_1,\dots ,d_{2g}\}\to F(\alpha'))\to (\pi_2(X^2,X^1,x)\to \pi_1(X^1,x))\]

    One generators, we have that for $i\leq g$, $\Psi(d_i) = 1$ and for $i = g+j$, the disk bounded by $\beta'_{g+j}$ whiskered by the path from $x$ to the base point of $\kappa_j$ (which never intersects $\alpha$) represents $D_j$, and changing the whisker to $\delta_{g+j}$ acts by $\delta_{g+j}(\delta'_j)^{-1}$, which, after acting on its class in $\pi_1$ by $q$ yields the image on the class of $\delta_{g+j}$. This yields $\Psi(d_{g+j}) = {}^{\gamma_j}D_j$ as desired.

    Since $\Psi$ comes from the induced morphism, it satisfies $\Psi({}^f c) = {}^{q(f)}\Psi(c)$, and thus $\Psi(R^i) = S_i$.

    ~

    Now note that the map $\pi_2(\partial X^2\setminus B,x)\to \pi_2(\partial X^2,x)$ is surjective, and hence the image of $\pi_2(\partial X^2\setminus B,x)$ in $\pi_2(X^2,X^1,x)$ is the same as the image of $\pi_2(\partial X^2,x)$. By naturality of the exact sequence of pairs under the map $(\partial X^2\setminus B, H_{\alpha'})\to (X^2,X^1)$, we have the image of $\pi_2(X^2\setminus B,x)$ in $\pi_2(X^2,X^1,x)$ is exactly $\Psi(I)$.

    ~

    Finally, since the $R^i$'s generate the kernel $I$ as an $F(\alpha')$-module, we have that $\Psi(I)$ is generated by $\Psi({}^f R^i) = {}^{q(f)}S_i$. Since $q$ is surjective, we have that $\Psi(I)$ is the $\pi_1(X^1,x)$-submodule generated by $S_i$. $\Psi(I)$ lies in $\mathrm{ker}(\partial_2)$ and hence is central, and thus it is equal to the normal subgroup generated by all the ${}^\gamma S_i$.

    Hence we have \[\mcal U(\partial_2)/\{\text{image of }\pi_2(\partial X^2,x)\text{ in }\pi_2(X^2,X^1,x)\} \cong \mcal U(\partial_2)/\Psi(I) \cong \mcal U(\partial_2; S_1,\dots ,S_{2k})\]

    To finish off the proof, we prove that \[\mcal U(\partial_2)/\{\text{image of }\pi_2(\partial X^2,x)\text{ in }\pi_2(X^2,X^1,x)\} \cong \Pi_2(X,X^1)\] i.e. we show that the 3-handles generate the classes of spheres in $\partial X^2$.

    Consider a sphere $S$ in $\partial X^2$. Then since $X$ is built from $X^2$ by filling in the boundary with $\natural^{2k}S^1\times D^3$, which has trivial $\pi_2$, we have that $S$ bounds a 3-ball in $X$ and hence its class is trivial in $\pi_2(X,X^1,x)$. Hence $S$ lies in the ideal of attaching spheres.

    Now consider an attaching sphere for a 3-handle $S_i$. Then of course its class lies in the image of $\pi_2(\partial X^2,x)$ in $\pi_2(X^2,X^1,x)$ by definition. It remains to see that the $\pi_1(X^1)$-translates still are the class of a sphere in $\pi_2(\partial X^2,x)$. Note first that spheres have empty boundary, and so are central. Thus any boundary $\gamma = \partial e$ acts trivially. Hence any loop in $X^2$ can be pushed to $\partial X^2$, so we can always choose a loop $\lambda$ in $\partial X^2$ which has the same image as $g$. Note that dragging the whisker of $S_i$ around by $\lambda$ gives a sphere in $\partial X^2$ whose class is the $g$-translate.
\end{proof}

\begin{xmp}[$S^1\times S^3$]
    A trisection diagram for $X = S^1\times S^3$ is given by

    
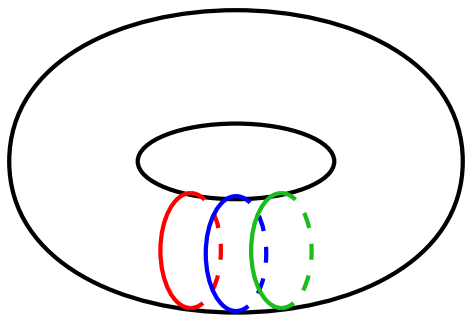
\begin{center}
        \begin{tikzpicture}
        \draw[closed, thick] (0,0) to[curve through = {(1.5,-1) ..  (3,0) .. (1.5,1)}] (0,0);
        \draw[thick] (1.5,0) ellipse (0.65 and 0.25); 
        \draw[red, thick] (1.2,-0.21) arc(90:270:0.2 and 0.38);
        \draw[red, thick, dashed] (1.2,-0.21) arc(90:-90:0.2 and 0.38);
        \draw[blue, thick] (1.5,-0.23) arc(90:270:0.2 and 0.38);
        \draw[blue, thick, dashed] (1.5,-0.23) arc(90:-90:0.2 and 0.38);
        \draw[darkgreen, thick] (1.8,-0.21) arc(90:270:0.2 and 0.38);
        \draw[darkgreen, thick, dashed] (1.8,-0.21) arc(90:-90:0.2 and 0.38);
    \end{tikzpicture}
    \end{center}

    From the diagram it is clear that $\pi_1(X^1,x)$ is generated by a single element, $\widehat{\alpha}$ with no relations. Similarly, $\pi_2(X^2,X^1, x)$ is generated by a single element $D$ with $\partial_2(D) = 1$. 

    The 3-manifold $\partial X^2$ can be found using the algorithm in Theorem \ref{thm:surgerydiagram} and is given by:

    
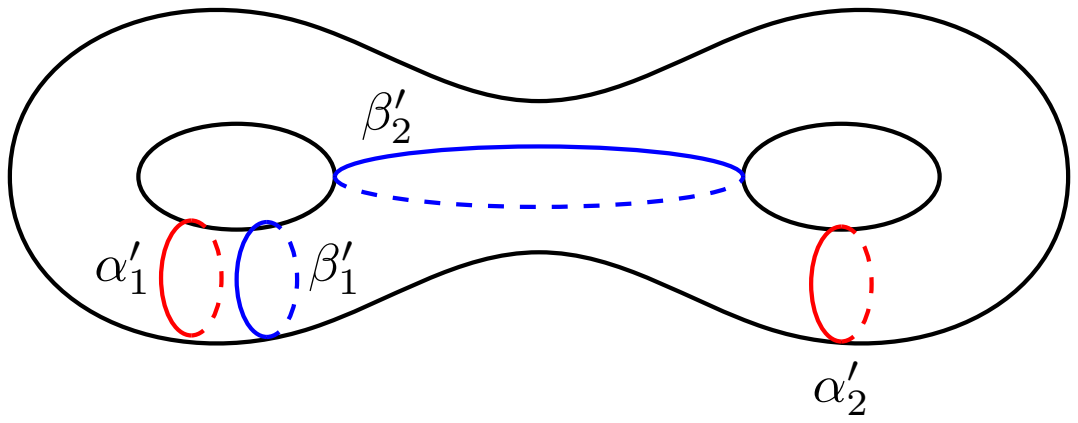
\begin{center}
        \begin{tikzpicture}
        \draw[closed, thick] (0,0) to[curve through = {(2,-1) .. (3.5,-0.5) .. (5,-1) .. (7,0) .. (5,1) .. (3.5,0.5) .. (2,1)}] (0,0);
        \draw[thick] (1.5,0) ellipse (0.65 and 0.35);
        \draw[thick] (5.5,0) ellipse (0.65 and 0.35);
        \draw[red, thick] (1.2,-0.29) arc(90:270:0.2 and 0.38);
        \draw[red, thick, dashed] (1.2,-0.29) arc(90:-90:0.2 and 0.38);
        \node at (0.75,-0.6) {$\alpha'_1$};
        \draw[blue, thick] (1.7,-0.3) arc(90:270:0.2 and 0.38);
        \draw[blue, thick, dashed] (1.7,-0.3) arc(90:-90:0.2 and 0.38);
        \node at (2.15,-0.6) {$\beta'_1$};
        \draw[red, thick] (5.5,-0.33) arc(90:270:0.2 and 0.38);
        \draw[red, thick, dashed] (5.5,-0.33) arc(90:-90:0.2 and 0.38);
        \node at (5.5,-1.4) {$\alpha'_2$};
        \draw[blue, thick] (2.15,0) arc(180:0:1.35 and 0.2);
        \draw[blue, thick, dashed] (2.15,0) arc(-180:0:1.35 and 0.2);
        \node at (2.5,0.4) {$\beta'_2$};
    \end{tikzpicture}
    \end{center}

    Note that this diagram becomes the standard diagram after sliding $\beta'_2$ across $\beta'_1$. Hence we have $S_1 = 1$ and $S_2 = {}^{\gamma_2}D$ after applying the replacements to $R^i$.
    
    Taking the quotient crossed module yields the crossed module $1\to \pi_1(X^1,x)$, which is consistent with $\pi_2(X = S^1\times S^3, X^1,x) = 1$.
    
\end{xmp}

\begin{xmp}[$S^4$]\label{xmp:S^4}
    A trisection diagram for $X = S^4$ is given by $T_{\mathrm{st}}$
    
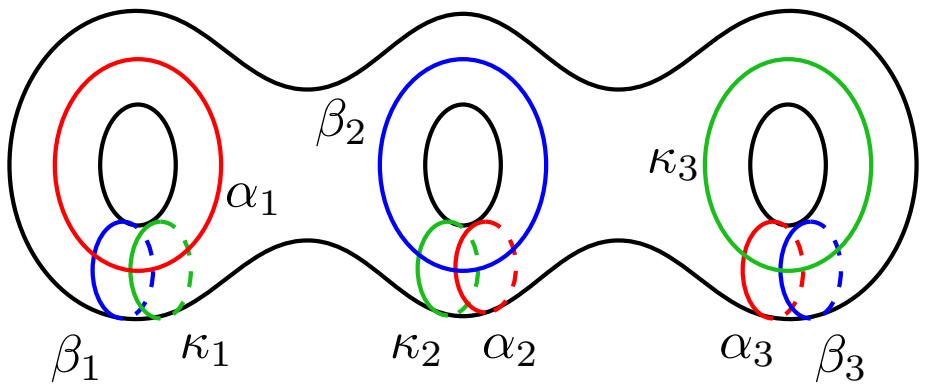
\begin{center}
        \begin{tikzpicture}
        \draw[closed, thick] (0,0) to[curve through = {(1,-1) .. (2,-0.5) .. (3,-1) .. (4,-0.5) .. (5,-1) .. (6,0) .. (5,1) .. (4,0.5) .. (3,1) .. (2,0.5) .. (1,1)}] (0,0);
        \draw[thick] (0.85,0) ellipse (0.25 and 0.4); 
        \draw[thick] (3,0) ellipse (0.25 and 0.4); 
        \draw[thick] (5.15,0) ellipse (0.25 and 0.4);
        \draw[blue, thick] (0.75,-0.375) arc(90:270:0.2 and 0.32);
        \draw[blue, thick, dashed] (0.75,-0.375) arc(90:-90:0.2 and 0.32);
        \draw[darkgreen, thick] (1,-0.375) arc(90:270:0.2 and 0.32);
        \draw[darkgreen, thick, dashed] (1,-0.375) arc(90:-90:0.2 and 0.32);

        \node[below left] at (0.75,-1) {$\beta_1$};
        \node[below right] at (1,-1) {$\kappa_1$};
        \node[below right] at (1.3,0) {$\alpha_1$};
        \draw[darkgreen, thick] (2.9,-0.375) arc(90:270:0.2 and 0.31);
        \draw[darkgreen, thick, dashed] (2.9,-0.375) arc(90:-90:0.2 and 0.31);
        \draw[red, thick] (3.15,-0.375) arc(90:270:0.2 and 0.3);
        \draw[red, thick, dashed] (3.15,-0.375) arc(90:-90:0.2 and 0.3);

        \node[above left] at (2.5,0) {$\beta_2$};
        \node[below left] at (3,-1) {$\kappa_2$};
        \node[below right] at (3,-1) {$\alpha_2$};
        \draw[red, thick] (5.05,-0.375) arc(90:270:0.2 and 0.32);
        \draw[red, thick, dashed] (5.05,-0.375) arc(90:-90:0.2 and 0.32);
        \draw[blue, thick] (5.3,-0.375) arc(90:270:0.2 and 0.32);
        \draw[blue, thick, dashed] (5.3,-0.375) arc(90:-90:0.2 and 0.32);

        \node[left] at (4.7,0) {$\kappa_3$};
        \node[below left] at (5.2,-1) {$\alpha_3$};
        \node[below right] at (5.2,-1) {$\beta_3$};
        \draw[red, thick] (0.85,0) ellipse (0.55 and 0.7); 
        \draw[blue, thick] (3,0) ellipse (0.55 and 0.7); 
        \draw[darkgreen, thick] (5.15,0) ellipse (0.55 and 0.7);
    \end{tikzpicture}
    \end{center}

    The 3-manifold $\partial X^2$ is given by the connected sum of the following three diagrams (taken from $T_{\mathrm{st}}$ from left to right):

    
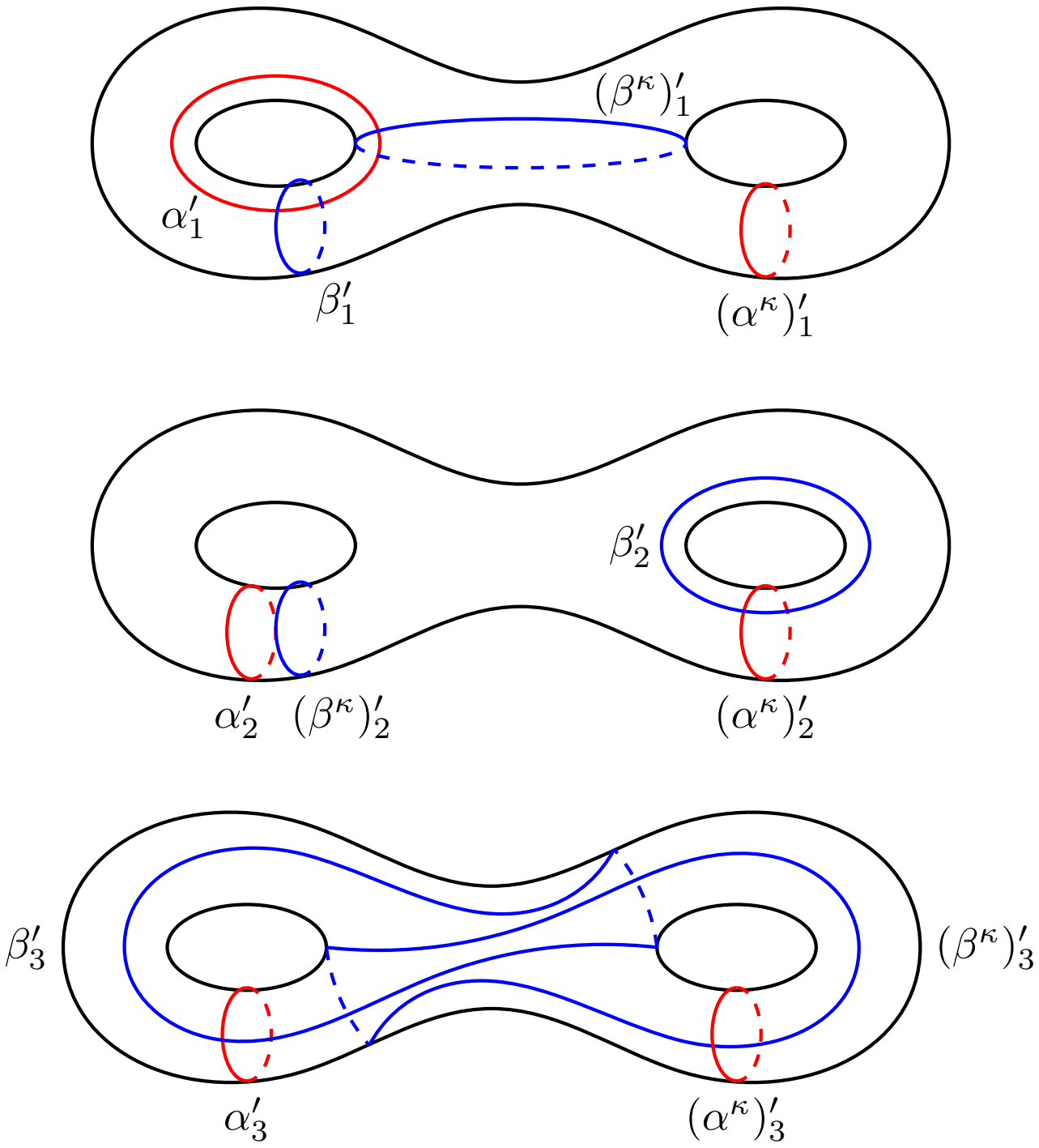
\begin{center}
        \begin{tikzpicture}
        \draw[closed, thick] (0,0) to[curve through = {(2,-1) .. (3.5,-0.5) .. (5,-1) .. (7,0) .. (5,1) .. (3.5,0.5) .. (2,1)}] (0,0);
        \draw[thick] (1.5,0) ellipse (0.65 and 0.35);
        \draw[thick] (5.5,0) ellipse (0.65 and 0.35);
        \draw[red, thick] (1.5,0) ellipse (0.85 and 0.55);
        \node at (0.75,-0.6) {$\alpha'_1$};
        \draw[blue, thick] (1.7,-0.3) arc(90:270:0.2 and 0.38);
        \draw[blue, thick, dashed] (1.7,-0.3) arc(90:-90:0.2 and 0.38);
        \node at (2,-1.3) {$\beta'_1$};
        \draw[red, thick] (5.5,-0.33) arc(90:270:0.2 and 0.38);
        \draw[red, thick, dashed] (5.5,-0.33) arc(90:-90:0.2 and 0.38);
        \node at (5.5,-1.4) {$(\alpha^\kappa)'_1$};
        \draw[blue, thick] (2.15,0) arc(180:0:1.35 and 0.2);
        \draw[blue, thick, dashed] (2.15,0) arc(-180:0:1.35 and 0.2);
        \node at (4.5,0.4) {$(\beta^\kappa)'_1$};
    \end{tikzpicture}
    \end{center}

    \begin{center}
        \begin{tikzpicture}
        \draw[closed, thick] (0,0) to[curve through = {(2,-1) .. (3.5,-0.5) .. (5,-1) .. (7,0) .. (5,1) .. (3.5,0.5) .. (2,1)}] (0,0);
        \draw[thick] (1.5,0) ellipse (0.65 and 0.35);
        \draw[thick] (5.5,0) ellipse (0.65 and 0.35);
        \draw[red, thick] (1.3,-0.33) arc(90:270:0.2 and 0.38);
        \draw[red, thick, dashed] (1.3,-0.33) arc(90:-90:0.2 and 0.38);
        \node[below left] at (1.5,-1.1) {$\alpha'_2$};
        \draw[blue, thick] (1.7,-0.3) arc(90:270:0.2 and 0.38);
        \draw[blue, thick, dashed] (1.7,-0.3) arc(90:-90:0.2 and 0.38);
        \node[below right] at (1.5,-1.1) {$(\beta^\kappa)'_2$};
        \draw[red, thick] (5.5,-0.33) arc(90:270:0.2 and 0.38);
        \draw[red, thick, dashed] (5.5,-0.33) arc(90:-90:0.2 and 0.38);
        \node[below] at (5.5,-1.1) {$(\alpha^\kappa)'_2$};
        \draw[blue, thick] (5.5,0) ellipse (0.85 and 0.55);
        \node[left] at (4.7,0) {$\beta'_2$};
    \end{tikzpicture}
    \end{center}

    \begin{center}
        \begin{tikzpicture}
        \draw[closed, thick] (0,0) to[curve through = {(2,-1) .. (3.5,-0.5) .. (5,-1) .. (7,0) .. (5,1) .. (3.5,0.5) .. (2,1)}] (0,0);
        \draw[thick] (1.5,0) ellipse (0.65 and 0.35);
        \draw[thick] (5.5,0) ellipse (0.65 and 0.35);
        \draw[red, thick] (1.5,-0.33) arc(90:270:0.2 and 0.38);
        \draw[red, thick, dashed] (1.5,-0.33) arc(90:-90:0.2 and 0.38);
        \node[below] at (1.5,-1.1) {$\alpha'_3$};
        \draw[blue, thick] (4.5,0.8) to[curve through ={(4,0.35) .. (2,0.75) .. (0.5,0) .. (1.25,-0.75) .. (3,-0.25)}] (4.85,0);
        \draw[blue, thick, dashed] (4.85,0) to[curve through = {(4.7,0.5)}] (4.5,0.8);
        \draw[blue, thick] (2.5,-0.8) to[curve through = {(3,-0.35) .. (5,-0.75) .. (6.5,0) .. (5.75,0.75) .. (4,0.25)}] (2.15,0);
        \draw[blue, thick, dashed] (2.15,0) to[curve through = {(2.3,-0.5)}] (2.5,-0.8);
        \node[left] at (0,0) {$\beta'_3$};
        \draw[red, thick] (5.5,-0.33) arc(90:270:0.2 and 0.38);
        \draw[red, thick, dashed] (5.5,-0.33) arc(90:-90:0.2 and 0.38);
        \node[below] at (5.5,-1.1) {$(\alpha^\kappa)'_3$};
        \node[right] at (7,0) {$(\beta^\kappa)'_3$};
    \end{tikzpicture}
    \end{center}

    First note that $\pi_1(X^1)$ is freely generated by a single element $\alpha_3$. 

    Additionally, there are three 2-handles which have cores $D^\kappa_1$, $D^\kappa_2$, and $D^\kappa_3$. The boundaries of $D^\kappa_1$ and $D^\kappa_2$ are 1, while the boundary of $D^\kappa_3$ is $\alpha_3$.

    Notice that the first two diagrams are diagrams for $S^1\times S^2$, and the final is a diagram for $S^3$. Hence there are two attaching regions for 3-handles, both of which intersect only one 2-handle.

    The second and third diagrams are diffeomorphic to the standard diagram, while the first is not. Heegaard reduction on the first diagram takes $(\beta^\kappa)'_1$ and slides it over $\beta'_1$. Thus, the first attaching sphere is given by the word $S_1 = {}^{\gamma_1}D^\kappa_1$, since $\beta'_1$ didn't come from $\kappa$. The second diagram yields the second attaching sphere $S_2 = {}^{\gamma_2}D^\kappa_2$.

    Thus in $\pi_2(X,X^1)$, $D^\kappa_1$ and $D^\kappa_2$ are trivial.

    It follows that $\pi_2(X,X^1)$ is generated by $D^\kappa_3$ with $\partial_2 D^\kappa_3 = \alpha_3$.

    We know from the long exact sequence of homotopy groups that $\pi_2(X,X^1,x)\cong \pi_1(X^1,x)$, verifying the result of this algorithm.
    
\end{xmp}

\section{Crossed-module-colored trisection diagrams}
\label{sec:ColoredTrisectionDiagrams}

\subsection{Crossed-module-colored trisection diagrams}

Let $\chi:E\to G$ be a crossed module. Then a \emph{$\chi$-colored trisection diagram} is an oriented pointed trisection diagram $T$ together with maps $\chi_1:F\langle\alpha_1,\dots ,\alpha_g\rangle\to G$ and $\chi_2:F\langle\kappa_1,\dots,\kappa_g\rangle\to E$ satisfying the following. Denote $\chi_1(\alpha_i) = a_i$ and $\chi_2(\kappa_j) = e_j$. Recall the elements $w_i^\beta$ and $w_i^\kappa$ defined in Sections \ref{subsec:1handles} and \ref{subsec:2handles}. 

Then we require for each $\beta_i$ and $\kappa_j$,
\[1 = w^\beta_j(a_1,\dots ,a_g)\]
and
\[\chi(e_j) = w^\kappa_j(a_1,\dots ,a_g)\]

Additionally, we require that the colors $a_i$ and $e_j$ satisfy the 3-handle identities
\[1 = \prod_{l=1}^{M_i}{}^{\chi_1(f_{i_l})}(e_{i_l})^{\theta_{i_l}}\]

Two $\chi$-colored trisection diagrams $T = (\Sigma, \alpha, \beta, \kappa)$ and $T' = (\Sigma', \alpha', \beta', \kappa')$ are \emph{equivalent} if one can be obtained from the other by a finite sequence of the following moves, dubbed \emph{$\chi$-colored trisection moves}:

\begin{enumerate}
    \item (Surface Diffeomorphism) Performing an orientation-preserving diffeomorphism of one surface into the other, intertwining the curve sets and leaving the colors unchanged.
    
    \item (Orientation Reversal) Flipping the orientation of a curve. For an $\alpha$ curve $\alpha_i$, change its color $a_i$ to $a_i^{-1}$. For a $\kappa$ curve $\kappa_j$, change its color $e_j$ to $e_j^{-1}$.

    \item (Base Point Change) Moving the base point of a trisection curve across a crossing in the direction of the curve's orientation. If the base point change occurs on an $\alpha$ or $\beta$ curve, leave the color unchanged. If the base point change occurs on a $\kappa$ curve, say $\kappa_i$, then if the intersection is with an $\alpha$ curve, say $\alpha_j$, change its color $\chi_2(\kappa_i)$ to ${}^{\chi_1(\alpha_j)^{-\eta}}\chi_2(\kappa_i)$, where $\eta\in \{-1,1\}$ is the sign of the intersection. If the intersection is with a $\beta$ curve, leave the color unchanged.
    
    \item (Isotopy of the Diagram) Performing an isotopy (two-point or three-point moves) of the curve sets, leaving the colors unchanged.

    \item (Stabilization/Destabilization) Remove a disk from $\Sigma$ away from the curve sets and performing the connected sum with the standard genus 3 trisection diagram $T_{\mathrm{st}}$ for $S^4$. Denote by $\alpha_i$, $\beta_i$, and $\kappa_i$ for $i = 1,2,3$ the curves in $T_{\mathrm{st}}$, read left to right with increasing index. For $i = 1,2$, color the $\alpha$ and $\kappa$ curves with 1. For $i = 3$, freely colore $\kappa_3$ with an element $e\in E$, and color $\alpha_3$ with $\chi(e)\in G$. We may also perform the inverse procedure.

    \item (Circle Slides) Perform a circle slide trisection move to the underlying diagram. If $\alpha_i$ is slid over $\alpha_j$, assuming the connecting curve $\gamma$ is oriented from $\alpha_i$ to $\alpha_j$, and, without loss of generality, orient the curves relative to one another so that $(d_{\gamma(0)}\alpha_i, d_{\gamma(0)}\gamma)$ has the opposite parity to $(d_{\gamma(1)}\alpha_j, d_{\gamma(1)}\gamma)$ after parallel transport. Replace the color of $\alpha_j$ from $a_j$ to $a_i^{-1} a_j$. The following diagram illustrates this:
    
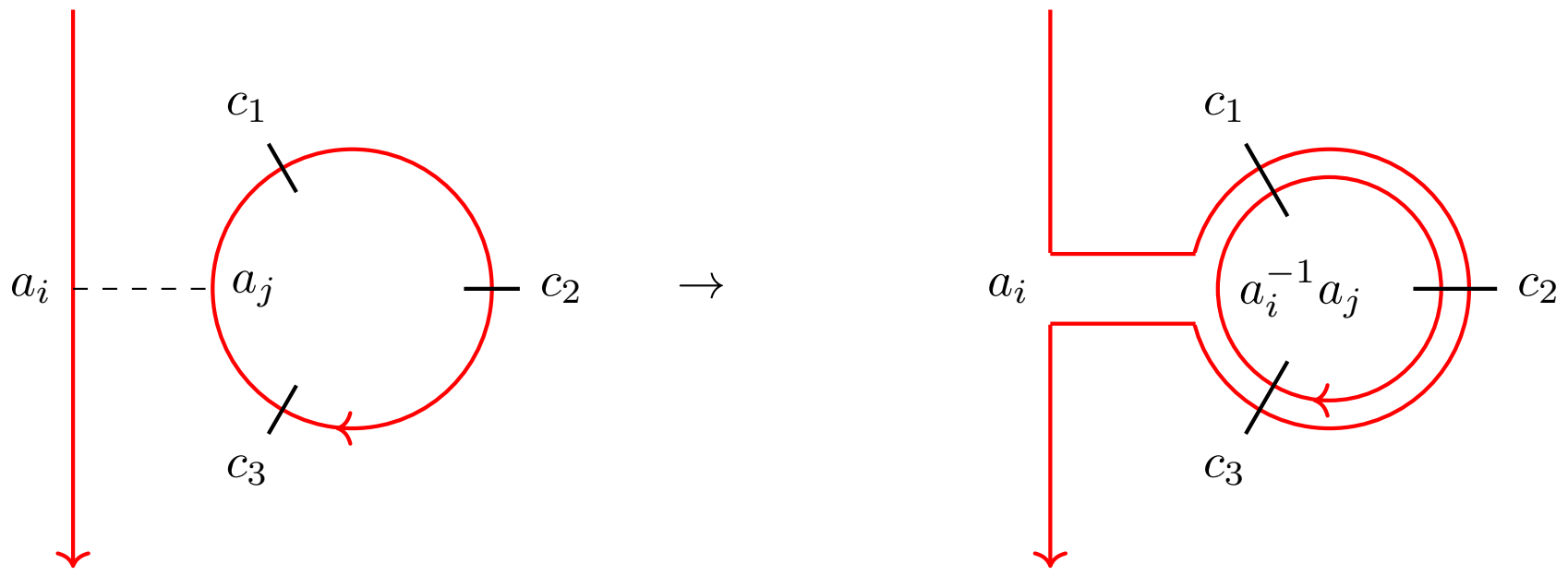
\begin{center}
    \begin{tikzpicture}
        \draw[->,red, thick] (-2,2) -- (-2,-2);
        \draw[red, thick, decoration={markings, mark=at position 0.75 with {\arrow{<}}}, postaction={decorate}] (0,0) circle (1cm);
        \draw[dashed] (-2,0) -- (-1,0);
        \foreach \angle in {0,-120,120} {
            \draw[thick] (\angle : 0.8) -- (\angle : 1.2);
        }
        \node at (0 : 1.5) {$c_2$};
        \node at (120 : 1.5) {$c_1$};
        \node at (-120 : 1.5) {$c_3$};
        \node at (-2.3,0) {$a_i$};
        \node at (-0.7,0) {$a_j$};
        \node at (2.5,0) {$\rightarrow$};
        \begin{scope}[shift = {(5,0)}]
        \draw[red, thick, ->] (0,2) -- (0,-2);
        \begin{scope}[shift = {(2,0)}]
        \draw[red, thick, decoration={markings, mark=at position 0.75 with {\arrow{<}}}, postaction={decorate}] (0,0) circle (0.8cm);
        \draw[red, thick] (0,0) circle (1cm);
        \foreach \angle in {0,-120,120} {
            \draw[thick] (\angle : 0.6) -- (\angle : 1.2);
        }
        \node at (0 : 1.5) {$c_2$};
        \node at (120 : 1.5) {$c_1$};
        \node at (-120 : 1.5) {$c_3$};
        \node at (-2.3,0) {$a_i$};
        \node at (-0.2,0) {$a_i^{-1}a_j$};
        \draw[fill = white,white] (-2.05,-0.25) rectangle (-0.95,0.25);
        \draw[red, thick] (-2,-0.25) -- (-0.96,-0.25);
        \draw[red,thick] (-2,0.25) -- (-0.96,0.25);
        \end{scope}
        \end{scope}
    \end{tikzpicture}
    \end{center}

    For a circle slide of the $\kappa_i$ over $\kappa_j$, assume that the handle slide occurs just after the base point of $\kappa_i$ and just before the base point of $\kappa_j$ (which is always possible after a change of base point move) and that the arc over which the slide occurs does not cross any $\alpha$ curves. Then 

    \begin{center}
    \begin{tikzpicture}
        \draw[->,darkgreen, thick] (-2,2) -- (-2,-2);
        \node at (-2,1) {$\bullet$};
        \draw[darkgreen, thick, decoration={markings, mark=at position 0.75 with {\arrow{<}}}, postaction={decorate}] (0,0) circle (1cm);
        \node at (-150:1) {$\bullet$};
        \draw[dashed] (-2,0) -- (-1,0);
        \foreach \angle in {0,-120,120} {
            \draw[thick] (\angle : 0.8) -- (\angle : 1.2);
        }
        \node at (0 : 1.5) {$c_2$};
        \node at (120 : 1.5) {$c_1$};
        \node at (-120 : 1.5) {$c_3$};
        \node at (-2.3,0) {$e_i$};
        \node at (-0.7,0) {$e_j$};
        \node at (2.5,0) {$\rightarrow$};
        \begin{scope}[shift = {(5,0)}]
        \draw[darkgreen, thick, ->] (0,2) -- (0,-2);
        \node at (0,1) {$\bullet$};
        \begin{scope}[shift = {(2,0)}]
        \draw[darkgreen, thick, decoration={markings, mark=at position 0.75 with {\arrow{<}}}, postaction={decorate}] (0,0) circle (0.8cm);
        \draw[darkgreen, thick] (0,0) circle (1cm);
        \node at (-150:0.8) {$\bullet$};
        \foreach \angle in {0,-120,120} {
            \draw[thick] (\angle : 0.6) -- (\angle : 1.2);
        }
        \node at (0 : 1.5) {$c_2$};
        \node at (120 : 1.5) {$c_1$};
        \node at (-120 : 1.5) {$c_3$};
        \node at (-2.3,0) {$\widetilde{e_i}$};
        \node at (-0.5,0) {$e_j$};
        \draw[fill = white,white] (-2.05,-0.25) rectangle (-0.95,0.25);
        \draw[darkgreen, thick] (-2,-0.25) -- (-0.96,-0.25);
        \draw[darkgreen,thick] (-2,0.25) -- (-0.96,0.25);
        \end{scope}
        \end{scope}
    \end{tikzpicture}
    \end{center}

    where $\widetilde{e_i} = e_j e_i$.
\end{enumerate}

\begin{thm}\label{thm:coloredDiagrams_to_coloredDiagrams}
    Each $\chi$-colored trisection move takes a $\chi$-colored trisection diagram to another $\chi$-colored trisection diagram.
\end{thm}

\begin{proof}
    It is clear that each move takes the underlying trisection diagram to another trisection diagram. So we need to check that each move preserves the three identities
    \begin{equation}\label{eqn:betaidentities}
        1 = w^\beta_j(a_1,\dots ,a_g),
    \end{equation}
    \begin{equation}\label{eqn:chi(e)}
        \chi(e_j) = w^\kappa_j(a_1,\dots ,a_g),
    \end{equation}
    and 
    \begin{equation}\label{eqn:taut}
        1 = \prod_{l=1}^{M_i}\big ({}^{\chi_1(f_{i_l})}(e_{i_l})\big )^{\theta_{i_l}}
    \end{equation}

    We begin by noting that surface diffeomorphism taking one curve set to another indeed does not affect these identities.

    Consider an orientation reversal. Say we reverse an $\alpha$ curve. Then Equations \ref{eqn:betaidentities} and \ref{eqn:chi(e)} are clearly still satisfied by the definition of the elements $w^\beta_j$ and $w^\kappa_j$. Similarly, by definition of the elements $\chi_1(\gamma_{i_{l}})$, we have that Equation \ref{eqn:taut} must remain satisfied.

    If instead we reversed a $\beta$ curve, then the word $w_j^\beta$ transforms to $(w_j^\beta)^{-1}$. Obviously Equation \ref{eqn:betaidentities} is still satisfied, and thus the rest are too.

    Reversing a $\kappa$ curve leaves Equation \ref{eqn:betaidentities} unchanged. However, the result for Equation \ref{eqn:chi(e)} is the inversion of both sides of the equation, hence the identity is still satisfied. For Equation \ref{eqn:taut}, we note that reversing a $\kappa$ transforms $e_{i_l-g}$ to $e_{i_l-g}^{-1}$ and simultaneously inverts the sign $\theta_{i_l}$, hence leaving the identity unchanged.

    For a base point change, changing the base point of an $\alpha$ curve clearly does not affect the identities. Changing the base point of a $\beta$ curve cyclically permutes the elements in $w_j^\beta$, which does not affect the identity that $w_j^\beta = 1$. 

    For a base point change along a $\kappa$ curve, say $\kappa_j$. Suppose the intersection crossed is with $\alpha_i$ and the intersection is positive. The color of $\kappa_j$ changes from $e_j$ to ${}^{a_i^{-1}}e_j$. Now, recall that $\chi({}^{a_i^{-1}}e_j) = a_i^{-1}\chi(e_j)a_i$. Since we are moving the base point in the direction of the orientation of $\kappa_j$. Then this affects $w_j^\kappa$ by moving its first element to the last as a cyclic permutation. Note that $a_i^{-1}\chi(e_j)a_i$ achieves exactly this, verifying Equation \ref{eqn:chi(e)}. For Equation \ref{eqn:taut}, we note that the curve $f_j$ is changed to a curve homotopic to one that follows $\gamma_j$, then follows a curve from the old base point of $\kappa_j$ to the new base point. Call this composite curve $f'$. This curve minimally crosses $\alpha_i$ once positively. Then note that $\chi_1(f_j)a_i = \chi_1(f')$. Thus
    \[{}^{\chi_1(f')}{}^{a_i^{-1}}e_j = {}^{\chi_1(f_j)a_i}\big ({}^{a_i^{-1}}e_j\big ) = {}^{\chi_1(f_j)}e_j\] leaving Equation \ref{eqn:taut} satisfied.

    A two-point move of any curve sets clearly leave Equations \ref{eqn:betaidentities} and \ref{eqn:chi(e)} satisfied, as the move only inserts a canceling pair of some $a_k$. For Equation \ref{eqn:taut}, we may insert a canceling pair of some $a_k$ into $\chi_1(f_{i_l})$ if we perform a two-point move among the $\alpha$ curves. A two-point move among the $\beta$ curves does nothing. A two-point move among the $\kappa$ curves also does nothing.

    A three-point move retains all pairwise crossing information, and thus does not affect the identities \ref{eqn:betaidentities}, \ref{eqn:chi(e)}, or \ref{eqn:taut}.

    For stabilization, it is clear that Equations \ref{eqn:betaidentities} and \ref{eqn:chi(e)} are still satisfied. What is left to check is Equation \ref{eqn:taut}. Following Example \ref{xmp:S^4}, we see that the only sphere identities \ref{eqn:taut} come from the left two portions of the diagram in $T_{\mathrm{st}}$, leaving the right-most portion of the diagram free. Hence (de)stabilization indeed satisfies $\ref{eqn:taut}$. 

    For a circle slide of $\beta_i$ over $\beta_j$, we insert a copy of $w_j^\beta$ somewhere into $w_i^\beta$. Since $w_j^\beta = 1$, this move keeps the identities satisfied.
    
    Now consider a circle slide of $\alpha_i$ over $\alpha_j$. Before the slide, any intersection with $\alpha_j$ inserts an $a_j$ or $a_j^{-1}$ to $w_k^\beta$, $w^\kappa_k$, or $\chi_1(f_{i_l})$. After the slide, any instance of $a_j$ gets replaced with $a_i^{-1}a_j$, and any intersection with $\alpha_j$ is preceded immediately (assuming a certain orientation) by an intersection with $\alpha_i$, and hence the relevant portion of $w_k^\beta$ or $w_k^\kappa$ or $f_{i_l}$ has $a_j$ replaced with $a_i a_i^{-1}a_j = a_j$.

    Consider a circle slide of $\kappa_i$ over $\kappa_j$. Note that Equation \ref{eqn:betaidentities} is unaffected. Similarly, Equation \ref{eqn:chi(e)} for $\kappa_j$ is unaffected, but does change for $\kappa_i$. Since the circle slide is performed immediately after the base point of $\kappa_i$, then $w_i^\kappa$ changes by prepending $w_j^\kappa = \chi(e_j)$ to $w_i^\kappa$. Note that the new color of $\kappa_i$ is $\widetilde{e_i} = e_je_i = w_j^{\kappa}w_i^{\kappa}$ as desired for Equation \ref{eqn:chi(e)}. 

    For Equation \ref{eqn:taut}, we need to see how a circle slide affects the algorithm for computing these identities. The affect of such a circle slide corresponds topologically to a handle slide of a 2-handle over another 2-handle. Suppose $\kappa_i$ is slid over $\kappa_j$. In the fundamental crossed module $\partial_2:\pi_2(X,X^1,x)\to \pi_1(X^1,x)$, a handle slide corresponds to the automorphism sending $D^\kappa_i \mapsto D^\kappa_jD^\kappa_i$, $D^\kappa_k \mapsto D^\kappa_k$ for $k\neq i$. To show \ref{eqn:taut}, suppose $i$ shows up as an index. Then the corresponding element is \[{}^{\chi_1(f_i)}(e_i)\]
    After the automorphism, this is transformed to \[{}^{\chi_1(f_i)}(e_je_i) = {}^{\chi_1(f_i)}(e_j){}^{\chi_1(f_i)}(e_i)\]

    Note that for the action of $\pi_1(X^1,x)$ the handle slide occurs right at each base point, so the path from $x$ to the base point of $\kappa_i$ and the path from $x$ to the base point of $\kappa_j$ are isotopic, and thus the action of $\pi_1(X^1,x)$ on each should be the same. Hence the topology dictates that Equation $\ref{eqn:taut}$ is satisfied after the handle slide.
\end{proof}

\section{Hopf crossed-module-(co)algebras}
\label{sec:HopfCrossedModuleCoalgebras}

\subsection{Tensor Diagrams and Basic Facts}

Let $V$ be a finite-dimensional vector space and $V^*$ its linear dual. A \emph{tensor diagram} in $V$ is a pair $(\mcal G, \mcal T = \{\mcal T_v\})$ where,
\begin{enumerate}
    \item $\mcal G$ is a directed graph such that at each vertex $v$, there is an ordering on the set of incoming legs (i.e. half-edges) and an ordering on the set of outgoing legs by $\{1,\dots ,i_v\}$ and $\{1,\dots, o_v\}$, respectively;
    \item for each vertex $v$, $\mcal T_v\in V^1\otimes \cdots \otimes V^{i_v}\otimes V_1\otimes \cdots \otimes V_{o_v}$, where each $V^i$ is a copy of $V^*$ associated with the $i$-th incoming leg and each $V_j$ is a copy of $V$ associated with the $j$-th outgoing leg. In this case, $\mcal T_v$ is called an $(i_v, o_v)$ tensor.
\end{enumerate}

Choosing a basis $\{v_1,\dots ,v_k\}$ for $V$ and a dual basis $\{v^1,\dots ,v^k\}$ for $V^*$, then an $(m,n)$ tensor $\mcal T$ can be generically written as \[\mcal T = \sum \mcal T_{i_1,\dots ,i_m}^{j_1,\dots j_n} v^{i_1}\otimes \cdots \otimes v^{i_m}\otimes v_{j_1}\otimes \cdots \otimes v_{j_n}\] An example of a (3,2) tensor $\mcal T$, as shown tensor-diagrammatically, is:

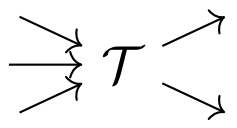
\begin{center}
    \begin{tikzpicture}
        \node at (0,0) (T) {$\mcal T$};
        \foreach \x in {155,180,-155} {
            \draw[<-] (T) -- ++(\x:0.75);
        }
        \foreach \x in {25,-25} {
            \draw[->] (T) -- ++(\x:0.75);
        }
    \end{tikzpicture}
\end{center}

In tensor diagrams, vertices are replaced by the labels of the corresponding tensors. An important convention we use is that incoming legs have ordering given by enumerating counterclockwise. Similarly, outgoing legs are enumerated clockwise. This convention uniquely determines an ordering if both types of edges are present. If there is any ambiguity, we will label which edge is first in the ordering.

There is a binary operation on tensors called \emph{contraction}. Given an $(m,n)$ tensor $\mcal T$ and an $(m',n')$ tensor $\mcal T'$ where $n,m'\neq 0$, then we can define a contraction of the $k$th outgoing edge of $\mcal T$ with the $l$th incoming edge of $\mcal T'$ by just connecting the corresponding edges in the diagram.

For example, the figure below shows the contraction of the first outgoing edge of $\mcal T$ with the second incoming edge of $\mcal T'$:

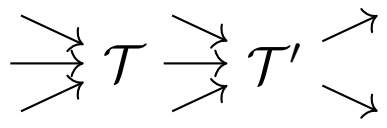
\begin{center}
    \begin{tikzpicture}
        \node at (0,0) (T) {$\mcal T$};
        \node at (1,0) (T') {$\mcal T'$};
        \foreach \x in {155,180,-155} {
            \draw[<-] (T) -- ++(\x:0.75);
        }
        \draw[->] (T) -- (T');
        \foreach \x in {155,-155} {
            \draw[<-] (T') -- ++(\x:0.75);
        }
        \foreach \x in {25,-25} {
            \draw[->] (T') -- ++(\x:0.75);
        }
    \end{tikzpicture}
\end{center}

Because $V$ is finite-dimensional, we may identify $(m,n)$ tensors with linear maps from $V^{\otimes m}$ to $V^{\otimes n}$.

From this point forward, we will assume all vector spaces, including graded vector spaces, are finite-dimensional with dimension that is not divisible by the characteristic of the ground field. We fix a discrete group $G$ with identity element 1.

\begin{dff}
    Let $\Bbbk$ be a field. A $\Bbbk$-\emph{algebra} is a triple $(H,M,i)$ consisting of a vector space $H$ over $\Bbbk$, a (2,1) tensor $M$ called the \emph{multiplication}, and a (0,1) tensor $i$ called the \emph{unit} satisfying:

    \noindent Axiom 1: (Associativity)
    
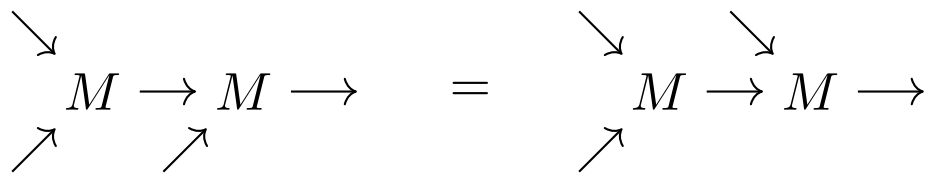
\begin{center}
        \begin{tikzpicture}
            \node at (0,0) (ML) {$M$};
            \node at (1,0) (MR) {$M$};
            \draw[->] (ML) -- (MR);
            \draw[<-] (ML) -- ++(135:0.75);
            \draw[<-] (ML) -- ++(-135:0.75);
            \draw[<-] (MR) -- ++(-135:0.75);
            \draw[->] (MR) -- ++(0.75,0);
            \node at (2.5,0) {$=$};
            \begin{scope}[shift = {(3.75,0)}]
                \node at (0,0) (ML) {$M$};
                \node at (1,0) (MR) {$M$};
                \draw[->] (ML) -- (MR);
                \draw[<-] (ML) -- ++(135:0.75);
                \draw[<-] (ML) -- ++(-135:0.75);
                \draw[<-] (MR) -- ++(135:0.75);
                \draw[->] (MR) -- ++(0.75,0);
            \end{scope}
        \end{tikzpicture}
    \end{center}

    \noindent Axiom 2: (Unit)
    
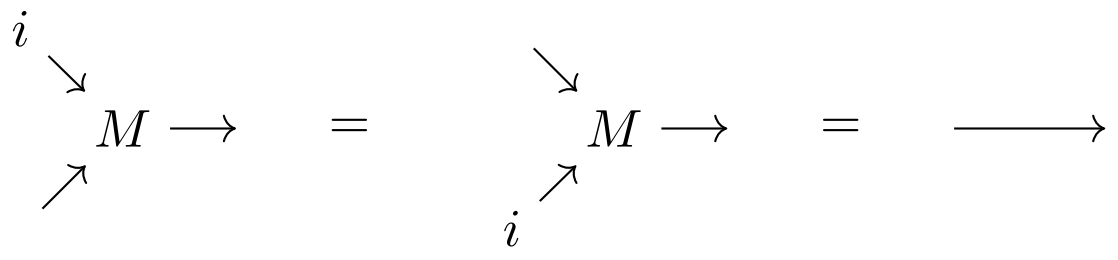
\begin{center}
        \begin{tikzpicture}
            \node at (1,0) (M) {$M$};
            \node[above left = 0.25 of M] (i) {$i$};
            \draw[->] (i) -- (M);
            \draw[<-] (M) -- ++(-135:0.75);
            \draw[->] (M) -- ++(0.75,0);
            \node at (2.5,0) {$=$};
            \begin{scope}[shift = {(3.25,0)}]
                \node at (1,0) (M) {$M$};
                \node[below left = 0.25 of M] (i) {$i$};
                \draw[->] (i) -- (M);
                \draw[<-] (M) -- ++(135:0.75);
                \draw[->] (M) -- ++(0.75,0);
            \node at (2.5,0) {$=$};
            \begin{scope}[shift = {(3.25,0)}]
                \draw[->] (0,0) -- (1,0);
            \end{scope}
            \end{scope}
        \end{tikzpicture}
    \end{center}
\end{dff}

\begin{dff}
    A \emph{Hopf G-coalgebra} (over $\Bbbk$) consists of a family of $\Bbbk$-algebras $H = \{ (H_g, M_g, i_g) \}_{g\in G}$ endowed with a family $\Delta = \{\Delta_{g,h}:H_{gh}\to H_g\otimes H_h\}_{g,h\in G}$ of algebra morphisms called the \emph{comultiplication}, an algebra morphism $\epsilon:H_1\to \Bbbk$ called the \emph{counit}, and a family $S = \{S_g :H_g\to H_{g^{-1}}\}_{g\in G}$ of $\Bbbk$-linear maps called the \emph{antipode} such that, for all $g,h,k\in G$, the following axioms are satisfied:

    \begin{enumerate}[{Axiom} 1:]
    \item (Coassociativity)
    
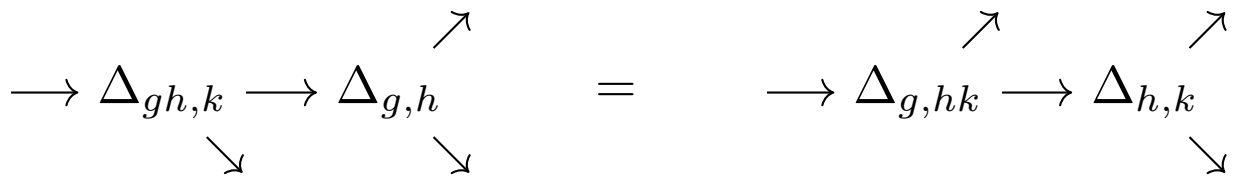
\begin{center}
        \begin{tikzpicture}
            \node at (0,0) (DL) {$\Delta_{gh,k}$};
            \node at (1.5,0) (DR) {$\Delta_{g,h}$};
            \draw[<-] (DL) -- ++(-1,0);
            \draw[->] (DL) -- (DR);
            \draw[->] (DL) -- ++(-45:0.75);
            \foreach \x in {45,-45} {
                \draw[->] (DR) -- ++(\x:0.75);
            }
            \node at (3,0) {$=$};
            \begin{scope}[shift = {(5,0)}]
                \node at (0,0) (DL) {$\Delta_{g,hk}$};
                \node at (1.5,0) (DR) {$\Delta_{h,k}$};
                \draw[<-] (DL) -- ++(-1,0);
                \draw[->] (DL) -- (DR);
                \draw[->] (DL) -- ++(45:0.75);
                \foreach \x in {45,-45} {
                    \draw[->] (DR) -- ++(\x:0.75);
                }
            \end{scope}
        \end{tikzpicture}
    \end{center}

    \item (Counit)
    
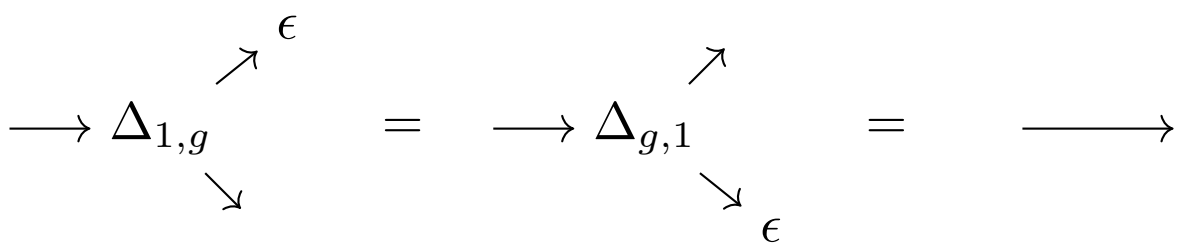
\begin{center}
        \begin{tikzpicture}
            \node at (0,0) (D) {$\Delta_{1,g}$};
            \node[above right = 0.25 of D] (e) {$\epsilon$};
            \draw[<-] (D) -- ++(-1,0);
            \draw[->] (D) -- ++(-45:0.75);
            \draw[->] (D) -- (e);
            \node at (1.6,0) {$=$};
            \begin{scope}[shift = {(3.2,0)}]
            \node at (0,0) (D) {$\Delta_{g,1}$};
            \node[below right = 0.25 of D] (e) {$\epsilon$};
            \draw[<-] (D) -- ++(-1,0);
            \draw[->] (D) -- ++(45:0.75);
            \draw[->] (D) -- (e);
            \end{scope}
            \node at (4.8,0) {$=$};
            \draw[->] (5.7,0) -- (6.7,0);
        \end{tikzpicture}
    \end{center}
    
    \item (Antipode)
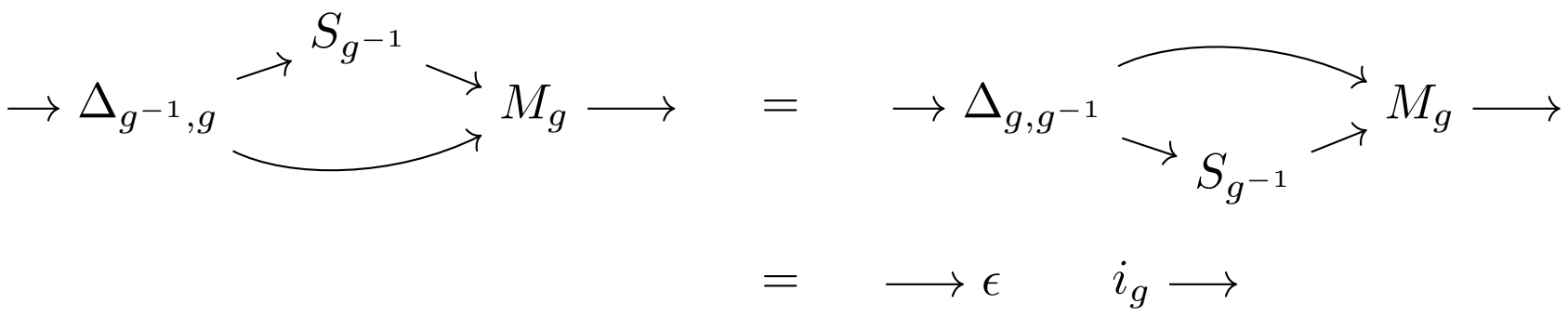
\begin{center}
        \begin{tikzpicture}
            \node at (0,0) (D1) {$\Delta_{g^{-1},g}$};
            \node at (1.5,0.5) (S1) {$S_{g^{-1}}$};
            \node at (2.75,0) (M1) {$M_g$};
            \draw[<-] (D1) -- ++(-1,0);
            \draw[->] (D1) -- (S1);
            \draw[->] (S1) -- (M1);
            \draw[->] (D1) .. controls +(1,-0.5) and +(-1,-0.5) .. (M1);
            \draw[->] (M1) -- ++(1,0);
            \node at (4.5,0) {$=$};
            \begin{scope}[shift = {(6.3,0)}]
                \node at (0,0) (D1) {$\Delta_{g,g^{-1}}$};
                \node at (1.5,-0.5) (S1) {$S_{g^{-1}}$};
                \node at (2.75,0) (M1) {$M_g$};
                \draw[<-] (D1) -- ++(-1,0);
                \draw[->] (D1) -- (S1);
                \draw[->] (S1) -- (M1);
                \draw[->] (D1) .. controls +(1,0.5) and +(-1,0.5) .. (M1);
                \draw[->] (M1) -- ++(1,0);
            \end{scope}
            \begin{scope}[shift = {(6,-1.25)}]
                \node at (-1.5,0) {$=$};
                \node at (0,0) (e) {$\epsilon$};
                \node at (1,0) (i) {$i_g$};
                \draw[<-] (e) -- ++(-0.75,0);
                \draw[->] (i) -- ++(0.75,0);
            \end{scope}
        \end{tikzpicture}
    \end{center}
    \end{enumerate}

    $H$ is \emph{involutory} if 
    \begin{center}
    \begin{tikzpicture}
        \node at (0,0) (S1) {$S_g$};
        \node at (1,0) (S2) {$S_{g^{-1}}$};
        \draw[<-] (S1) -- ++(-0.75,0);
        \draw[->] (S1) -- (S2);
        \draw[->] (S2) -- ++(0.75,0);
        \node at (2.5,0) {$=$};
        \draw[->] (3.25,0) -- (4.25,0);
    \end{tikzpicture}
    \end{center}
\end{dff}

Note that when $G = 1$, $H$ is an involutory Hopf algebra. In particular, restricting to the 1-component yields a Hopf algebra $(H_1,M_1, i_1, \Delta_{1,1},\epsilon, S_1)$. 

Since $H$ is finite-dimensional with dimension not divisible by the characteristic of $\Bbbk$ and involutory, then $H$ is semisimple and cosemisimple (cf. \cite{V02}). In particular, $\mathrm{dim}(H_1)\neq 0$.

We will use the following abbreviations (in light of (co)associativity)

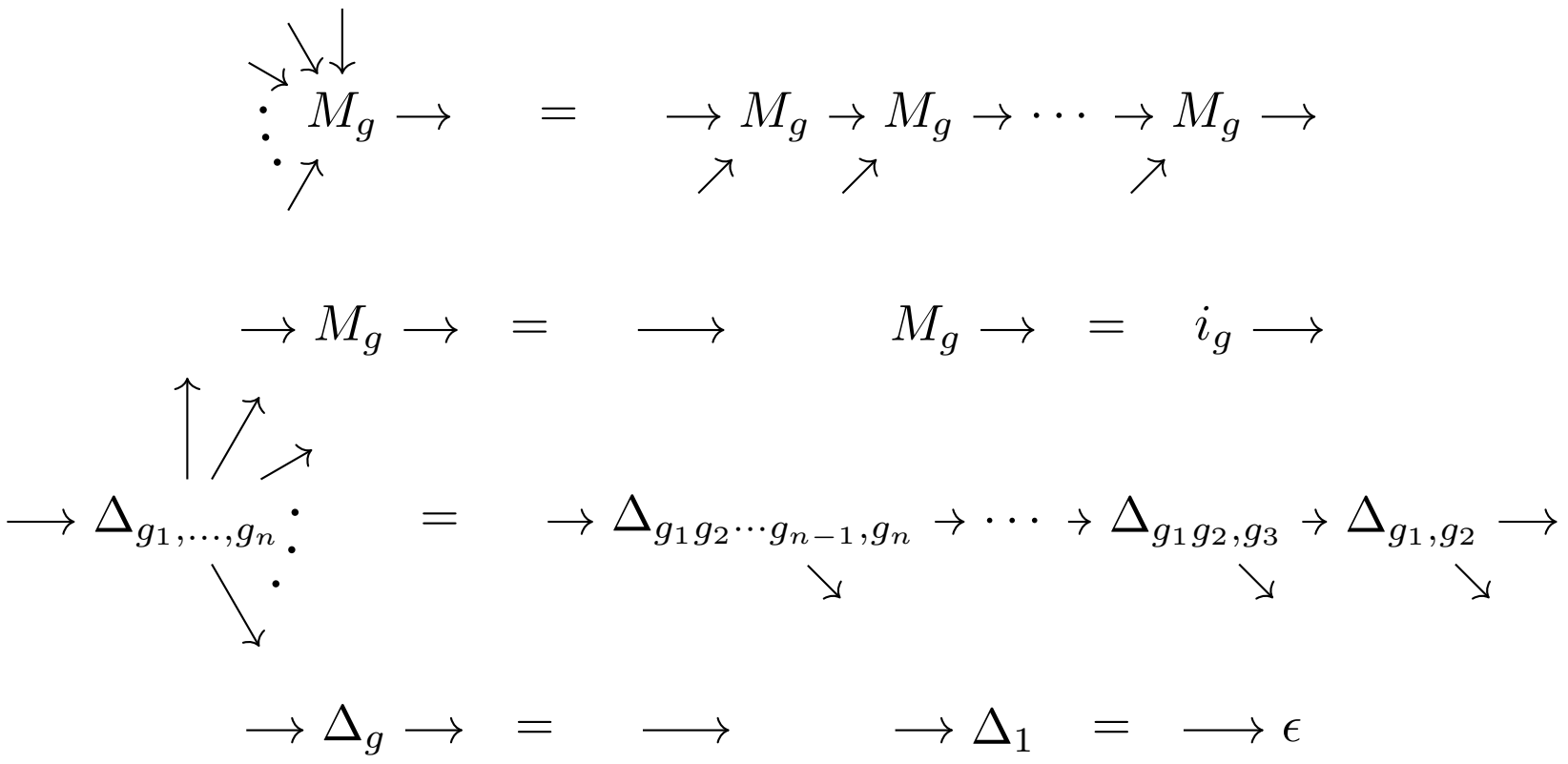
\begin{center}
    \begin{tikzpicture}
        \node at (0,0) (M0) {$M_g$};
        \draw[->] (M0) -- ++(0.75,0);
        \foreach \x in {90,120,150,240}
        {
            \draw[<-] (M0) -- ++(\x:0.75);
        }
        \foreach \x in {175,195,215}
        {
            \filldraw (\x:0.55cm) circle [radius = 0.5pt];
        }
        \node at (1.5,0) {$=$};
    \begin{scope}[shift = {(3,0)}]
        \node at (0,0) (M1) {$M_g$};
        \node at (1,0) (M2) {$M_g$};
        \node at (2,0) (dots) {$\cdots$};
        \node at (3,0) (M3) {$M_g$};
        \draw[<-] (M1) -- ++(-0.75,0);
        \draw[<-] (M1) -- ++(-135:0.75);
        \draw[<-] (M2) -- ++(-135:0.75);
        \draw[<-] (M3) -- ++(-135:0.75);
        \draw[->] (M1) -- (M2);
        \draw[->] (M2) -- (dots);
        \draw[->] (dots) -- (M3);
        \draw[->] (M3) -- ++(0.75,0);
    \end{scope}
    \end{tikzpicture}\vspace{0.5cm}
    
    \begin{tikzpicture}
        \node at (0,0) (M) {$M_g$};
        \draw[<-] (M) -- ++(-0.75,0);
        \draw[->] (M) -- ++(0.75,0);
        \node at (1.25,0) {$=$};
        \draw[->] (2,0) -- (2.6,0);
    \begin{scope}[shift = {(4,0)}]
        \node at (0,0) (M1) {$M_g$};
        \draw[->] (M1) -- ++(0.75,0);
        \node at (1.25,0) {$=$};
        \node at (2,0) (i) {$i_g$};
        \draw[->] (i) -- ++(0.75,0);
    \end{scope}
    \end{tikzpicture}

    \begin{tikzpicture}
        \node at (0,0) (D) {$\Delta_{g_1,\dots, g_n}$};
        \draw[<-] (D) -- ++(-1.25,0);
        \foreach \angle in {90,30,60,-60}
        {
            \draw[->] (D) -- ++(\angle:1);
        }
        \foreach \angle in {5,-15,-35}
        {
            \filldraw (\angle:0.75cm) circle [radius = 0.5pt];
        }
        \node at (1.75,0) {$=$};
    \begin{scope}[shift = {(4,0)}]
        \node at (0,0) (D1) {$\Delta_{g_1g_2\cdots g_{n-1},g_n}$};
        \node at (1.75,0) (dots) {$\cdots$};
        \node at (3,0) (D2) {$\Delta_{g_1g_2,g_3}$};
        \node at (4.5,0) (D3) {$\Delta_{g_1,g_2}$};
        \draw[<-] (D1) -- ++(-1.5,0);
        \draw[->] (D1) -- ++(-45:0.75);
        \draw[->] (D2) -- ++(-45:0.75);
        \draw[->] (D3) -- ++(-45:0.75);
        \draw[->] (D1) -- (dots);
        \draw[->] (dots) -- (D2);
        \draw[->] (D2) -- (D3);
        \draw[->] (D3) -- ++(1,0);
    \end{scope}
    \end{tikzpicture}\vspace{0.25cm}
    
    \begin{tikzpicture}
        \node at (0,0) (D) {$\Delta_g$};
        \draw[<-] (D) -- ++(-0.75,0);
        \draw[->] (D) -- ++(0.75,0);
        \node at (1.25,0) {$=$};
        \draw[->] (2,0) -- (2.6,0);
    \begin{scope}[shift = {(4,0)}]
        \node at (0.5,0) (D1) {$\Delta_1$};
        \draw[<-] (D1) -- ++(-0.75,0);
        \node at (1.25,0) {$=$};
        \node at (2.5,0) (e) {$\epsilon$};
        \draw[<-] (e) -- ++(-0.75,0);
    \end{scope}
    \end{tikzpicture}

    \end{center}

Note that if $H$ is a Hopf $G$-coalgebra, then finite-dimensionality implies its antipode is invertible (i.e. each $S_g$ is invertible). Then $H^{\mathrm{op}}$ is a new Hopf $G$-coalgebra with $(H^{\mathrm{op}})_g = H_g$, and multiplication $M^{\mathrm{op}} = \{M_g^{\mathrm{op}}\}_{g\in G}$, where $M_g^{\mathrm{op}}$ is the tensor

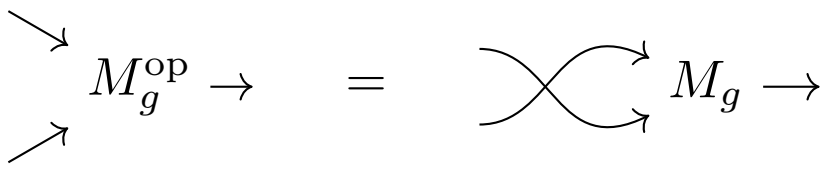
\begin{center}
    \begin{tikzpicture}
        \node at (0,0) (M) {$M_g^{\mathrm{op}}$};
        \foreach \angle in {150,210} {
        \draw[<-] (M) -- ++(\angle:1);
        }
        \draw[->] (M) -- ++(0.75,0);
        \node at (1.5,0) {$=$};
        \begin{scope}[shift = {(3.25,0)}]
            \node at (0.5,0) (M1) {$M_g$};
        \draw[->] (-1,-0.25) .. controls +(0.5,0) and +(-1,0.5) .. (M1);
        \draw[->] (-1,0.25) .. controls +(0.5,0) and +(-1,-0.5) .. (M1);
        \draw[->] (M1) -- ++(0.75,0);
        \end{scope}
    \end{tikzpicture}
\end{center}

The antipode is given by $S^{\mathrm{op}} = \{S_g^{\mathrm{op}} = (S_{g^{-1}})^{-1}\}_{g\in G}$, and all other tensors are kept the same. Similarly, we can define $H^{\mathrm{cop}}$, which is defined by setting $(H^{\mathrm{cop}})_g = H_{g^{-1}}$ with the comultiplication $\Delta_{g,h}^{\mathrm{cop}}$ given by the tensor

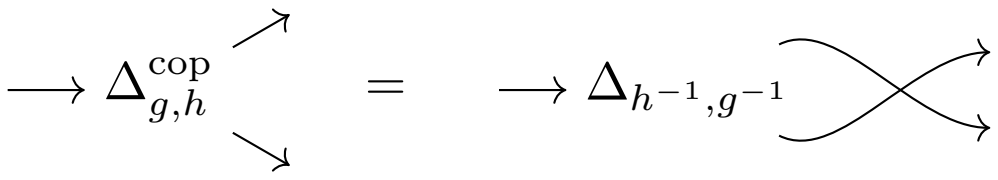
\begin{center}
    \begin{tikzpicture}
        \node at (0,0) (D) {$\Delta_{g,h}^{\mathrm{cop}}$};
        \foreach \angle in {30,-30} {
        \draw[->] (D) -- ++(\angle:1);
        }
        \draw[<-] (D) -- ++(-1,0);
        \node at (1.5,0) {$=$};
        \begin{scope}[shift = {(3,0)}]
            \node at (0.5,0) (D1) {$\Delta_{h^{-1},g^{-1}}$};
        \draw[->] (D1) .. controls +(1,0.5) and +(-0.5,0) .. (2.5,-0.25);
        \draw[->] (D1) .. controls +(1,-0.5) and +(-0.5,0) .. (2.5,0.25);
        \draw[<-] (D1) -- ++(-1.25,0);
        \end{scope}
    \end{tikzpicture}
\end{center}

Notice that $\Delta_{g,h}^{\mathrm{cop}}$ takes in an element of $H^{\mathrm{cop}}_{gh} = H_{h^{-1}g^{-1}}$, and outputs an element in $H^{\mathrm{cop}}_g \otimes H^{cop}_h = H_{g^{-1}} \otimes H_{h^{-1}}$, hence the labels are consistent with the conventions for Hopf $G$-coalgebras.

The antipode is given by $S^{\mathrm{cop}} = \{S_g^{\mathrm{cop}} = (S_{g})^{-1}\}_{g\in G}$, and all other tensors are kept the same.

In a Hopf $G$-coalgebra, the antipode $S$ is an anti-algebra morphism and satisfies:

\begin{center}
    \begin{tikzpicture}
        \node at (0,0) (S) {$S_{gh}$};
        \node at (1.5,0) (D) {$\Delta_{h^{-1},g^{-1}}$};
        \draw[<-] (S) -- ++(-0.75,0);
        \draw[->] (S) -- (D);
        \draw[->] (D) -- ++(30:1);
        \draw[->] (D) -- ++(-30:1);
        \node at (3.5,0) {$=$};
        \begin{scope}[shift = {(5.5,0)}]
            \node at (0,0) (D1) {$\Delta_{h^{-1},g^{-1}}^{\mathrm{cop}}$};
            \node at (1.5,0.5) (SU) {$S_h$};
            \node at (1.5,-0.5) (SL) {$S_g$};
            \draw[<-] (D1) -- ++(-1.25,0);
            \draw[->] (D1) -- (SU);
            \draw[->] (D1) -- (SL);
            \draw[->] (SU) -- ++(0.75,0);
            \draw[->] (SL) -- ++(0.75,0);
        \end{scope}
    \end{tikzpicture}
\end{center}

\begin{dff}
    A \emph{morphism} of Hopf $G$-coalgebras from $H$ to $H'$ is a family of algebra morphisms $f_g: H_g \to H_g'$ such that for all $g,h\in G$ \[(f_g\otimes f_h)\circ \Delta_{g,h} = \Delta'_{g,h} \circ f_{gh}\] \[\epsilon\circ f_1 = \epsilon'\] and \[S_g'\circ f_g = f_{g^{-1}}\circ S_g\]
\end{dff}

\begin{rmk}
    We note that if $G$ is trivial, then a morphism of Hopf $G$-coalgebras is a morphism of Hopf algebras.
\end{rmk}

\begin{lem}
    Let $H$ be an involutory Hopf $G$-coalgebra. Then the following tensors (called \emph{ladders}) are invertible:

    \begin{center}
        \begin{tikzpicture}
            \node at (0,0) (M1) {$M_g$};
            \node at (0,-2) (D1) {$\Delta_{g,h}$};
            \draw[<-] (M1) -- ++(-0.75,0);
            \draw[<-] (D1) -- ++(-0.75,0);
            \draw[->] (D1) -- (M1);
            \draw[->] (M1) -- ++(0.75,0);
            \draw[->] (D1) -- ++(0.75,0);
        \begin{scope}[shift = {(3,0)}]
            \node at (0,0) (M2) {$M_g$};
            \node at (0,-2) (D2) {$\Delta_{g^{-1},h}$};
            \node at (0,-1) (S2) {$S_{g^{-1}}$};
            \draw[<-] (M2) -- ++(-1,0);
            \draw[<-] (D2) -- ++(-1,0);
            \draw[->] (M2) -- ++(1,0);
            \draw[->] (D2) -- ++(1,0);
            \draw[->] (D2) -- (S2);
            \draw[->] (S2) -- (M2);
        \end{scope}
        \begin{scope}[shift = {(6,0)}]
            \node at (0,0) (M3) {$M_g$};
            \node at (0,-2) (D3) {$\Delta_{h,g}$};
            \draw[<-] (M3) -- ++(-0.75,0);
            \draw[->] (D3) -- ++(-0.75,0);
            \draw[->] (D3) -- (M3);
            \draw[->] (M3) -- ++(0.75,0);
            \draw[<-] (D3) -- ++(0.75,0);
        \end{scope}
        \begin{scope}[shift = {(9,0)}]
            \node at (0,0) (M4) {$M_g$};
            \node at (0,-2) (D4) {$\Delta_{h,g^{-1}}$};
            \node at (0,-1) (S4) {$S_{g^{-1}}$};
            \draw[<-] (M4) -- ++(-1,0);
            \draw[->] (D4) -- ++(-1,0);
            \draw[->] (M4) -- ++(1,0);
            \draw[<-] (D4) -- ++(1,0);
            \draw[->] (D4) -- (S4);
            \draw[->] (S4) -- (M4);
        \end{scope}
        \end{tikzpicture}\vspace{0.5cm}

        \begin{tikzpicture}
            \node at (0,0) (M1) {$M_g$};
            \node at (0,-2) (D1) {$\Delta_{g,h}$};
            \draw[->] (M1) -- ++(-0.75,0);
            \draw[<-] (D1) -- ++(-0.75,0);
            \draw[->] (D1) -- (M1);
            \draw[<-] (M1) -- ++(0.75,0);
            \draw[->] (D1) -- ++(0.75,0);
        \begin{scope}[shift = {(3,0)}]
            \node at (0,0) (M2) {$M_g$};
            \node at (0,-2) (D2) {$\Delta_{g^{-1},h}$};
            \node at (0,-1) (S2) {$S_{g^{-1}}$};
            \draw[->] (M2) -- ++(-1,0);
            \draw[<-] (D2) -- ++(-1,0);
            \draw[<-] (M2) -- ++(1,0);
            \draw[->] (D2) -- ++(1,0);
            \draw[->] (D2) -- (S2);
            \draw[->] (S2) -- (M2);
        \end{scope}
        \begin{scope}[shift = {(6,0)}]
            \node at (0,0) (M3) {$M_g$};
            \node at (0,-2) (D3) {$\Delta_{h,g}$};
            \draw[->] (M3) -- ++(-0.75,0);
            \draw[->] (D3) -- ++(-0.75,0);
            \draw[->] (D3) -- (M3);
            \draw[<-] (M3) -- ++(0.75,0);
            \draw[<-] (D3) -- ++(0.75,0);
        \end{scope}
        \begin{scope}[shift = {(9,0)}]
            \node at (0,0) (M4) {$M_g$};
            \node at (0,-2) (D4) {$\Delta_{h,g^{-1}}$};
            \node at (0,-1) (S4) {$S_{g^{-1}}$};
            \draw[->] (M4) -- ++(-1,0);
            \draw[->] (D4) -- ++(-1,0);
            \draw[<-] (M4) -- ++(1,0);
            \draw[<-] (D4) -- ++(1,0);
            \draw[->] (D4) -- (S4);
            \draw[->] (S4) -- (M4);
        \end{scope}
        \end{tikzpicture}
    \end{center}
\end{lem}


\begin{proof} Here is an example; the rest are left up to the reader.
\begin{center}
    \begin{tikzpicture}
            \node at (0,0) {$M_g$};
            \node at (0,-2) {$\Delta_{g,h}$};
            \draw[->] (0,-1.7) -- (0,-0.3);
            \draw[->] (-0.8,0) -- (-0.4,0);
            \draw[->] (0.4,0) -- (1.1,0);
            \draw[->] (-1,-2) -- (-0.6,-2);
        \begin{scope}[shift = {(1.5,0)}]
            \node at (0,0) {$M_g$};
            \node at (0.1,-2) {$\Delta_{g^{-1},gh}$};
            \draw[->] (0.4,0) -- (0.8,0);
            \draw[->] (-1,-2) -- (-0.6,-2);
            \draw[->] (0.8,-2) -- (1.2,-2);
            \node at (0,-1) {$S_{g^{-1}}$};
            \draw[->] (0,-1.7) -- (0,-1.3);
            \draw[->] (0,-0.7) -- (0,-0.3);
            \node at (2,-1) {$=$};
        \end{scope}
        \begin{scope}[shift = {(7.5,0)}]
            \node at (0.4,0) {$M_g$};
            \node at (-2,-2) {$\Delta_{1,h}$};
            \draw[->] (-2.8,-2) -- (-2.4,-2);
            \draw[->] (-2.8,0) -- (-0.1,0);
            \draw[->] (-1.6,-2) -- (1.2,-2);
            \draw[->] (0.8,0) -- (1.2,0);
        \begin{scope}[shift = {(-1.7,-1)}]
            \node at (-0.3,0) {$\Delta_{g,g^{-1}}$};
            \node at (1,-0.5) {$S_{g^{-1}}$};
            \node at (2.1,0) {$M_g$};
            \draw[->] (-0.3,-0.7) -- (-0.3,-0.3);
            \draw[->] (0.3,-0.1) -- (0.6,-0.3);
            \draw[->] (1.35,-0.35) -- (1.7,-0.1);
            \draw[->] (0.3,0.1) .. controls +(0.25,0.25) and +(-0.25,0.25) .. (1.7,0.1);
            \draw[->] (2.1,0.3) -- (2.1,0.7);
        \end{scope}
        \end{scope}
        \end{tikzpicture}\vspace{0.5cm}

        \begin{tikzpicture}
        \node at (2.4,-1) {$=$};
        \begin{scope}[shift = {(3.5,0)}]
            \draw[->] (0,0) -- (1,0);
            \draw[->] (0,-2) -- (1,-2);
        \end{scope}
    \end{tikzpicture}
\end{center}

\end{proof}

Dual to the notion of Hopf $G$-coalgebras is a Hopf $G$-algebra.
\begin{dff}
     A \emph{Hopf $G$-algebra} $H$ (over $\Bbbk$) is a family of $\Bbbk$-coalgebras $\{(H_g, \Delta_g, \epsilon_g)\}_{g\in G}$ endowed with a family $\{M_{g,h}:H_g\otimes H_h\to H_{gh}\}_{g,h\in G}$ of coalgebra morphisms called the \emph{multiplication}, a coalgebra morphism $i:\Bbbk\to H_1$ called the \emph{unit}, and a family $\{S_g:H_g\to H_{g^{-1}}\}_{g\in G}$ of $\Bbbk$-linear maps called the \emph{antipode} such that it satisfies the dual variants of the axioms of a Hopf $G$-coalgebra. Namely, the associativity, unit, and antipode axioms.

     A \emph{morphism} of Hopf $G$-algebras is a family of coalgebra morphisms which intertwines the multiplication, unit, and antipode.
\end{dff}

One can define left and right $G$-cointegrals for Hopf $G$-algebras analogously to left and right $G$-integrals for Hopf $G$-coalgebras. They satisfy dual versions of the results above.

There is a duality between Hopf $G$-algebras and Hopf $G$-coalgebras. Namely, if $H$ is a Hopf $G$-algebra, then we can obtain a Hopf $G$-coalgebra $\tilde{H}$ in the following way: set $\tilde{H}_g = (H_g)^*$, and let the structure tensors be \[\tilde{M}_g = (\Delta_g)^*,\qquad \tilde{i}_g = (\epsilon_g)^*\] \[\tilde{\Delta}_{g,h} = (M_{g,h})^*, \qquad \tilde{\epsilon} = i^*\] \[\tilde{S}_g = (S_{g^{-1}})^*\] We denote $\tilde H$ by $H^*$. We can similarly obtain a Hopf $G$-algebra from taking the dual of a Hopf $G$-coalgebra.

\subsection{Hopf crossed module-coalgebras}

\begin{dff}
    Given a crossed module $\chi:E\to G$, a \emph{$\chi$-action} on a Hopf $G$-coalgebra $H = \{H_g\}_{g\in G}$ is a family \[ \phi = \{\phi_{g,e}:H_g\to H_{\chi(e)g}\}_{(g,e)\in G\times E}\] of $\Bbbk$-algebra homomorphisms, which we denote by a dot on an arrow in our tensor diagram notation:
    
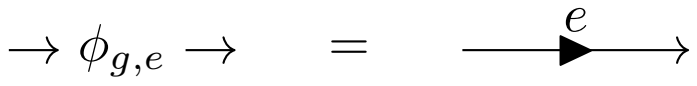
\begin{center}
        \begin{tikzpicture}
            \node at (0,0) (phi) {$\phi_{g,e}$};
            \draw[<-] (phi) -- ++(-0.75,0);
            \draw[->] (phi) -- ++(0.75,0);
            \node at (1.5,0) {$=$};
            \begin{scope}[shift = {(3,0)}]
                \draw[->] (-0.75,0) -- coordinate[pos=0.5](A) (0.75,0);
                \node at (A) {$\blacktriangleright$};
                \node[above] at (A) {$e$};
            \end{scope}
        \end{tikzpicture}
    \end{center}

    Note the incoming portion of the arrow indicates $H_g$ while the outgoing portion of the arrow indicates $H_{\chi(e)g}$.

    These homomorphisms must satisfy the following relations for all $g,h\in G$, $e,f\in E$:

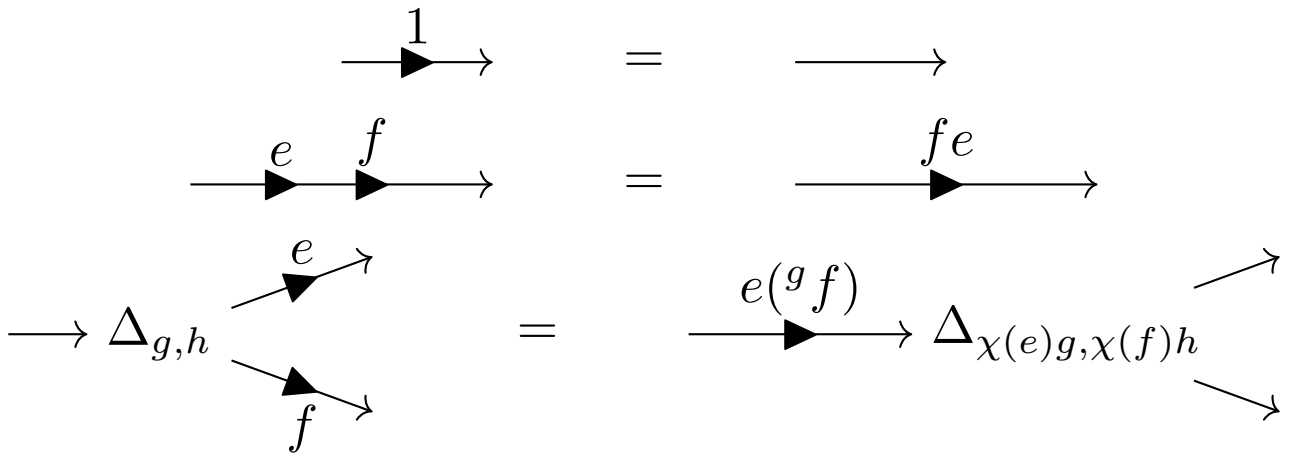
    \begin{center}
        \begin{tikzpicture}
            \draw[->] (-0.5,0) -- coordinate[pos=0.5](A) (0.5,0);
            \node at (A) {$\blacktriangleright$};
            \node[above] at (A) {$1$};
            \node at (1.5,0) {$=$};
            \draw[->] (2.5,0) -- (3.5,0);
        \end{tikzpicture}

        \begin{tikzpicture}
            \draw[->] (-1,0) -- coordinate[pos=0.3](A) coordinate[pos=0.6](B) (1,0);
            \node at (A) {$\blacktriangleright$};
            \node at (B) {$\blacktriangleright$};
            \node[above] at (A) {$e$};
            \node[above] at (B) {$f$};
            \node at (2,0) {$=$};
            \draw[->] (3,0) -- coordinate[pos=0.5](C) (5,0);
            \node at (C) {$\blacktriangleright$};
            \node[above] at (C) {$fe$};
        \end{tikzpicture}

        \begin{tikzpicture}
            \node at (0,0) (D) {$\Delta_{g,h}$};
            \draw[<-] (D) -- ++(-1,0);
            \draw[->] (D) -- coordinate[pos=0.5](A) ++(20:1.5);
            \draw[->] (D) -- coordinate[pos=0.5](B) ++(-20:1.5);
            \node at (A) {\rotatebox{20}{$\blacktriangleright$}};
            \node at (B) {\rotatebox{-20}{$\blacktriangleright$}};
            \node[above] at (A) {$e$};
            \node[below] at (B) {$f$};
            \node at (2.5,0) {$=$};
            \node at (6,0) (D2) {$\Delta_{\chi(e)g,\chi(f)h}$};
            \draw[<-] (D2) -- coordinate[pos=0.5](C) ++(-2.5,0);
            \draw[->] (D2) -- ++(20:1.5);
            \draw[->] (D2) -- ++(-20:1.5);
            \node at (C) {$\blacktriangleright$};
            \node[above] at (C) {$e ({}^gf)$};
        \end{tikzpicture}
    \end{center}
\end{dff}

Note that these axioms imply that $\phi_{g,e}$ is an isomorphism with inverse \[\phi_{g,e}^{-1} = \phi_{\chi(e)g,e^{-1}}\]

We say a $\chi$-action is \emph{trivial} if $\phi_{g,e} = \Id_{H_g}$ for all $g\in G$ and $e\in E$.

\begin{dff}
    A \emph{Hopf $\chi$-coalgebra} over $\Bbbk$ is a Hopf $G$-coalgebra over $\Bbbk$ endowed with a $\chi$-action. A \emph{morphism} $f:H\to H'$ of Hopf $\chi$-coalgebras is a morphism of the underlying Hopf $G$-coalgebras such that $f_{\chi(e)g}\circ \phi_{g,e} = \phi'_{g,e}\circ f_g$.
\end{dff}

\begin{xmp}~

    \begin{enumerate}
        \item Let $G$ be a discrete group. Then the trivial map $1\to G$ is a crossed module, and any $(1\to G)$-action for a Hopf $G$-coalgebra is trivial. Thus a Hopf $(1\to G)$-coalgebra is a Hopf $G$-coalgebra.

        \item Let $E$ be an abelian group. Then the trivial map $E\to 1$ is a crossed module. Any Hopf $(E\to 1)$-coalgebra is then a Hopf algebra $H$ endowed with an action $\phi:E\to \mathrm{Aut}_H$ by algebra and bicomodule automorphisms. I.e. \[\Delta\phi_e = (\phi_e\otimes \Id_H)\Delta = (\Id_H\otimes \phi_e)\Delta\]

        \item Let $\chi:E\to G$ be a crossed module and $H$ a Hopf algebra. Let $\rho:G\to \mathrm{Aut}_{\mathrm{Alg}}(H)$ be a group homomorphism from $G$ to the algebra automorphisms of $H$. For each $g\in G$, set $H_g = H$ as an algebra. Then $H_\chi^\rho = \{A_g\}_{g\in G}$ is a Hopf $\chi$-coalgebra with counit $\epsilon:H_1\to \Bbbk$ and with coproduct $\Delta^\rho$, antipode $S^\rho$ and $\chi$-action $\phi$ defined by
        \[\Delta^\rho_{g,h} = (\rho_g\otimes \rho_h)\Delta \rho_{(gh)^{-1}}:H_{gh}\to H_g\otimes H_h\]
        \[S^\rho_g = \rho_g S \rho_g:H_{g^{-1}}\to H_g\]
        \[\phi_{g,e} = \rho_{\chi(e)}:H_g\to H_{\chi(e)g}\]
    \end{enumerate}
\end{xmp}

\begin{lem}
    Let $H$ be a Hopf $\chi$-coalgebra. Then the following are also Hopf $\chi$-coalgebras:
    \begin{itemize}
        \item $H^{\mathrm{op}}$, with $\phi^{\mathrm{op}}_{g,e} = \phi_{g,e}$
        \item $H^{\mathrm{cop}}$, with $\phi^{\mathrm{cop}}_{g,e} = \phi_{g^{-1},{}^{g^{-1}}e^{-1}}$
    \end{itemize}
\end{lem}

\begin{lem}[\cite{vir2023crossedmodulescoalgebras} Lemma 7.1]
    Let $H = \{H_g\}_{g\in G}$ be a Hopf $\chi$-coalgebra with antipode $S = \{S_g\}_{g\in G}$. Then 

    \begin{center}
        \begin{tikzpicture}
            \node at (0,0) (S1) {$S_{g\chi(e)}$};
            \draw[<-] (S1) -- coordinate[pos = 0.5](A) ++(-1.5,0);
            \draw[->] (S1) -- coordinate[pos=0.5](B) ++(1.5,0);
            \node at (A) {$\blacktriangleright$};
            \node at (B) {$\blacktriangleright$};
            \node[above] at (A) {${}^g e$};
            \node[above] at (B) {$e$};
            \node at (2.5,0) {$=$};
            \node at (4.5,0) (S2) {$S_g$};
            \draw[<-] (S2) -- ++(-1,0);
            \draw[->] (S2) -- ++(1,0);
        \end{tikzpicture}
    \end{center}
\end{lem}

There is also a dual notion of Hopf $\chi$-coalgebra. That is, a \emph{Hopf $\chi$-algebra}. A Hopf $\chi$-algebra is a Hopf $G$-algebra with a family of coalgebra morphisms \[\phi = \{\phi_{g,e}:H_g\to H_{\chi(e)g}\}_{(g,e)\in G\times E}\] satisfying dual axioms to those for a Hopf $\chi$-coalgebra. The dual of a Hopf $\chi$-coalgebra is a Hopf $\chi$-algebra.

\begin{dff}
    A \emph{left $\chi$-integral} in a Hopf $\chi$-coalgebra $H$ is a family of $\Bbbk$-linear forms $\lambda = \{\lambda_{g}\}_{g\in G}$, $\lambda_{g}\in H_g^*$ such that for any $g,h\in G$ and $e\in E$,
    \begin{center}
        \begin{tikzpicture}
            \node at (-0.2,0) {$\Delta_{g,h}$};
                \foreach \angle in {30,-30}
                {
                    \draw[->] (\angle:0.3) -- (\angle:0.6);
                }
                \draw[->] (-1,0) -- (-0.7,0);
                \node at (1,-0.4) {$\lambda_{h}$};
                \node at (1.6,0) {$=$};
                \draw[->] (2.3,0) -- (2.6,0);
                \node at (3.2,0) {$\lambda_{gh}$};
                \node at (4.1,0) {$i_g$};\
                \draw[->] (4.4,0) -- (4.7,0);
        \end{tikzpicture}

        \begin{tikzpicture}
            \node at (0,0) (mu1) {$\lambda_{\chi(e)g}$};
            \draw[<-] (mu1) -- coordinate[pos=0.5] (A) ++(-2,0);
            \node at (A) {$\blacktriangleright$};
            \node[above] at (A) {$e$};
            \node at (1.5,0) {$=$};
            \node at (3.5,0) (mu2) {$\lambda_{g}$};
            \draw[<-] (mu2) -- ++(-1,0);
        \end{tikzpicture}
    \end{center}

    Similarly one can define a \emph{right $\chi$-integral}. Since $H_1$ forms a Hopf algebra, we can define \emph{left} (resp. right) \emph{cointegrals}, which are elements $\Lambda\in H_1$ such that
    \begin{center}
        \begin{tikzpicture}
            \node at (0.1,0) {$M_1$};
                \foreach \angle in {150,210}
                {
                    \draw[->] (\angle:0.6) -- (\angle:0.3);
                }
                \draw[->] (0.5,0) -- (0.8,0);
                \node at (-0.9,-0.4) {$\Lambda$};
                \node at (1.4,0) {$=$};
                \draw[->] (2,0) -- (2.3,0);
                \node at (2.6,0) {$\epsilon$};
                \node at (3.1,0) {$\Lambda$};\
                \draw[->] (3.4,0) -- (3.7,0);
        \end{tikzpicture}
    \end{center}
\end{dff}

We will say that a left (resp. right) $\chi$-integral for $H$ is \emph{nonzero} if $\lambda_{g}$ is nonzero for some $g\in G$. By \cite[Lemma 3.1]{V02}, any non-zero left (resp. right) $G$-integral has $\lambda_{1} \neq 0$, and hence $\lambda_{g}\neq 0$ for all $g$ with $H_g \neq 0$. This implies the same for $\chi$-integrals. The space of left (resp. right) $\chi$-integrals in a finite-dimensional Hopf $\chi$-coalgebra is one-dimensional (\cite[Theorem 9.2]{vir2023crossedmodulescoalgebras}) and it is clear that for an involutory Hopf $\chi$-algebra, every right $\chi$-integral is also a left $\chi$-integral.

\begin{lem}
    Let $H$ be an involutory Hopf $\chi$-coalgebra and let $\lambda$ and $\Lambda$ be a nonzero $\chi$-integral and a nonzero cointegral, respectively, then
    
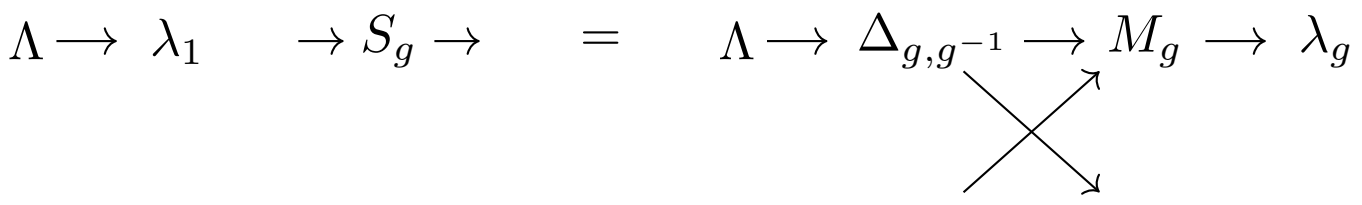
\begin{center}
        \begin{tikzpicture}
            \node at (-2.4,0) {$\Lambda$};
            \draw[->] (-2.2,0) -- (-1.8,0);
            \node at (-1.4,0) {$\lambda_1$};
            \draw[->] (-0.6,0) -- (-0.3,0);
            \node at (0,0) {$S_g$};
            \draw[->] (0.3,0) -- (0.6,0);
            \node at (1.4,0) {$=$};
            \begin{scope}[shift = {(2.6,0)}]
                \draw[->] (-0.1,0) -- (0.3,0);
                \node at (-0.3,0) {$\Lambda$};
                \node at (1,0) {$\Delta_{g,g^{-1}}$};
                \draw[->] (1.6,0) -- (2,0);
                \node at (2.4,0) {$M_g$};
                \draw[->] (2.8,0) -- (3.2,0);
                \node at (3.6,0) {$\lambda_g$};
                \draw[->] (1.2,-1) -- (2.1,-0.2);
                \draw[->] (1.2,-0.2) -- (2.1,-1);
            \end{scope}
        \end{tikzpicture}
    \end{center}
\end{lem}

\begin{proof}
    We begin by putting a ladder on the right-hand side:

    
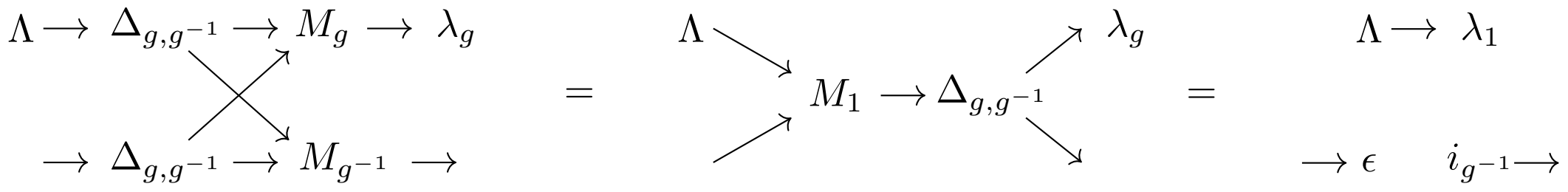
\begin{center}
        \begin{tikzpicture}
                \draw[->] (-0.1,0) -- (0.3,0);
                \node at (-0.3,0) {$\Lambda$};
                \node at (1,0) {$\Delta_{g,g^{-1}}$};
                \draw[->] (1.6,0) -- (2,0);
                \node at (2.4,0) {$M_g$};
                \draw[->] (2.8,0) -- (3.2,0);
                \node at (3.6,0) {$\lambda_g$};
                \draw[->] (1.2,-1) -- (2.1,-0.2);
                \draw[->] (1.2,-0.2) -- (2.1,-1);
                \node at (1,-1.2) {$\Delta_{g,g^{-1}}$};
                \draw[->] (1.6,-1.2) -- (2,-1.2);
                \node at (2.6,-1.2) {$M_{g^{-1}}$};
                \draw[->] (-0.1,-1.2) -- (0.3,-1.2);
                \draw[->] (3.2,-1.2) -- (3.6,-1.2);
                \node at (4.7,-0.6) {$=$};
                \begin{scope}[shift = {(6,0)}]
                    \draw[->] (-0.1,0) -- (0.6,-0.4);
                    \draw[->] (-0.1,-1.2) -- (0.6,-0.8);
                \node at (-0.3,0) {$\Lambda$};
                \node at (2.4,-0.6) {$\Delta_{g,g^{-1}}$};
                \draw[->] (1.4,-0.6) -- (1.8,-0.6);
                \node at (1,-0.6) {$M_1$};
                \draw[->] (2.7,-0.4) -- (3.2,0);
                \node at (3.6,0) {$\lambda_g$};
                \draw[->] (2.7,-0.8) -- (3.2,-1.2);
                \end{scope}
                \end{tikzpicture}\vspace{0.5cm}
                \begin{tikzpicture}
                \node at (4.5,-0.6) {$=$};
                \node at (6,0) {$\Lambda$};
                \draw[->] (6.2,0) -- (6.6,0);
                \node at (7,0) {$\lambda_1$};
                \node at (6,-1.2) {$\epsilon$};
                \draw[->] (5.4,-1.2) -- (5.8,-1.2);
                \node at (7,-1.2) {$i_{g^{-1}}$};
                \draw[->] (7.3,-1.2) -- (7.7,-1.2);
        \end{tikzpicture}
    \end{center}

    Applying the inverse ladder then yields the result.
\end{proof}

\begin{cor}\label{trace_antipode_inv}
    $\lambda_{g^{-1}}\circ S_g = \lambda_g$ and  $S_1\circ \Lambda = \Lambda$
\end{cor}

Additionally, when $gh = 1$, $\Lambda$ is cyclically symmetric, i.e. we have $\Delta_{g,h}(\Lambda) = \tau \Delta_{h,g}(\Lambda)$, where $\tau$ is the flip map (see \cite{V_Ginvariants} for more details).

The representation categories of involutory Hopf $\chi$-coalgebras over an algebraically closed field have the natural structure of a $chi$-fusion category \cite[Theorem 8.3]{vir2023crossedmodulescoalgebras}. We expect that, as in \cite{cattrisectioninvariants}, the invariant in this paper can be extended to triples of $\chi$-fusion categories.

\subsection{Hopf crossed-module-triplets}

As in \cite{CCC22} and \cite{BridgesHopfGCoalgebras}, we will utilize a structure which combines a Hopf crossed-module-algebra and two Hopf crossed-module-coalgebras to form the algebraic structure needed for our invariant. The construction can be thought of as a crossed version of the definition in \cite{BridgesHopfGCoalgebras}.

\begin{dff}
    Let $\chi:E\to G$ be a crossed module. A \emph{Hopf $\chi$-pair of Hopf $\chi$-coalgebras} (abbreviated to Hopf $\chi$-pair) is a triple $(H,H',\langle\_\rangle)$ where $H$ and $H'$ are Hopf $\chi$-coalgebras and $\langle\_\rangle$ is a bilinear form $H_1\otimes H'_1\to \Bbbk$ on the identity sectors such that the induced map $H_1\to (H'_1)^{*,\mathrm{cop}}$ is a Hopf algebra morphism. We say it is \emph{involutory} if each $H$ and $H'$ is involutory.
\end{dff}

\begin{dff}
    Let $\chi:E\to G$ be a crossed module. A \emph{Hopf $\chi$-doublet} is a triple $(H,H',\langle \_\rangle)$ where $H$ is a Hopf $\chi$-algebra, $H'$ is a Hopf $\chi$-coalgebra, and $\langle \_\rangle $ is a bilinear form $H\otimes H'\to \Bbbk$ such that the induced map $H\to (H')^{*,\mathrm{cop}}$ is a Hopf $\chi$-algebra morphism. We say it is \emph{involutory} if each $H$ and $H'$ is involutory.
\end{dff}

Note that here saying the induced map is a Hopf $\chi$-algebra morphism says that for each $x\in H_g$ and each $e\in E$, \[\langle \phi_{g,e}(x),\_\rangle = (\phi_{g,e}^{\mathrm{cop}})^*(\langle x, \_\rangle) = (\phi_{g^{-1},{}^{g^{-1}}e^{-1}})^*(\langle x, \_\rangle)\]

\begin{rmk}
    We remark that if $\chi:1\to 1$ is the trivial crossed module, the notion of a Hopf $\chi$-pair and a Hopf $\chi$-doublet agree and match the definition of a Hopf doublet in \cite[Definition 2.10]{CCC22}. Additionally, if $E$ is trivial, then the notions of a Hopf $\chi$-pair and a Hopf $\chi$-doublet agree with the definition of a Hopf $G$-pair and Hopf $G$-doublet in \cite{BridgesHopfGCoalgebras}.
\end{rmk}

From here on we assume that all Hopf $\chi$-coalgebras and algebras are involutory unless otherwise stated.

\begin{lem}
    Let $(H,H',\langle\_\rangle)$ be a Hopf $\chi$-pair or a Hopf $\chi$-doublet. Then the following are as well:
    \begin{itemize}
        \item $(H^{\mathrm{op}},(H')^{\mathrm{cop}},\langle\_\rangle')$ where $\langle\_\rangle'_g = \langle\_\rangle_{g^{-1}}$
        \item $(H^{\mathrm{cop}},(H')^{\mathrm{op}},\langle\_\rangle)$
    \end{itemize}
    If $(H,H',\langle\_\rangle)$ is a Hopf $\chi$-pair, then the following are as well:
    \begin{itemize}
        \item $(H^{\mathrm{op},\mathrm{cop}},H',\langle\_\rangle)$
        \item $(H,(H')^{\mathrm{op},\mathrm{cop}},\langle\_\rangle)$
    \end{itemize}
\end{lem}

\begin{proof}
    This follows from \cite{BridgesHopfGCoalgebras} and a short verification of the $\chi$-action.
\end{proof}

For a Hopf $\chi$-pair $(H^\alpha,H^\beta,\langle\_\rangle)$ and any $g,h\in G$, we will use the following notation:
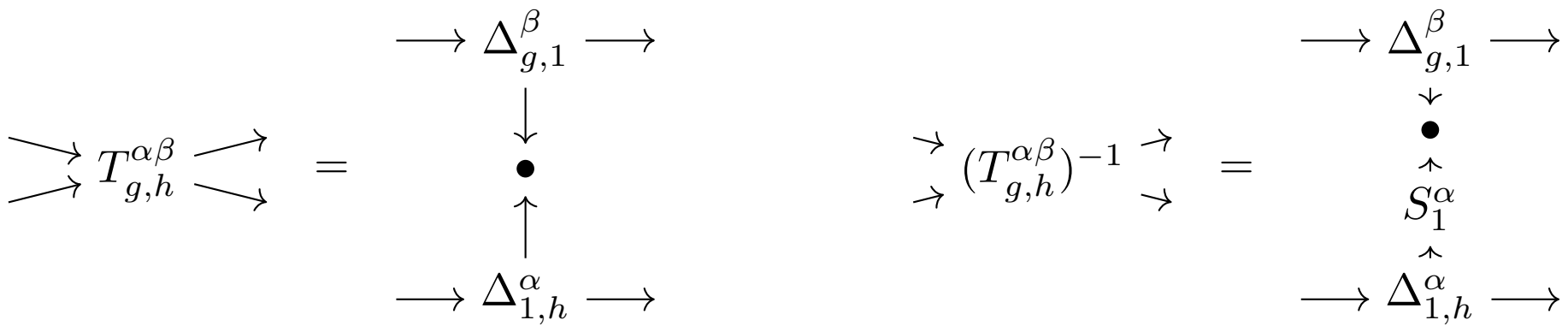
\begin{center}
    \begin{tikzpicture}
        \node at (0,0) (T) {$T^{\alpha\beta}_{g,h}$};
        \draw[->] (T) -- ++(1,0.25);
        \draw[->] (T) -- ++(1,-0.25);
        \draw[<-] (T) -- ++(-1,0.25);
        \draw[<-] (T) -- ++(-1,-0.25);
        \node at (1.5,0) {$=$};
        \begin{scope}[shift = {(3,0)}]
            \node at (0,1) (DU) {$\Delta^\beta_{g,1}$};
            \node at (0,-1) (DL) {$\Delta^\alpha_{1,h}$};
            \node at (0,0) (B) {$\bullet$};
            \draw[<-] (DU) -- ++(-1,0);
            \draw[<-] (DL) -- ++(-1,0);
            \draw[->] (DU) -- ++(1,0);
            \draw[->] (DL) -- ++(1,0);
            \draw[->] (DU) -- (B);
            \draw[->] (DL) -- (B);
        \end{scope}
        \begin{scope}[shift = {(7,0)}]
        \node at (0,0) (T) {$(T^{\alpha\beta}_{g,h})^{-1}$};
        \draw[->] (T) -- ++(1,0.25);
        \draw[->] (T) -- ++(1,-0.25);
        \draw[<-] (T) -- ++(-1,0.25);
        \draw[<-] (T) -- ++(-1,-0.25);
        \node at (1.5,0) {$=$};
        \begin{scope}[shift = {(3,0)}]
            \node at (0,1) (DU) {$\Delta^\beta_{g,1}$};
            \node at (0,-1) (DL) {$\Delta^\alpha_{1,h}$};
            \node at (0,0.3) (B) {$\bullet$};
            \node at (0,-0.3) (S) {$S^\alpha_1$};
            \draw[<-] (DU) -- ++(-1,0);
            \draw[<-] (DL) -- ++(-1,0);
            \draw[->] (DU) -- ++(1,0);
            \draw[->] (DL) -- ++(1,0);
            \draw[->] (DU) -- (B);
            \draw[->] (DL) -- (S);
            \draw[->] (S) -- (B);
        \end{scope}
        \end{scope}
    \end{tikzpicture}
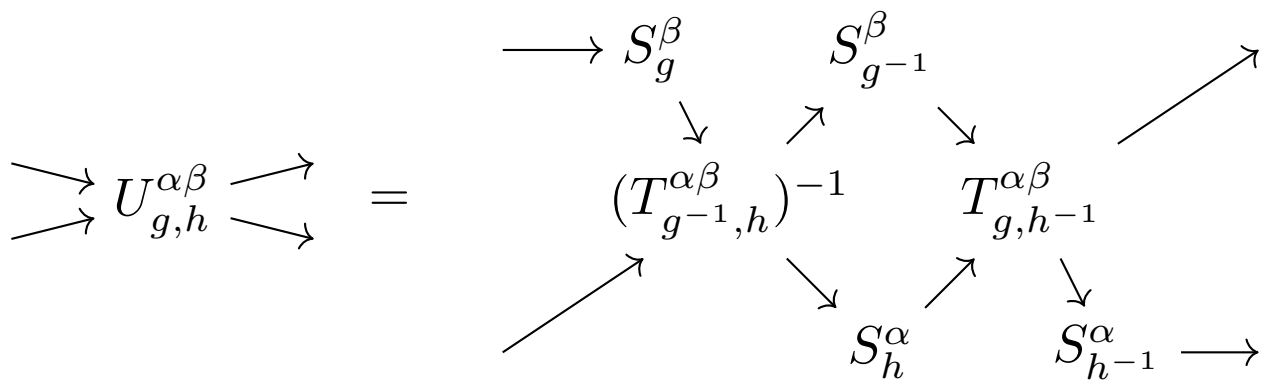
\vspace{0.5cm}

    \begin{tikzpicture}
        \node at (0,0) (U) {$U^{\alpha\beta}_{g,h}$};
        \draw[->] (U) -- ++(1,0.25);
        \draw[->] (U) -- ++(1,-0.25);
        \draw[<-] (U) -- ++(-1,0.25);
        \draw[<-] (U) -- ++(-1,-0.25);
        \node at (1.5,0) {$=$};
        \begin{scope}[shift = {(3.75,0)}]
            \node at (0,0) (TI) {$(T^{\alpha\beta}_{g^{-1},h})^{-1}$};
            \node at (2,0) (T) {$T^{\alpha\beta}_{g,h^{-1}}$};
            \node at (-0.5,1) (SUL) {$S^\beta_g$};
            \node at (1,1) (SUR) {$S^\beta_{g^{-1}}$};
            \node at (1,-1) (SBL) {$S^\alpha_h$};
            \node at (2.5,-1) (SBR) {$S^\alpha_{h^{-1}}$};
            \draw[<-] (SUL) -- ++(-1,0);
            \draw[<-] (TI) -- ++(-1.5,-1);
            \draw[->] (SUL) -- (TI);
            \draw[->] (TI) -- (SUR);
            \draw[->] (SUR) -- (T);
            \draw[->] (TI) -- (SBL);
            \draw[->] (SBL) -- (T);
            \draw[->] (T) -- (SBR);
            \draw[->] (T) -- ++(1.5,1);
            \draw[->] (SBR) -- ++(1,0);
        \end{scope}
    \end{tikzpicture}
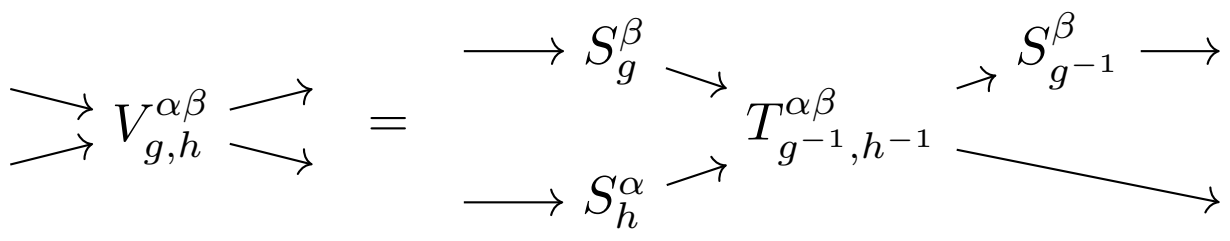
\vspace{0.5cm}

    \begin{tikzpicture}
        \node at (0,0) (V) {$V^{\alpha\beta}_{g,h}$};
        \draw[->] (V) -- ++(1,0.25);
        \draw[->] (V) -- ++(1,-0.25);
        \draw[<-] (V) -- ++(-1,0.25);
        \draw[<-] (V) -- ++(-1,-0.25);
        \node at (1.5,0) {$=$};
        \begin{scope}[shift = {(4,0)}]
            \node at (0.5,0) (T) {$T^{\alpha\beta}_{g^{-1},h^{-1}}$};
            \node at (-1,0.5) (SUL) {$S^\beta_g$};
            \node at (-1,-0.5) (SBL) {$S^\alpha_h$};
            \node at (2,0.5) (SUR) {$S^\beta_{g^{-1}}$};
            \draw[<-] (SUL) -- ++(-1,0);
            \draw[<-] (SBL) -- ++(-1,0);
            \draw[->] (SUL) -- (T);
            \draw[->] (SBL) -- (T);
            \draw[->] (T) -- (SUR);
            \draw[->] (SUR) -- ++(1,0);
            \draw[->] (T) -- ++(2.5,-0.5);
        \end{scope}
    \end{tikzpicture}
\end{center}

\begin{lem}\label{TVU_lem}
    Let $(H^\alpha, H^\beta, \langle\_\rangle)$ be an involutory Hopf $\chi$-pair. Then for any $g,h\in G$ the tensors above satisfy the following relations
    
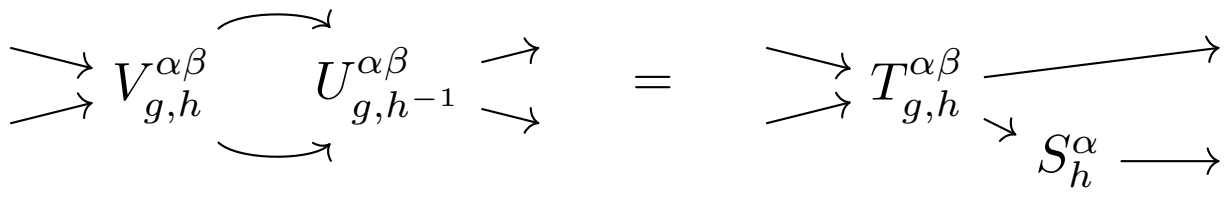
\begin{center}
        \begin{tikzpicture}
            \node at (0,0) (V) {$V^{\alpha\beta}_{g,h}$};
            \node at (1.5,0) (U) {$U^{\alpha\beta}_{g,h^{-1}}$};
            \draw[<-] (V) -- ++(-1,0.25);
            \draw[<-] (V) -- ++(-1,-0.25);
            \draw[->] (V) .. controls +(0.5,0.5) and +(-0.5,0.5).. (U);
            \draw[->] (V) .. controls +(0.5,-0.5) and +(-0.5,-0.5) .. (U);
            \draw[->] (U) -- ++(1,0.25);
            \draw[->] (U) -- ++(1,-0.25);
            \node at (3.25,0) {$=$};
            \begin{scope}[shift = {(5,0)}]
                \node at (0,0) (T) {$T^{\alpha\beta}_{g,h}$};
                \node at (1,-0.5) (S) {$S^\alpha_h$};
                \draw[<-] (T) -- ++(-1,0.25);
                \draw[<-] (T) -- ++(-1,-0.25);
                \draw[->] (T) -- (S);
                \draw[->] (T) -- ++(2,0.25);
                \draw[->] (S) -- ++(1,0);
            \end{scope}
        \end{tikzpicture}
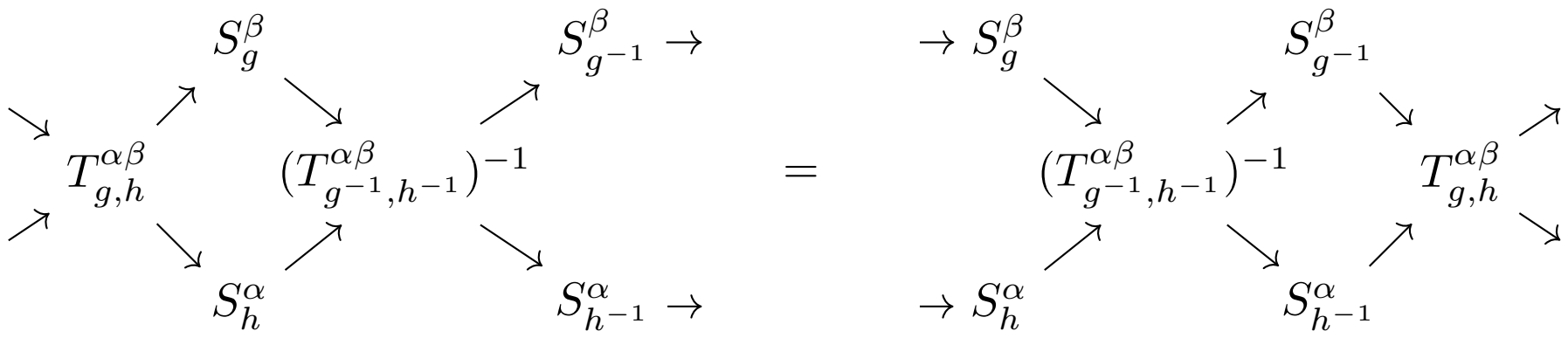
\vspace{0.5cm}

        \begin{tikzpicture}
            \node at (-0.25,0) (T1) {$T^{\alpha\beta}_{g,h}$};
            \node at (2,0) (TI1) {$(T^{\alpha\beta}_{g^{-1},h^{-1}})^{-1}$};
            \node at (0.75,1) (SUL) {$S^\beta_g$};
            \node at (0.75,-1) (SBL) {$S^\alpha_h$};
            \node at (3.5,1) (SUR) {$S^\beta_{g^{-1}}$};
            \node at (3.5,-1) (SBR) {$S^\alpha_{h^{-1}}$};
            \draw[<-] (T1) -- ++(-0.75,0.5);
            \draw[<-] (T1) -- ++(-0.75,-0.5);
            \draw[->] (T1) -- (SUL);
            \draw[->] (T1) -- (SBL);
            \draw[->] (SUL) -- (TI1);
            \draw[->] (SBL) -- (TI1);
            \draw[->] (TI1) -- (SUR);
            \draw[->] (TI1) -- (SBR);
            \draw[->] (SUR) -- ++(0.75,0);
            \draw[->] (SBR) -- ++(0.75,0);
            \node at (5,0) {$=$};
            \begin{scope}[shift = {(8,0)}]
            \node at (-0.25,0) (TI1) {$(T^{\alpha\beta}_{g^{-1},h^{-1}})^{-1}$};
            \node at (2,0) (T1) {$T^{\alpha\beta}_{g,h}$};
            \node at (-1.5,1) (SUL) {$S^\beta_g$};
            \node at (-1.5,-1) (SBL) {$S^\alpha_h$};
            \node at (1,1) (SUR) {$S^\beta_{g^{-1}}$};
            \node at (1,-1) (SBR) {$S^\alpha_{h^{-1}}$};
            \draw[->] (T1) -- ++(0.75,0.5);
            \draw[->] (T1) -- ++(0.75,-0.5);
            \draw[<-] (T1) -- (SUR);
            \draw[<-] (T1) -- (SBR);
            \draw[->] (SUL) -- (TI1);
            \draw[->] (SBL) -- (TI1);
            \draw[->] (TI1) -- (SUR);
            \draw[->] (TI1) -- (SBR);
            \draw[<-] (SUL) -- ++(-0.6,0);
            \draw[<-] (SBL) -- ++(-0.6,0);
            \end{scope}
        \end{tikzpicture}
    \end{center}
\end{lem}

\begin{dff}
    Given a Hopf $\chi$-pair $(H,H',\langle\_\rangle)$, define the \emph{Drinfeld Double} $D(H,H')$ to be the Hopf $G$-coalgebra with the following structure: As a vector space, it is graded with grading $D(H,H')_g = H_g\otimes H'_g$, and has structure tensors
    
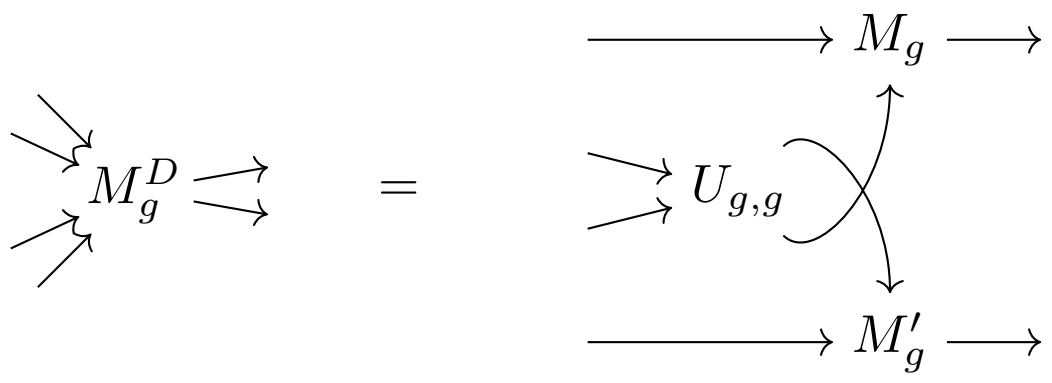
\begin{center}
        \begin{tikzpicture}
            \node at (0,0) {$M^D_g$};
            \foreach \angle in {155,-135} {
                \draw[->] (\angle:0.9) -- (\angle:0.4);
            }
            \foreach \angle in {135,-155} {
                \draw[->] (\angle:0.9) -- (\angle:0.4);
            }
            \draw[->] (10:0.4) -- (10:0.9);
            \draw[->] (-10:0.4) -- (-10:0.9);
            \node at (1.75,0) {$=$};
            \begin{scope}[shift = {(4,0)}]
                \node at (0,0) (U) {$U_{g,g}$};
                \node at (1,1) (MU) {$M_g$};
                \node at (1,-1) (ML) {$M'_g$};
                \draw[<-] (U) -- ++(-1,0.25);
                \draw[<-] (U) -- ++(-1,-0.25);
                \draw[<-] (MU) -- ++(-2,0);
                \draw[<-] (ML) -- ++(-2,0);
                \draw[->] (U) .. controls +(0.5,-0.5) and +(0,-1) .. (MU);
                \draw[->] (U) .. controls +(0.5,0.5) and +(0,1) .. (ML);
                \draw[->] (MU) -- ++(1,0);
                \draw[->] (ML) -- ++(1,0);
            \end{scope}
        \end{tikzpicture}

        
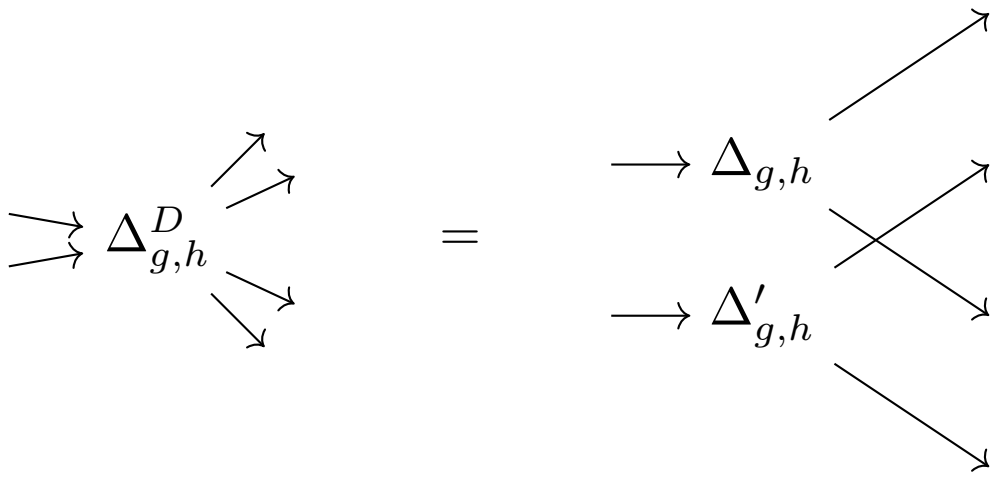
\begin{tikzpicture}
            \node at (0,0) {$\Delta^D_{g,h}$};
            \foreach \angle in {45,25,-45,-25} {
                \draw[<-] (\angle:1) -- (\angle:0.5);
            }
            \draw[<-] (10:-0.5) -- (10:-1);
            \draw[<-] (-10:-0.5) -- (-10:-1);
            \node at (2,0) {$=$};
            \begin{scope}[shift = {(4,0)}]
                \node at (0,0.5) (DT) {$\Delta_{g,h}$};
                \node at (0,-0.5) (DB) {$\Delta'_{g,h}$};
                \draw[->] (-1,0.5) -- (DT);
                \draw[->] (-1,-0.5) -- (DB);
                \draw[->] (DT) -- ++(1.5,1);
                \draw[->] (DT) -- ++(1.5,-1);
                \draw[->] (DB) -- ++(1.5,1);
                \draw[->] (DB) -- ++(1.5,-1);
            \end{scope}
        \end{tikzpicture}

        
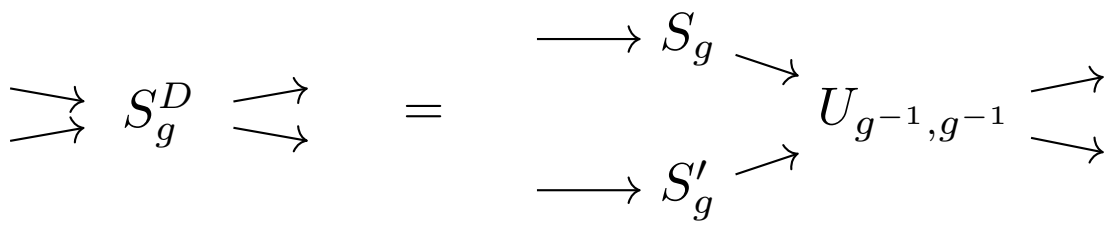
\begin{tikzpicture}
            \node at (0,0) {$S^D_{g}$};
            \foreach \angle in {170,-170} {
                \draw[->] (\angle:1) -- (\angle:0.5);
            }
            \draw[->] (10:0.5) -- (10:1);
            \draw[->] (-10:0.5) -- (-10:1);
            \node at (1.75,0) {$=$};
            \begin{scope}[shift = {(3.5,0)}]
                \node at (0,0.5) (SU) {$S_g$};
                \node at (0,-0.5) (SL) {$S'_g$};
                \node at (1.5,0) (U) {$U_{g^{-1},g^{-1}}$};
                \draw[<-] (SU) -- ++(-1,0);
                \draw[<-] (SL) -- ++(-1,0);
                \draw[->] (SU) -- (U);
                \draw[->] (SL) -- (U);
                \draw[->] (U) -- ++(1.25,0.25);
                \draw[->] (U) -- ++(1.25,-0.25);
            \end{scope}
        \end{tikzpicture}
    \end{center}

    The Drinfeld double $D(H,H')$ has a natural $\chi$-action given by $\phi^D_{g,e} = \phi_{g,e} \otimes \phi'_{g,e}$ turning it into a Hopf $\chi$-coalgebra.
\end{dff}

\begin{dff}\label{HopfChiTriplet_def}
    Let $\chi$ be a crossed module. A \emph{Hopf $\chi$-triplet} is a tuple \[(H^\alpha,H^\beta,H^\kappa,\langle \_\rangle ^{\kappa,\beta},\langle \_\rangle^{\alpha,\beta}, \langle\_\rangle^{\alpha,\kappa})\] where $H^\alpha$ is a Hopf $\chi$-algebra, $H^\beta$ and $H^\kappa$ are Hopf $\chi$-coalgebras such that:
    \begin{enumerate}[(a)]
        \item $(H^\kappa,H^\beta,\langle \_\rangle^{\kappa,\beta})$ is a Hopf $\chi$-pair
        \item $(H^\alpha, H^\beta,\langle\_\rangle^{\alpha,\beta})$ and $(H^\alpha, H^\kappa, \langle\_\rangle^{\alpha,\kappa})$ are Hopf $\chi$-doublets
        \item The family of maps $D(H^{\beta}, H^{\kappa})_g\to H^{\alpha,*}_g$ defined by:
        
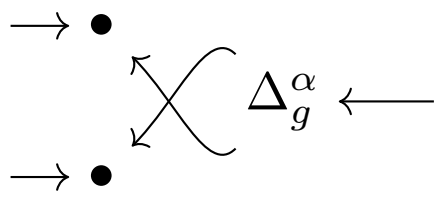
\begin{center}
            \begin{tikzpicture}
                \node at (0,0.5) (A) {$\bullet$};
                \node at (0,-0.5) (B) {$\bullet$};
                \draw[->] (-0.6,0.5) -- (A);
                \draw[->] (-0.6,-0.5) -- (B);
                \node at (1.2,0) (D) {$\Delta^\alpha_{g}$};
                \draw[<-] (A) .. controls +(0.5,-0.5) and +(-0.5,-0.5) .. (D);
                \draw[<-] (B) .. controls +(0.5,0.5) and +(-0.5,0.5) .. (D);
                \draw[<-] (D) -- (2.2,0);
            \end{tikzpicture}
        \end{center}
        form a Hopf $\chi$-coalgebra morphism
    \end{enumerate}
    We say that a Hopf $\chi$-triplet is \emph{involutory} if each $H^\alpha$, $H^\beta$, and $H^\kappa$ are involutory.

    A \emph{morphism} of Hopf $\chi$-triplets is a triple $(f^\alpha, f^\beta, f^\kappa)$ consisting of a morphism of Hopf $\chi$-algebras $f^\alpha$, and two morphisms of Hopf $\chi$-coalgebras $f^\beta$ and $f^\kappa$ which intertwine the bilinear forms.
\end{dff}

There is a fundamental lemma of Hopf $\chi$-triplets a la \cite[Lemma 2.19]{CCC22}, which we state here:

\begin{lem}[Fundamental Lemma of Hopf $\chi$-Triplets]\label{fundlemoftriplets_lem}
    Let $H^\alpha$ be a Hopf $\chi$-algebra, $H^\beta$ and $H^\kappa$ Hopf $\chi$-coalgebras, and $\langle\_\rangle^{\kappa,\beta}$, $\langle\_\rangle^{\alpha,\beta}$, and $\langle\_\rangle^{\alpha,\kappa}$ be bilinear forms all of which satisfy all but part (c) of definition \ref{HopfChiTriplet_def}, then the following are equivalent:
    \begin{enumerate}[(a)]
        \item $(H^\alpha,H^\beta,H^\kappa,\langle\_\rangle^{\kappa,\beta},\langle\_\rangle^{\alpha,\beta},\langle\_\rangle^{\alpha,\kappa})$ is a Hopf $\chi$-triplet
        \item The following equation holds:
        
            
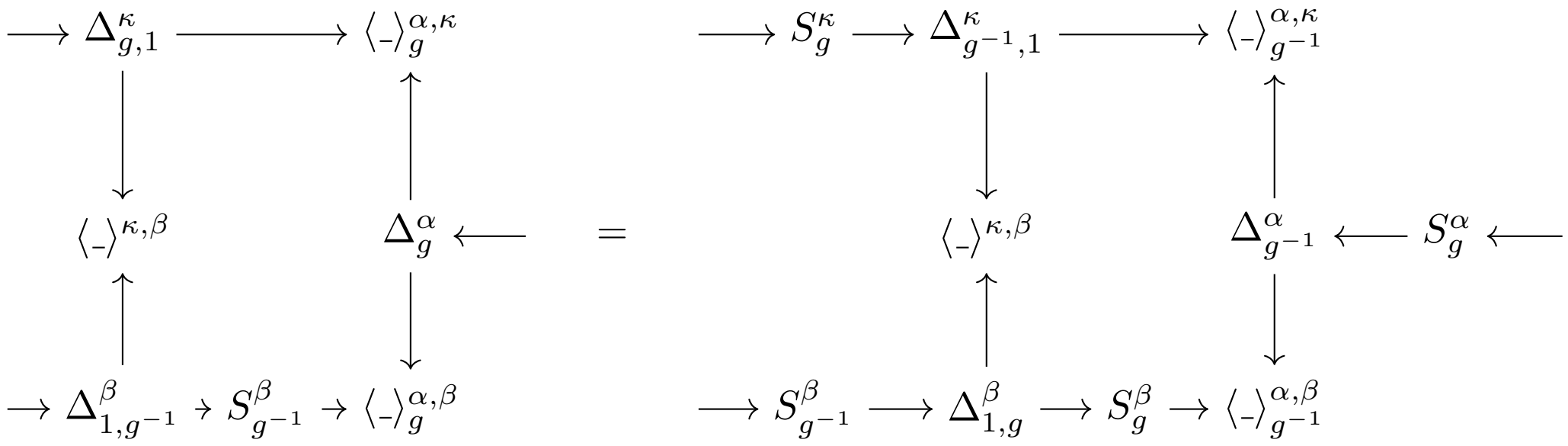
\begin{center}
                \begin{tikzpicture}
                    \node at (-1.25,1.75) (DUL) {$\Delta^\kappa_{g,1}$};
                    \node at (1.25,1.75) (BUR) {$\langle\_\rangle^{\alpha,\kappa}_g$};
                    \node at (-1.25,0) (BML) {$\langle\_\rangle^{\kappa,\beta}$};
                    \node at (-1.25,-1.5) (DBL) {$\Delta^\beta_{1,g^{-1}}$};
                    \node at (1.25,-1.5) (BBR) {$\langle\_\rangle^{\alpha,\beta}_{g}$};
                    \node at (1.25,0) (DMR) {$\Delta^\alpha_{g}$};
                    \node at (0,-1.5) (SB) {$S^\beta_{g^{-1}}$};
                    \draw[->] (DUL) -- (BUR);
                    \draw[->] (DUL) -- (BML);
                    \draw[->] (DMR) -- (BUR);
                    \draw[->] (DMR) -- (BBR);
                    \draw[->] (DBL) -- (BML);
                    \draw[->] (DBL) -- (SB);
                    \draw[->] (SB) -- (BBR);
                    \draw[<-] (DUL) -- ++(-1,0);
                    \draw[<-] (DBL) -- ++(-1,0);
                    \draw[<-] (DMR) -- ++(1,0);
                    \begin{scope}[shift = {(7.5,0)}]
                    \node at (-4.5,0) {$=$};
                    \node at (-1.25,1.75) (DUL) {$\Delta^\kappa_{g^{-1},1}$};
                    \node at (1.25,1.75) (BUR) {$\langle\_\rangle^{\alpha,\kappa}_{g^{-1}}$};
                    \node at (-1.25,0) (BML) {$\langle\_\rangle^{\kappa,\beta}$};
                    \node at (-1.25,-1.5) (DBL) {$\Delta^\beta_{1,g}$};
                    \node at (1.25,-1.5) (BBR) {$\langle\_\rangle^{\alpha,\beta}_{g^{-1}}$};
                    \node at (1.25,0) (DMR) {$\Delta^\alpha_{g^{-1}}$};
                    \node at (0,-1.5) (SB) {$S^\beta_{g}$};
                    \node at (-2.75,1.75) (SUL) {$S^\kappa_{g}$};
                    \node at (-2.75,-1.5) (SBL) {$S^\beta_{g^{-1}}$};
                    \node at (2.75,0) (SMR) {$S^\alpha_{g}$};
                    \draw[->] (DUL) -- (BUR);
                    \draw[->] (DUL) -- (BML);
                    \draw[->] (DMR) -- (BUR);
                    \draw[->] (DMR) -- (BBR);
                    \draw[->] (DBL) -- (BML);
                    \draw[->] (DBL) -- (SB);
                    \draw[->] (SB) -- (BBR);
                    \draw[<-] (DUL) -- (SUL);
                    \draw[<-] (DBL) -- (SBL);
                    \draw[<-] (DMR) -- (SMR);
                    \draw[<-] (SUL) -- ++(-1,0);
                    \draw[<-] (SBL) -- ++(-1,0);
                    \draw[<-] (SMR) -- ++(1,0);
                    \end{scope}
            \end{tikzpicture}
        \end{center}
        \item The following equation holds:

        
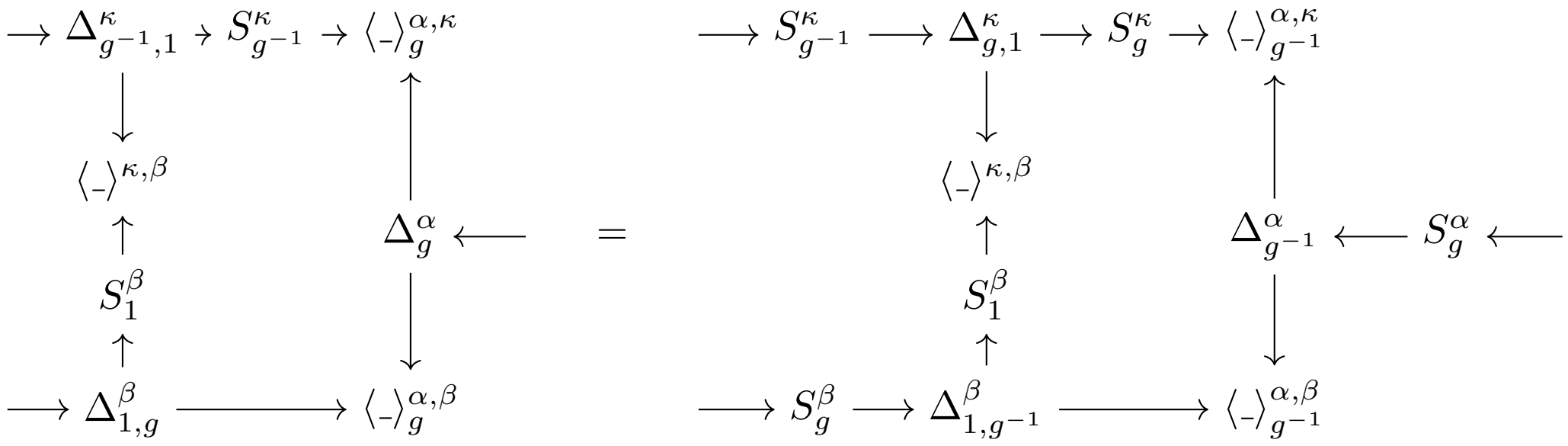
\begin{center}
            \begin{tikzpicture}
                    \node at (-1.25,1.75) (DUL) {$\Delta^\kappa_{g^{-1},1}$};
                    \node at (1.25,1.75) (BUR) {$\langle\_\rangle^{\alpha,\kappa}_g$};
                    \node at (-1.25,0.5) (BML) {$\langle\_\rangle^{\kappa,\beta}$};
                    \node at (-1.25,-1.5) (DBL) {$\Delta^\beta_{1,g}$};
                    \node at (1.25,-1.5) (BBR) {$\langle\_\rangle^{\alpha,\beta}_{g}$};
                    \node at (1.25,0) (DMR) {$\Delta^\alpha_{g}$};
                    \node at (0,1.75) (SU) {$S^\kappa_{g^{-1}}$};
                    \node at (-1.25,-0.5) (SL) {$S^\beta_1$};
                    \draw[->] (DUL) -- (SU);
                    \draw[->] (SU) -- (BUR);
                    \draw[->] (DUL) -- (BML);
                    \draw[->] (DMR) -- (BUR);
                    \draw[->] (DMR) -- (BBR);
                    \draw[->] (DBL) -- (SL);
                    \draw[->] (SL) -- (BML);
                    \draw[->] (DBL) -- (BBR);
                    \draw[<-] (DUL) -- ++(-1,0);
                    \draw[<-] (DBL) -- ++(-1,0);
                    \draw[<-] (DMR) -- ++(1,0);
                    \begin{scope}[shift = {(7.5,0)}]
                    \node at (-4.5,0) {$=$};
                    \node at (-1.25,1.75) (DUL) {$\Delta^\kappa_{g,1}$};
                    \node at (1.25,1.75) (BUR) {$\langle\_\rangle^{\alpha,\kappa}_{g^{-1}}$};
                    \node at (-1.25,0.5) (BML) {$\langle\_\rangle^{\kappa,\beta}$};
                    \node at (-1.25,-1.5) (DBL) {$\Delta^\beta_{1,g^{-1}}$};
                    \node at (1.25,-1.5) (BBR) {$\langle\_\rangle^{\alpha,\beta}_{g^{-1}}$};
                    \node at (1.25,0) (DMR) {$\Delta^\alpha_{g^{-1}}$};
                    \node at (0,1.75) (SU) {$S^\kappa_{g}$};
                    \node at (-1.25,-0.5) (SL) {$S^\beta_{1}$};
                    \node at (-2.75,1.75) (SUL) {$S^\kappa_{g^{-1}}$};
                    \node at (-2.75,-1.5) (SBL) {$S^\beta_{g}$};
                    \node at (2.75,0) (SMR) {$S^\alpha_{g}$};
                    \draw[->] (DUL) -- (SU);
                    \draw[->] (SU) -- (BUR);
                    \draw[->] (DUL) -- (BML);
                    \draw[->] (DMR) -- (BUR);
                    \draw[->] (DMR) -- (BBR);
                    \draw[->] (DBL) -- (SL);
                    \draw[->] (SL) -- (BML);
                    \draw[->] (DBL) -- (BBR);
                    \draw[<-] (DUL) -- (SUL);
                    \draw[<-] (DBL) -- (SBL);
                    \draw[<-] (DMR) -- (SMR);
                    \draw[<-] (SUL) -- ++(-1,0);
                    \draw[<-] (SBL) -- ++(-1,0);
                    \draw[<-] (SMR) -- ++(1,0);
                    \end{scope}
            \end{tikzpicture}
        \end{center}
    \end{enumerate}
\end{lem}

\begin{proof}
    This lemma follows from the Fundamental Lemma of Hopf $G$-Triplets (\cite[Lemma 2.3.3]{BridgesHopfGCoalgebras}) and the fact that all structure morphisms intertwine the $\chi$-action.
\end{proof}

\section{Invariants of crossed-module-colored trisection diagrams}
\label{sec:ColoredDiagramInvariants}

Let $\chi:E\to G$ be a crossed module. Let $T = (\Sigma, \alpha,\beta,\kappa)$ be a $\chi$-colored trisection diagram such that the color assigned to each $\alpha_i$ is $a_i\in G$ and the color assigned to $\kappa_j$ is $e_j\in E$. Orient each circle arbitrarily and provide base points to each circle arbitrarily. Let $\mcal H = (H^\alpha,H^\beta,H^\kappa,\langle \_\rangle ^{\kappa,\beta},\langle \_\rangle^{\alpha,\beta}, \langle\_\rangle^{\alpha,\kappa})$ be an involutory Hopf $\chi$-triplet over the ground field $\mbb k$. Let $\Lambda^\alpha = \{\Lambda^\alpha_g\}_{g\in G}$ be a right $\chi$-cointegral for $H^\alpha$. Let $\Lambda^\beta$ and $\Lambda^\kappa$ be right cointegrals for the Hopf algebras $H^\beta_1$, $H^\kappa_1$, respectively.

Then to an $\alpha$ curve $\alpha_i$ colored by $g_i\in G$, we assign the tensor

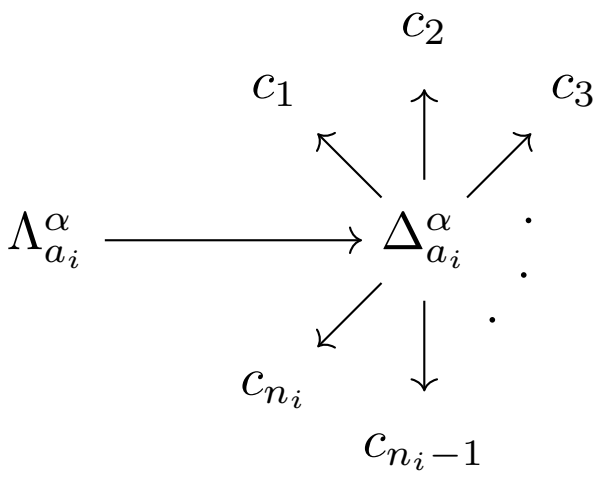
\begin{center}
    \begin{tikzpicture}
        \node at (0,0) (D) {$\Delta^\alpha_{a_i}$};
        \foreach \angle in {-135, -90,45,90,135} {
            \draw[->] (\angle:0.4) -- (\angle:1);
        }
        \node at (135:1.4) {$c_1$};
        \node at (90:1.4) {$c_2$};
        \node at (45:1.4) {$c_3$};
        \node at (-90:1.4) {$c_{n_i-1}$};
        \node at (-135:1.4) {$c_{n_i}$};
        \foreach \angle in {10, -20, -50} {
            \node at (\angle:0.7) {$\cdot$};
        }
        \node at (-2.5,0) (L) {$\Lambda^\alpha_{a_i}$};
        \draw[->] (L) -- (D);
    \end{tikzpicture}
\end{center}
where $c_k$ is the $k$th crossing encountered by traversing $\alpha_i$ from the base point along its orientation.

To each $\beta_j$, we assign the tensor
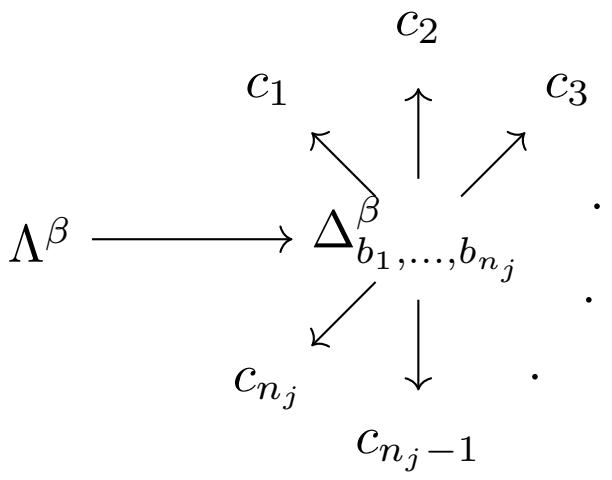
\begin{center}
    \begin{tikzpicture}
        \node at (0,0) (D) {$\Delta^\beta_{b_1,\dots ,b_{n_j}}$};
        \foreach \angle in {-135, -90,45,90,135} {
            \draw[->] (\angle:0.4) -- (\angle:1);
        }
        \node at (135:1.4) {$c_1$};
        \node at (90:1.4) {$c_2$};
        \node at (45:1.4) {$c_3$};
        \node at (-90:1.4) {$c_{n_j-1}$};
        \node at (-135:1.4) {$c_{n_j}$};
        \foreach \angle in {10, -20, -50} {
            \node at (\angle:1.2) {$\cdot$};
        }
        \node at (-2.5,0) (L) {$\Lambda^\beta$};
        \draw[->] (L) -- (D);
    \end{tikzpicture}
\end{center}
where $c_k$ is the $k$th crossing encountered by traversing $\beta_j$ from the base point along its orientation, and $b_k$ is defined as follows: $b_k = 1$ if $c_k$ is a crossing with a $\kappa$ curve, and if $c_k$ is a crossing of $\beta_j$ with $\alpha_l$, then $b_k = a_l^{\nu}$ where $\nu = 1$ if $c_k$ is a positive crossing, and $\nu = -1$ if $c_k$ is a negative crossing.

To each $\kappa_p$ colored by $e_p\in E$, say, assign the tensor
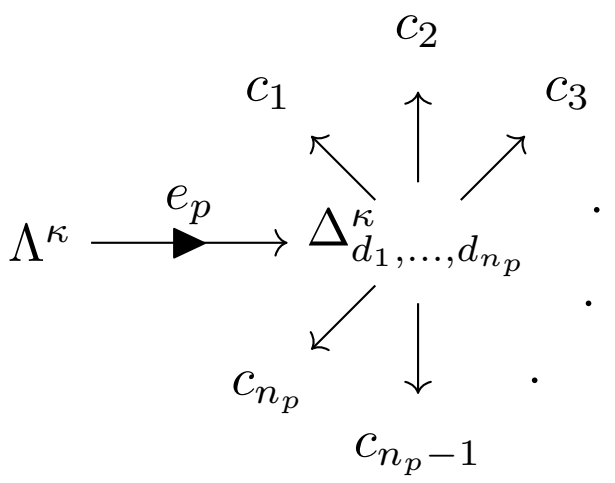
\begin{center}
    \begin{tikzpicture}
        \node at (0,0) (D) {$\Delta^\kappa_{d_1,\dots ,d_{n_p}}$};
        \foreach \angle in {-135, -90,45,90,135} {
            \draw[->] (\angle:0.4) -- (\angle:1);
        }
        \node at (135:1.4) {$c_1$};
        \node at (90:1.4) {$c_2$};
        \node at (45:1.4) {$c_3$};
        \node at (-90:1.4) {$c_{n_p-1}$};
        \node at (-135:1.4) {$c_{n_p}$};
        \foreach \angle in {10, -20, -50} {
            \node at (\angle:1.2) {$\cdot$};
        }
        \node at (-2.5,0) (L) {$\Lambda^\kappa$};
        \draw[->] (L) --coordinate[pos=0.5](a) (D);
        \node at (a) {$\blacktriangleright$};
        \node[above] at (a) {$e_p$};
    \end{tikzpicture}
\end{center}
where $c_k$ is the $k$th crossing encountered by traversing $\kappa_m$ from the basepoint along its orientation, and $b_k$ is defined as follows: $d_k = 1$ if $c_k$ is a crossing with a $\beta$ curve, and if $c_k$ is a crossing of $\kappa_m$ with $\alpha_l$, then $d_k = a_l^{\nu}$ where $\nu = 1$ if $c_k$ is a positive crossing, and $\nu = -1$ if $c_k$ is a negative crossing.

To each crossing of $\alpha_i$ with $\beta_j$, we contract via the tensor
\begin{center}
    \begin{tikzpicture}
        \node at (0,0) (S) {$(S^\beta_{a_i^{(-1)^\nu}})^{\nu}$};
        \node at (2,0) (B) {$\bullet$};
        \draw[->] (-2,0) -- (S);
        \draw[->] (S) -- (B);
        \draw[<-] (B) -- (3,0);
    \end{tikzpicture}
\end{center}
where $\nu = 0$ if the crossing is positive and $\nu = 1$ if the crossing is negative.

To each crossing of $\alpha_i$ with $\kappa_j$, we contract via the tensor
\begin{center}
    \begin{tikzpicture}
        \node at (0,0) (S) {$(S^\kappa_{a_i^{(-1)^\nu}})^{\nu}$};
        \node at (2,0) (B) {$\bullet$};
        \draw[->] (-2,0) -- (S);
        \draw[->] (S) -- (B);
        \draw[<-] (B) -- (3,0);
    \end{tikzpicture}
\end{center}
where $\nu = 0$ if the crossing is positive and $\nu = 1$ if the crossing is negative.

To each crossing of $\beta_i$ with $\kappa_j$, we contract via the tensor
\begin{center}
    \begin{tikzpicture}
        \node at (0,0) (S) {$(S^\beta_1)^{\nu}$};
        \node at (2,0) (B) {$\bullet$};
        \draw[->] (-2,0) -- (S);
        \draw[->] (S) -- (B);
        \draw[<-] (B) -- (3,0);
    \end{tikzpicture}
\end{center}
where $\nu = 0$ if the crossing is positive and $\nu = 1$ if the crossing is negative.

Define the \emph{trisection bracket} $\langle T\rangle^\chi_{\mcal H, \Lambda}$ to be the contraction of this tensor network, where $\Lambda = \{\Lambda^\alpha, \Lambda^\beta, \Lambda^\kappa\}$.

Let $T_{\mathrm{st}}$ be the standard $G$-colored genus 3 stabilized sphere trisection diagram. Then, using Sweedler's notation for the comultiplication $\Delta(x) = x^{(1)}\otimes x^{(2)}$, we have \[\langle T_{\mathrm{st}}\rangle^\chi_{\mcal H,\Lambda} = \langle (\Lambda^\alpha_1)^{(1)}, \Lambda^\beta\rangle^{\alpha,\beta} \langle (\Lambda^\alpha_1)^{(2)},\Lambda^\kappa\rangle^{\alpha,\kappa} \langle\Lambda^\kappa, (\Lambda^\beta)^{(1)}\rangle ^{\kappa,\beta}\langle \Lambda^\alpha_1 (\Lambda^\beta)^{(2)}\rangle^{\alpha,\beta} \langle \Lambda^\alpha_1,(\Lambda^\kappa)^{(1)}\rangle^{\alpha,\kappa}\langle (\Lambda^\kappa)^{(2)},\Lambda^\beta\rangle^{\kappa,\beta}\]

Note that since $\Lambda^\alpha$ is a $\chi$-cointegral, the bracket only depends on $\Lambda^\alpha_1$.

 Suppose that $z^3 -\langle T_{\mathrm{st}}\rangle^\chi_{ \mcal H, \Lambda}$ has a root $\zeta$ in the units $\mbb k^\times$ of the ground field. Set \[Z(T;\chi;\mcal H, \Lambda) = \zeta^{-g(\Sigma)}\langle T\rangle^\chi_{\mcal H, \Lambda}\] where $g(\Sigma)$ is the genus of the trisection surface.

\begin{thm}\label{thm:diagraminvariant}
    The number $Z(\bullet;\chi;\mcal H,\Lambda)$ is an invariant of $\chi$-colored trisection diagrams.
\end{thm}

\begin{proof}
    Surface diffeomorphism, and orientation reversal are clear. Isotopy follows from the Fundamental Lemma of Hopf $\chi$-triplets (see \cite{BridgesHopfGCoalgebras} for more details). Stabilization introduces a copy of $\zeta^3$ and increases the genus by 3, cancelling each other in the formula for $Z$. For a handle slide of an $\alpha$ curve across another $\alpha$ curve or a $\beta$ curve across another $\beta$ curve, see \cite{BridgesHopfGCoalgebras}. 

    We now show a move of the base point of a trisection curve. Moving the base point of an $\alpha$ or $\beta$ curve is resolved since cointegrals are cyclically symmetric. Suppose the base point of a $\kappa$ curve moves across a $\beta$ curve. Then we have

    
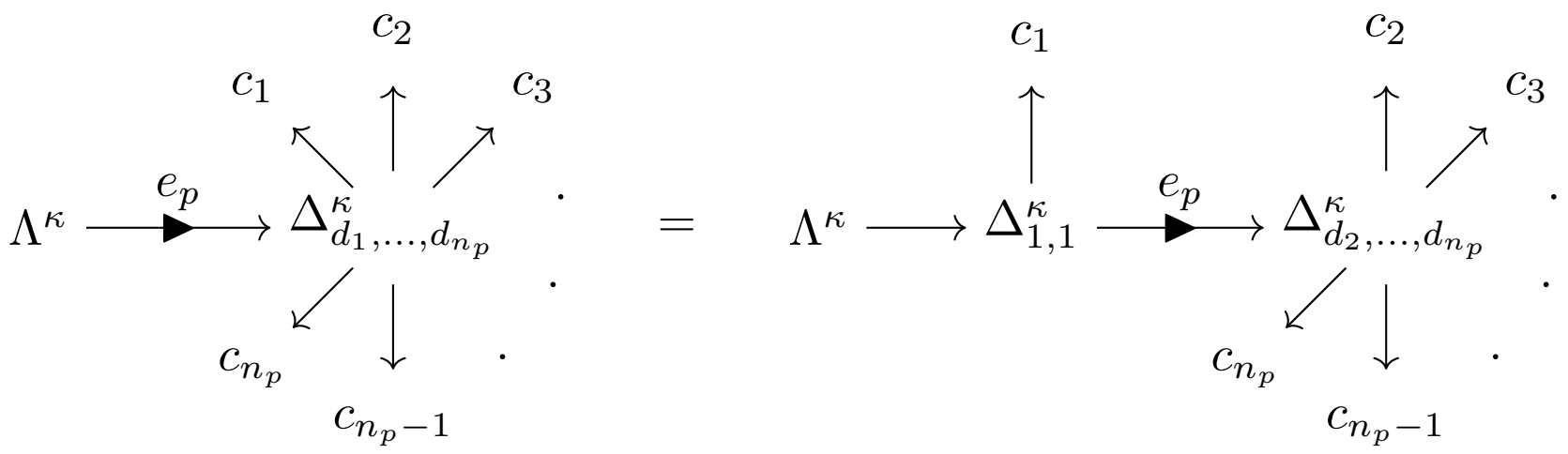
\begin{center}
    \begin{tikzpicture}
        \node at (0,0) (D) {$\Delta^\kappa_{d_1,\dots ,d_{n_p}}$};
        \foreach \angle in {-135, -90,45,90,135} {
            \draw[->] (\angle:0.4) -- (\angle:1);
        }
        \node at (135:1.4) {$c_1$};
        \node at (90:1.4) {$c_2$};
        \node at (45:1.4) {$c_3$};
        \node at (-90:1.4) {$c_{n_p-1}$};
        \node at (-135:1.4) {$c_{n_p}$};
        \foreach \angle in {10, -20, -50} {
            \node at (\angle:1.2) {$\cdot$};
        }
        \node at (-2.5,0) (L) {$\Lambda^\kappa$};
        \draw[->] (L) --coordinate[pos=0.5](a) (D);
        \node at (a) {$\blacktriangleright$};
        \node[above] at (a) {$e_p$};

        \node at (2,0) {$=$};

        \begin{scope}[shift = {(7,0)}]
            \node at (0,0) (D) {$\Delta^\kappa_{d_2,\dots ,d_{n_p}}$};
        \foreach \angle in {-135, -90,45,90} {
            \draw[->] (\angle:0.4) -- (\angle:1);
        }
        \node at (90:1.4) {$c_2$};
        \node at (45:1.4) {$c_3$};
        \node at (-90:1.4) {$c_{n_p-1}$};
        \node at (-135:1.4) {$c_{n_p}$};
        \foreach \angle in {10, -20, -50} {
            \node at (\angle:1.2) {$\cdot$};
        }
        \node at (-2.5,0) (D2) {$\Delta^\kappa_{1,1}$};
        \draw[->] (D2) --coordinate[pos=1.5] (b) ++(90:1);
        \node at (b) {$c_1$};
        \node at (-4,0) (L) {$\Lambda^\kappa$};
        \draw[->] (L) -- (D2);
        \draw[->] (D2) --coordinate[pos=0.5](a) (D);
        \node at (a) {$\blacktriangleright$};
        \node[above] at (a) {$e_p$};
        \end{scope}
    \end{tikzpicture}
\end{center}

where $c_1$ is the crossing with a $\beta$ curve, so that $d_1 = 1$. Then cyclic symmetry of $\Lambda^\kappa$ guarantees invariance.

If instead the crossing is with an $\alpha$ curve, say $\alpha_j$, recall that the color of the $\kappa$ curve $e$ gets replaced with ${}^{a_j} e$. Then the following representative calculation demonstrates invariance.

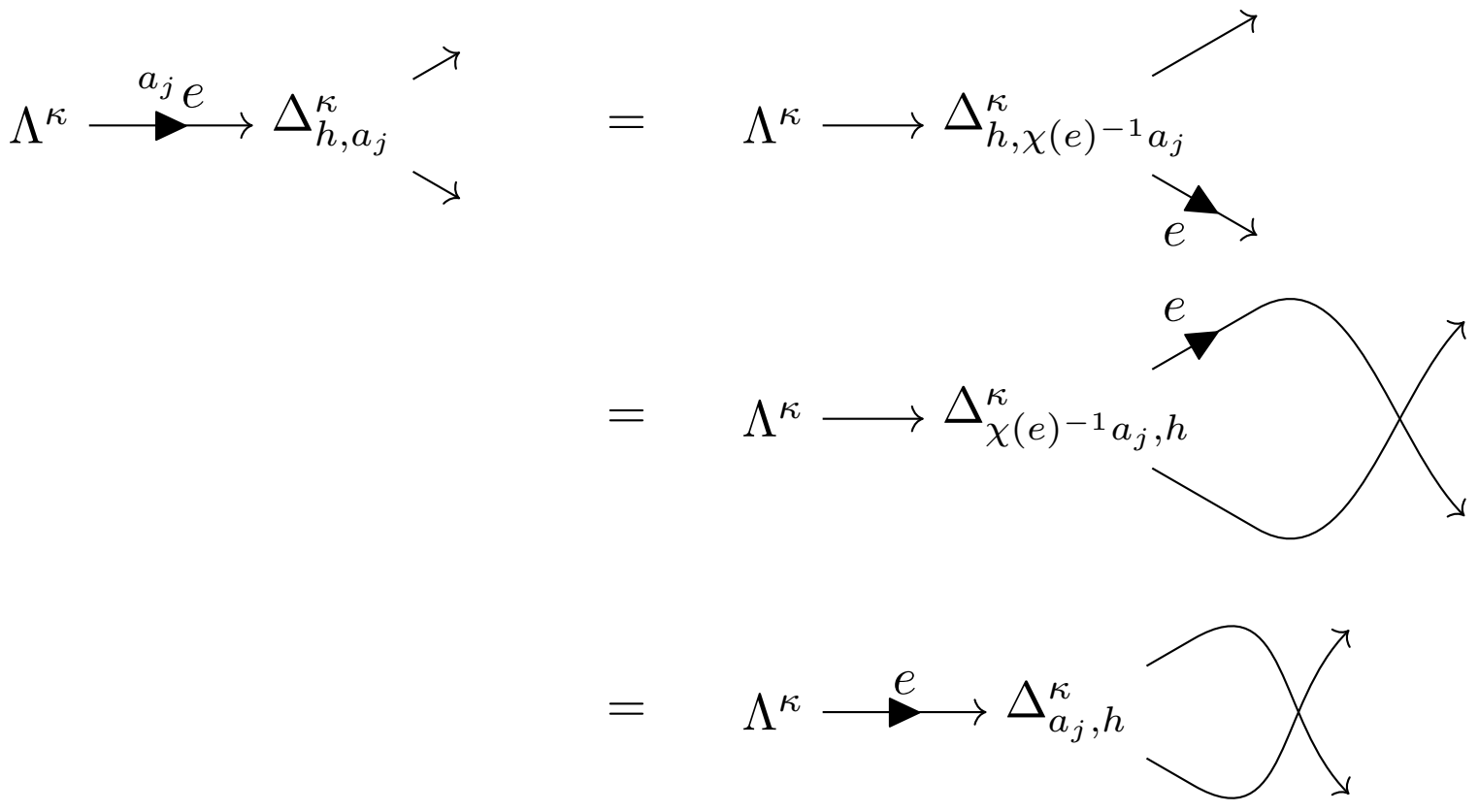
\begin{center}
    \begin{tikzpicture}
        \node at (0,0) (L) {$\Lambda^\kappa$};
        \node at (2,0) (D) {$\Delta^\kappa_{h,a_j}$};
        \draw[->] (L) --coordinate[pos = 0.5] (a) (D);
        \draw[->] (D) -- ++(30:1);
        \draw[->] (D) -- ++(-30:1);
        \node at (a) {$\blacktriangleright$};
        \node[above] at (a) {${}^{a_j} e$};

        \node at (4,0) {$=$};

        \begin{scope}[shift = {(5,0)}]
            \node at (0,0) (L) {$\Lambda^\kappa$};
        \node at (2,0) (D) {$\Delta^\kappa_{h,\chi(e)^{-1}a_j}$};
        \draw[->] (L) -- (D);
        \draw[->] (D) --coordinate[pos = 0.5] (a) ++(30:1.5);
        \draw[->] (D) --coordinate[pos = 0.5] (b) ++(-30:1.5);
        \node at (b) {\rotatebox{-30}{$\blacktriangleright$}};
        \node[below left] at (b) {$e$};
        \end{scope}
        
        \begin{scope}[shift = {(5,-2)}]
        \node at (-1,0) {$=$};
            \node at (0,0) (L) {$\Lambda^\kappa$};
        \node at (2,0) (D) {$\Delta^\kappa_{\chi(e)^{-1}a_j,h}$};
        \draw[->] (L) -- (D);
        \draw[->] (D) --coordinate[pos = 0.5] (a) ++(30:1.5) .. controls +(30:0.75) and +(-0.5,0.5) .. ++(-45:2);
        \draw[->] (D) --coordinate[pos = 0.5] (b) ++(-30:1.5).. controls +(-30:0.75) and +(-0.5,-0.5) .. ++(45:2);
        \node at (a) {\rotatebox{30}{$\blacktriangleright$}};
        \node[above left] at (a) {$e$};
        \end{scope}

        \begin{scope}[shift = {(5,-4)}]
        \node at (-1,0) {$=$};
           \node at (0,0) (L) {$\Lambda^\kappa$};
        \node at (2,0) (D) {$\Delta^\kappa_{a_j,h}$};
        \draw[->] (L) --coordinate[pos = 0.5] (a) (D);
        \draw[->] (D) -- ++(30:1) .. controls +(30:0.75) and +(-0.5,0.5) .. ++(-45:1.5);
        \draw[->] (D) -- ++(-30:1).. controls +(-30:0.75) and +(-0.5,-0.5) .. ++(45:1.5);
        \node at (a) {$\blacktriangleright$};
        \node[above] at (a) {$e$};
        \end{scope}
    \end{tikzpicture}
\end{center}
    
    What is left to show is a handle slide of a $\kappa$ curve across another one:

    
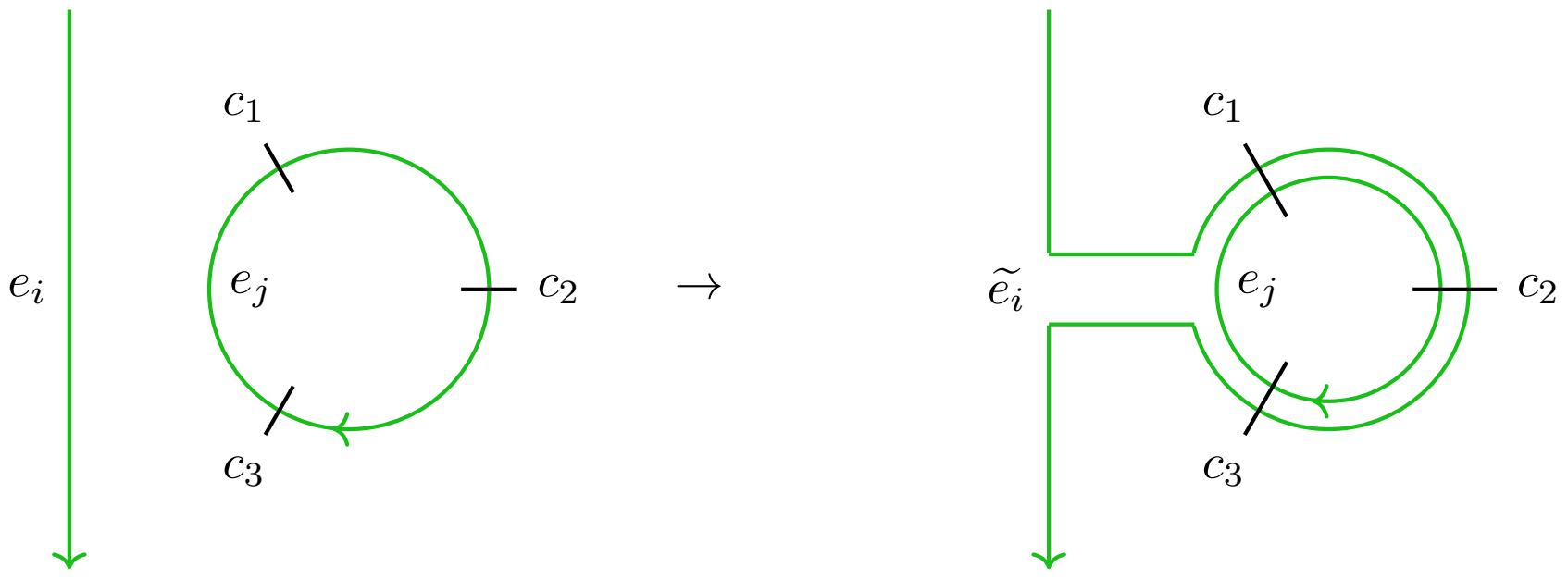
\begin{center}
    \begin{tikzpicture}
        \draw[->,darkgreen, thick] (-2,2) -- (-2,-2);
        \draw[darkgreen, thick, decoration={markings, mark=at position 0.75 with {\arrow{<}}}, postaction={decorate}] (0,0) circle (1cm);
        \foreach \angle in {0,-120,120} {
            \draw[thick] (\angle : 0.8) -- (\angle : 1.2);
        }
        \node at (0 : 1.5) {$c_2$};
        \node at (120 : 1.5) {$c_1$};
        \node at (-120 : 1.5) {$c_3$};
        \node at (-2.3,0) {$e_i$};
        \node at (-0.7,0) {$e_j$};
        \node at (2.5,0) {$\rightarrow$};
        \begin{scope}[shift = {(5,0)}]
        \draw[darkgreen, thick, ->] (0,2) -- (0,-2);
        \begin{scope}[shift = {(2,0)}]
        \draw[darkgreen, thick, decoration={markings, mark=at position 0.75 with {\arrow{<}}}, postaction={decorate}] (0,0) circle (0.8cm);
        \draw[darkgreen, thick] (0,0) circle (1cm);
        \foreach \angle in {0,-120,120} {
            \draw[thick] (\angle : 0.6) -- (\angle : 1.2);
        }
        \node at (0 : 1.5) {$c_2$};
        \node at (120 : 1.5) {$c_1$};
        \node at (-120 : 1.5) {$c_3$};
        \node at (-2.3,0) {$\widetilde{e_i}$};
        \node at (-0.5,0) {$e_j$};
        \draw[fill = white,white] (-2.05,-0.25) rectangle (-0.95,0.25);
        \draw[darkgreen, thick] (-2,-0.25) -- (-0.96,-0.25);
        \draw[darkgreen,thick] (-2,0.25) -- (-0.96,0.25);
        \end{scope}
        \end{scope}
    \end{tikzpicture}
    \end{center}
    
    The following demonstrates invariance.

    
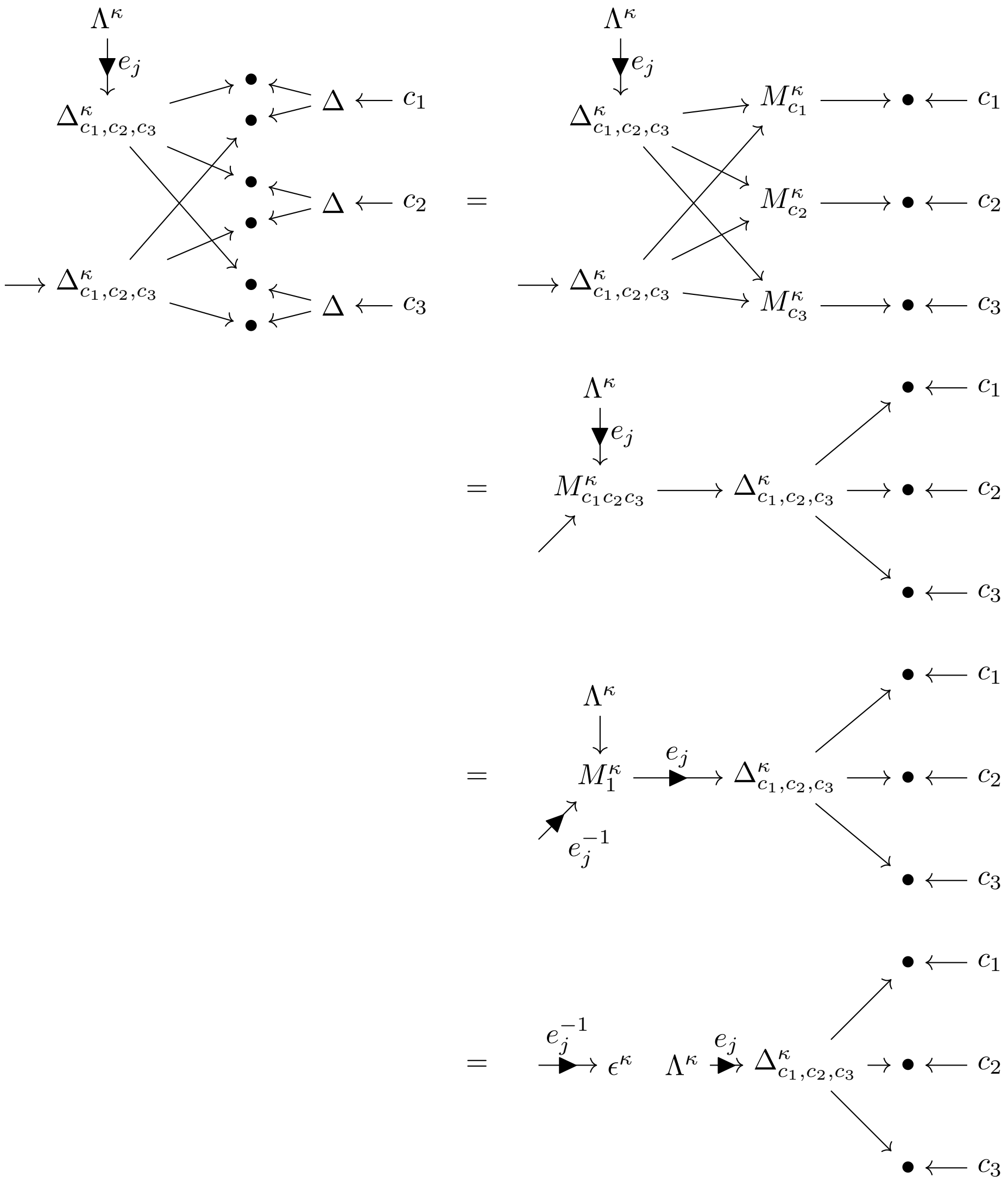
\begin{center}
        \begin{tikzpicture}
            \node at (0.25,1.25) (e) {$\Lambda^{\kappa}$};
            \node at (0.25,0) (DU) {$\Delta^\kappa_{c_1,c_2,c_3}$};
            \node at (0.25,-2) (DL) {$\Delta^\kappa_{c_1,c_2,c_3}$};
            \node at (2,0.5) (BU1) {$\bullet$};
            \node at (2,0) (BU2) {$\bullet$};
            \node at (2,-0.75) (BM1) {$\bullet$};
            \node at (2,-1.25) (BM2) {$\bullet$};
            \node at (2,-2) (BL1) {$\bullet$};
            \node at (2,-2.5) (BL2) {$\bullet$};
            \node at (3,0.25) (DUR) {$\Delta$};
            \node at (3,-1) (DMR) {$\Delta$};
            \node at (3,-2.25) (DBR) {$\Delta$};
            \node at (4,0.25) (c1) {$c_1$};
            \node at (4,-1) (c2) {$c_2$};
            \node at (4,-2.25) (c3) {$c_3$};
            \draw[->] (DU) -- (BU1);
            \draw[->] (DU) -- (BM1);
            \draw[->] (DU) -- (BL1);
            \draw[->] (DL) -- (BU2);
            \draw[->] (DL) -- (BM2);
            \draw[->] (DL) -- (BL2);
            \draw[->] (DUR) -- (BU1);
            \draw[->] (DUR) -- (BU2);
            \draw[->] (DMR) -- (BM1);
            \draw[->] (DMR) -- (BM2);
            \draw[->] (DBR) -- (BL1);
            \draw[->] (DBR) -- (BL2);
            \draw[->] (e) --coordinate[pos=0.5](a) (DU);
            \node at (a) {\rotatebox{-90}{$\blacktriangleright$}};
            \node[right] at (a) {$e_j$};
            \draw[<-] (DL) -- ++(-1.25,0);
            \draw[<-] (DUR) -- (c1);
            \draw[<-] (DMR) -- (c2);
            \draw[<-] (DBR) -- (c3);
            \node at (4.75,-1) {$=$};
            
            \begin{scope}[shift = {(6,0)}]
            \node at (0.5,1.25) (e) {$\Lambda^\kappa$};
            \node at (0.5,0) (DU) {$\Delta^\kappa_{c_1,c_2,c_3}$};
            \node at (0.5,-2) (DL) {$\Delta^\kappa_{c_1,c_2,c_3}$};
            \node at (2.5,0.25) (MU) {$M^\kappa_{c_1}$};
            \node at (2.5,-1) (MM) {$M^\kappa_{c_2}$};
            \node at (2.5,-2.25) (ML) {$M^\kappa_{c_3}$};
            \node at (4,0.25) (BU) {$\bullet$};
            \node at (4,-1) (BM) {$\bullet$};
            \node at (4,-2.25) (BL) {$\bullet$};
            \node at (5,0.25) (c1) {$c_1$};
            \node at (5,-1) (c2) {$c_2$};
            \node at (5,-2.25) (c3) {$c_3$};
            \draw[->] (e) --coordinate[pos=0.5] (a) (DU);
            \node at (a) {\rotatebox{-90}{$\blacktriangleright$}};
            \node[right] at (a) {$e_j$};
            \draw[<-] (DL) -- ++(-1.25,0);
            \draw[<-] (BU) -- (c1);
            \draw[<-] (BM) -- (c2);
            \draw[<-] (BL) -- (c3);
            \draw[<-] (BU) -- (MU);
            \draw[<-] (BM) -- (MM);
            \draw[<-] (BL) -- (ML);
            \draw[->] (DU) -- (MU);
            \draw[->] (DU) -- (MM);
            \draw[->] (DU) -- (ML);
            \draw[->] (DL) -- (MU);
            \draw[->] (DL) -- (MM);
            \draw[->] (DL) -- (ML);
            \end{scope}
            
            \begin{scope}[shift = {(6,-3.5)}]
            \node at (-1.25,-1) {$=$};
            \node at (0.25,0.25) (e) {$\Lambda^\kappa$};
            \node at (0.25,-1) (M) {$M^\kappa_{c_1c_2c_3}$};
            \node at (2.5,-1) (D) {$\Delta^\kappa_{c_1,c_2,c_3}$};
            \node at (4,0.25) (BU) {$\bullet$};
            \node at (4,-1) (BM) {$\bullet$};
            \node at (4,-2.25) (BL) {$\bullet$};
            \node at (5,0.25) (c1) {$c_1$};
            \node at (5,-1) (c2) {$c_2$};
            \node at (5,-2.25) (c3) {$c_3$};
            \draw[->] (e) --coordinate[pos=0.5](a) (M);
            \node at (a) {\rotatebox{-90}{$\blacktriangleright$}};
            \node[right] at (a) {$e_j$};
            \draw[<-] (M) -- ++(-0.75,-0.75);
            \draw[<-] (BU) -- (c1);
            \draw[<-] (BM) -- (c2);
            \draw[<-] (BL) -- (c3);
            \draw[->] (M) -- (D);
            \draw[->] (D) -- (BU);
            \draw[->] (D) -- (BM);
            \draw[->] (D) -- (BL);
            \end{scope}
            
            \begin{scope}[shift = {(6,-7)}]
            \node at (-1.25,-1) {$=$};
            \node at (0.25,0) (e) {$\Lambda^\kappa$};
            \node at (0.25,-1) (M) {$M^\kappa_{1}$};
            \node at (2.5,-1) (D) {$\Delta^\kappa_{c_1,c_2,c_3}$};
            \node at (4,0.25) (BU) {$\bullet$};
            \node at (4,-1) (BM) {$\bullet$};
            \node at (4,-2.25) (BL) {$\bullet$};
            \node at (5,0.25) (c1) {$c_1$};
            \node at (5,-1) (c2) {$c_2$};
            \node at (5,-2.25) (c3) {$c_3$};
            \draw[->] (e) -- (M);
            \draw[<-] (M) --coordinate[pos=0.5](a) ++(-0.75,-0.75);
            \node at (a) {\rotatebox{45}{$\blacktriangleright$}};
            \node[below right] at (a) {$e_j^{-1}$};
            \draw[<-] (BU) -- (c1);
            \draw[<-] (BM) -- (c2);
            \draw[<-] (BL) -- (c3);
            \draw[->] (M) --coordinate[pos=0.5](b) (D);
            \node at (b) {$\blacktriangleright$};
            \node[above] at (b) {$e_j$};
            \draw[->] (D) -- (BU);
            \draw[->] (D) -- (BM);
            \draw[->] (D) -- (BL);
            \end{scope}
            
            \begin{scope}[shift = {(6,-10.5)}]
            \node at (-1.25,-1) {$=$};
            \node at (1.25,-1) (e) {$\Lambda^\kappa$};
            \node at (0.5,-1) (eps) {$\epsilon^\kappa$};
            \node at (2.75,-1) (D) {$\Delta^\kappa_{c_1,c_2,c_3}$};
            \node at (4,0.25) (BU) {$\bullet$};
            \node at (4,-1) (BM) {$\bullet$};
            \node at (4,-2.25) (BL) {$\bullet$};
            \node at (5,0.25) (c1) {$c_1$};
            \node at (5,-1) (c2) {$c_2$};
            \node at (5,-2.25) (c3) {$c_3$};
            \draw[<-] (eps) --coordinate[pos=0.5](a) ++(-1,0);
            \node at (a) {$\blacktriangleright$};
            \node[above] at (a) {$e_j^{-1}$};
            \draw[<-] (BU) -- (c1);
            \draw[<-] (BM) -- (c2);
            \draw[<-] (BL) -- (c3);
            \draw[->] (e) --coordinate[pos=0.5](b) (D);
            \node at (b) {$\blacktriangleright$};
            \node[above] at (b) {$e_j$};
            \draw[->] (D) -- (BU);
            \draw[->] (D) -- (BM);
            \draw[->] (D) -- (BL);
            \end{scope}
        \end{tikzpicture}
    \end{center}
    where here we use an unmarked $\Delta$ to mean $\Delta^\alpha_b$ or $\Delta^\beta_b$ for some $b$ which makes sense in its context.
\end{proof}

\section{Invariants of homotopy 2-type}
\label{sec:Homotopy2TypeInvariant}

In this section, we prove invariance of the homotopy 2-type of closed oriented 4-manifolds presented via trisection diagrams with a pointed map to $B\chi$. Let $\chi:E\to G$ be a crossed module. For the purposes of this paper, a \emph{pointed flat principal $\chi$-bundle} is a triple $(X,x,p)$ consisting of a pointed closed oriented 4-manifold $(X,x)$ and a map $p: (X,x)\to (B_\chi,*)$. By Theorem \ref{thm:classifycrossedmodules}, this corresponds to a map $f:\Pi_2(X,X^1)\to \chi$. By the discussion in Section \ref{sec:topology}, this map is comprised of two maps $f_2:\pi_2(X,X^1,x)\to E$ and $f_1:\pi_1(X^1,x)\to G$ satisfying compatibility.

Note that the pair $(f_2,f_1)$ associates to any pointed flat principal $\chi$-bundle a $\chi$-colored trisection diagram and any $\chi$-colored trisection diagram represents a unique map $\Pi_2(X,X^1)\to \chi$ by the universal property of the free crossed module and the conditions on a $\chi$-coloring.

\begin{thm}\label{thm:flatbundleinvariance}
    Let $\chi:E\to G$ be a crossed module. Let $\mcal H = (H^\alpha,H^\beta,H^\kappa,\langle\_\rangle^{\kappa,\beta},\langle\_\rangle^{\alpha,\beta},\langle\_\rangle^{\alpha,\kappa})$ be an involutory Hopf $\chi$-triplet of finite type over $\Bbbk$. Let $\Lambda^\alpha$ be a right $\chi$-cointegral for $H^\alpha$ and let $\Lambda^\beta$ and $\Lambda^\kappa$ be right cointegrals for the Hopf algebras $H^\beta_1$ and $H^\kappa_1$, respectively. Set $\Lambda = (\Lambda^\alpha,\Lambda^\beta,\Lambda^\kappa)$. Then the number $Z((X,x,\bullet);\chi;\mcal H,\Lambda)$ is an invariant of the homotopy class of maps $f:(X,x)\to (B_\chi,*)$, i.e. $Z(\bullet;\chi;\mcal H,\Lambda)$ is an invariant of pointed flat principal $\chi$-bundles.
\end{thm}

\begin{proof}
    By Theorem \ref{thm:classifycrossedmodules}, we only need to prove invariance for homotopy classes of maps $(X,x)\to (B\chi,*)$. Let $(f_2,f_1):\Pi_2(X^2,X^1)\to \chi$ and $(f'_2,f'_1):\Pi_2(X^2,X^1)\to \chi$ be homotopic maps. Then there is a map $H:\pi_1(X^1,x)\to E$ satisfying
    \begin{itemize}
        \item $H(ab) = H(a)({}^{f_1(a)} H(b))$
        \item $f'_1(a) = \chi(H(a))f_1(a)$
        \item $f'_2(D) = H(\partial_2(D))f_2(D)$
    \end{itemize}
    for each $a,b\in \pi_1(X^1,x)$ and $D\in \pi_2(X,X^1,x)$.

    Consider $\alpha_i$ colored by $f'_1(\alpha_i)$. Then the corresponding portion of the tensor network is

    
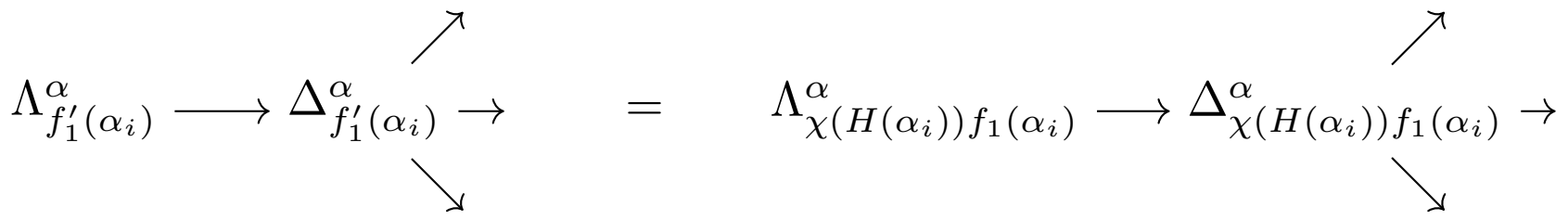
\begin{center}
        \begin{tikzpicture}
            \node (Lambda) at (0,0) {$\Lambda^\alpha_{f_1'(\alpha_i)}$};
            \node (D) at (2,0) {$\Delta^\alpha_{f_1'(\alpha_i)}$};
            \draw[->] (Lambda) -- (D);
            \draw[->] (D) -- ++(45:1);
            \draw[->] (D) -- ++(0:1);
            \draw[->] (D) -- ++(-45:1);

            \node at (4,0) {$=$};

            \begin{scope}[shift = {(6,0)}]
                \node (Lambda) at (0,0) {$\Lambda^\alpha_{\chi(H(\alpha_i))f_1(\alpha_i)}$};
            \node (D) at (3,0) {$\Delta^\alpha_{\chi(H(\alpha_i))f_1(\alpha_i)}$};
            \draw[->] (Lambda) -- (D);
            \draw[->] (D) -- ++(45:1);
            \draw[->] (D) -- ++(0:1.5);
            \draw[->] (D) -- ++(-45:1);
            \end{scope}
        \end{tikzpicture}
    \end{center}

    Since $\Lambda^\alpha$ is a $\chi$-integral, we have that $\phi_{f_1(\alpha_1),H(\alpha_i)}\Lambda^\alpha_{f_1(\alpha_i)} = \Lambda^\alpha_{\chi(H(\alpha_i))f_1(\alpha_i)}$. Then, since $H^\alpha$ is a Hopf $\chi$-algebra, then this tensor is equal to the tensor

    
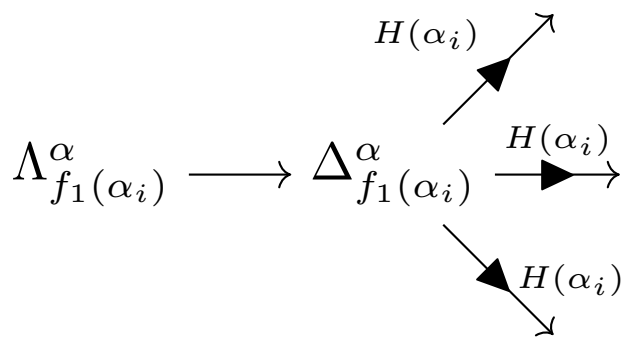
\begin{center}
        \begin{tikzpicture}
            \node (Lambda) at (0,0) {$\Lambda^\alpha_{f_1(\alpha_i)}$};
            \node (D) at (2,0) {$\Delta^\alpha_{f_1(\alpha_i)}$};
            \draw[->] (Lambda) -- (D);
            \draw[->] (D) --coordinate[pos=0.5] (a) ++(45:1.5);
            \draw[->] (D) --coordinate[pos=0.5] (b) ++(0:1.5);
            \draw[->] (D) --coordinate[pos=0.5] (c) ++(-45:1.5);
            \node at (a) {\rotatebox{45}{$\blacktriangleright$}};
            \node at (b) {\rotatebox{0}{$\blacktriangleright$}};
            \node at (c) {\rotatebox{-45}{$\blacktriangleright$}};
            \node[above left] at (a) {\tiny{$H(\alpha_i$)}};
            \node[above] at (b) {\tiny{$H(\alpha_i$)}};
            \node[right] at (c) {\tiny{$H(\alpha_i$)}};
        \end{tikzpicture}   
    \end{center}

    Consider now $\beta_j$. Then it is uncolored, but let's suppose while traversing $\beta_j$ we encounter a positive crossing with $\alpha_i$. Then the comultiplication in the corresponding tensor network is $\Delta^\beta_{b_1,\dots , f_1'(\alpha_i),\dots ,b_{n_j}}$. Since $f_1'(\alpha_i) = \chi(H(\alpha_i))$, $H^\beta$ is a Hopf $\chi$-coalgebra, and since the product $b_1\cdots f_1'(\alpha_i)\cdots b_n$ is 1, then (as a representative example, treated locally for the intersection with $\alpha_i$)

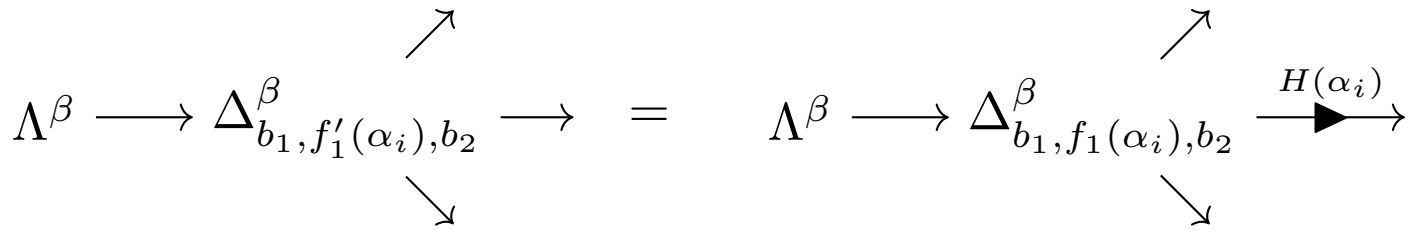
    \begin{center}
    \begin{tikzpicture}
        \node (Lambda) at (0,0) {$\Lambda^\beta$};
            \node (D) at (2,0) {$\Delta^\beta_{b_1,f_1'(\alpha_i),b_2}$};
            \draw[->] (Lambda) -- (D);
            \draw[->] (D) -- ++(45:1);
            \draw[->] (D) -- ++(0:1.5);
            \draw[->] (D) -- ++(-45:1);

            \node at (4,0) {$=$};

            \begin{scope}[shift = {(5,0)}]
                \node (Lambda) at (0,0) {$\Lambda^\beta$};
            \node (D) at (2,0) {$\Delta^\beta_{b_1,f_1(\alpha_i),b_2}$};
            \draw[->] (Lambda) -- (D);
            \draw[->] (D) -- ++(45:1);
            \draw[->] (D) --coordinate[pos = 0.5] (a) ++(0:2);
            \draw[->] (D) -- ++(-45:1);
            \node at (a) {$\blacktriangleright$};
            \node[above] at (a) {\tiny{$H(\alpha_i)$}};
            \end{scope}
    \end{tikzpicture}
    \end{center}

    where the other strands may also be affected depending on the color encountered.

    Finally, consider $\kappa_k$ colored by $f_2'(\kappa_k)$. Suppose for the sake of simplicity $\kappa_k$ crosses $\alpha_1$ then a $\beta$ curve, then $\alpha_2$, all positively. Then the corresponding portion of the tensor network is

    
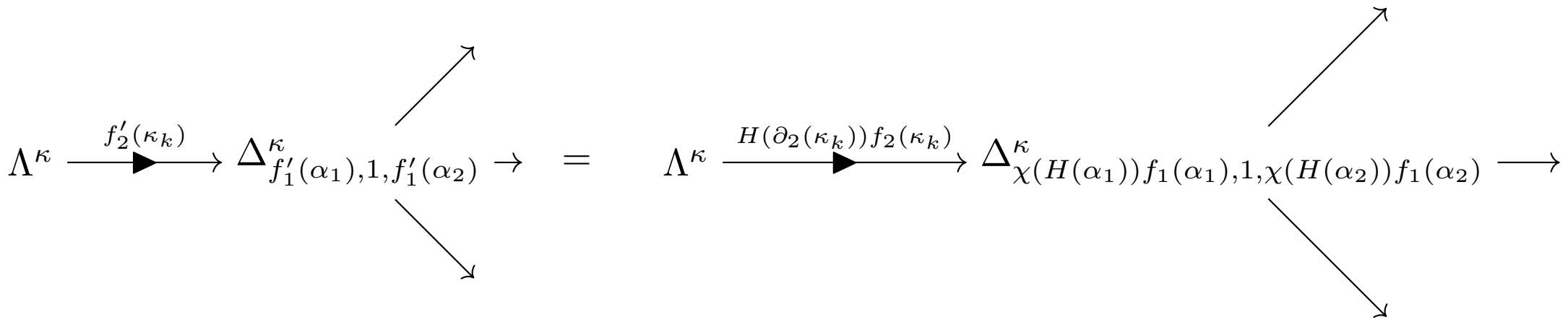
\begin{center}
        \begin{tikzpicture}
            \node (Lambda) at (0,0) {$\Lambda^\kappa$};
            \node (D) at (3,0) {$\Delta^\kappa_{f_1'(\alpha_1),1,f_1'(\alpha_2)}$};
            \draw[->] (Lambda) --coordinate[pos = 0.5] (a) (D);
            \draw[->] (D) -- ++(45:1.5);
            \draw[->] (D) -- ++(0:1.5);
            \draw[->] (D) -- ++(-45:1.5);
            \node at (a) {$\blacktriangleright$};
            \node[above] at (a) {\tiny{$f_2'(\kappa_k)$}};

            \node at (5,0) {$=$};

            \begin{scope}[shift = {(6,0)}]
                \node (Lambda) at (0,0) {$\Lambda^\kappa$};
            \node (D) at (5,0) {$\Delta^\kappa_{\chi(H(\alpha_1))f_1(\alpha_1),1,\chi(H(\alpha_2))f_1(\alpha_2)}$};
            \draw[->] (Lambda) --coordinate[pos = 0.5] (a) (D);
            \draw[->] (D) -- ++(45:2);
            \draw[->] (D) -- ++(0:3);
            \draw[->] (D) -- ++(-45:2);
            \node at (a) {$\blacktriangleright$};
            \node[above] at (a) {\tiny{$H(\partial_2(\kappa_k))f_2(\kappa_k)$}};
            \end{scope}
        \end{tikzpicture}
    \end{center}

    Note that $\partial_2(\kappa_k) = \alpha_1\alpha_2$ in this case. Then since $H^\kappa$ is a Hopf $\chi$-coalgebra, this tensor is

    
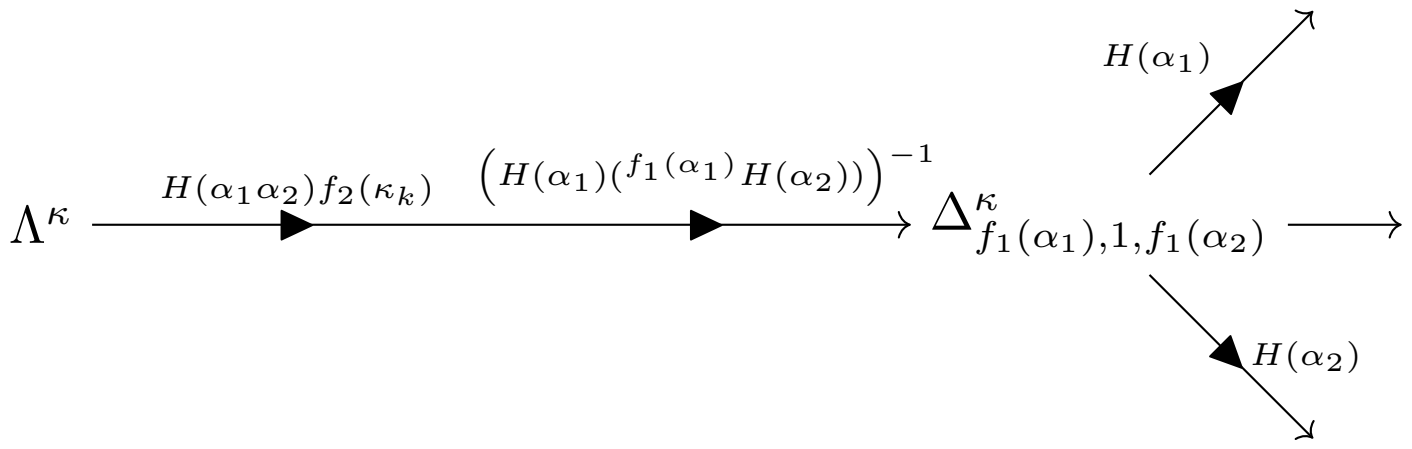
\begin{center}
        \begin{tikzpicture}
            \node (Lambda) at (0,0) {$\Lambda^\kappa$};
            \node (D) at (7,0) {$\Delta^\kappa_{f_1(\alpha_1),1,f_1(\alpha_2)}$};
            \draw[->] (Lambda) --coordinate[pos = 0.25] (a) coordinate[pos = 0.75] (b) (D);
            \draw[->] (D) --coordinate[pos = 0.5] (c) ++(45:2);
            \draw[->] (D) -- ++(0:2);
            \draw[->] (D) --coordinate[pos = 0.5] (d) ++(-45:2);
            \node at (a) {$\blacktriangleright$};
            \node[above] at (a) {\tiny{$H(\alpha_1\alpha_2)f_2(\kappa_k)$}};
            \node at (b) {$\blacktriangleright$};
            \node[above] at (b) {\tiny{$\left (H(\alpha_1)({}^{f_1(\alpha_1)}H(\alpha_2))\right )^{-1}$}};
            \node at (c) {\rotatebox{45}{$\blacktriangleright$}};
            \node at (d) {\rotatebox{-45}{$\blacktriangleright$}};
            \node[above left] at (c) {\tiny{$H(\alpha_1)$}};
            \node[right] at (d) {\tiny{$H(\alpha_2)$}};
        \end{tikzpicture}
    \end{center}

    Then, since $H$ is a homotopy, we have that $\left (H(\alpha_1){}^{f_1(\alpha_1)}H(\alpha_2)\right )^{-1} = H(\alpha_1\alpha_2)^{-1}$, which cancels with the one on the left. This leaves the tensor
    
    
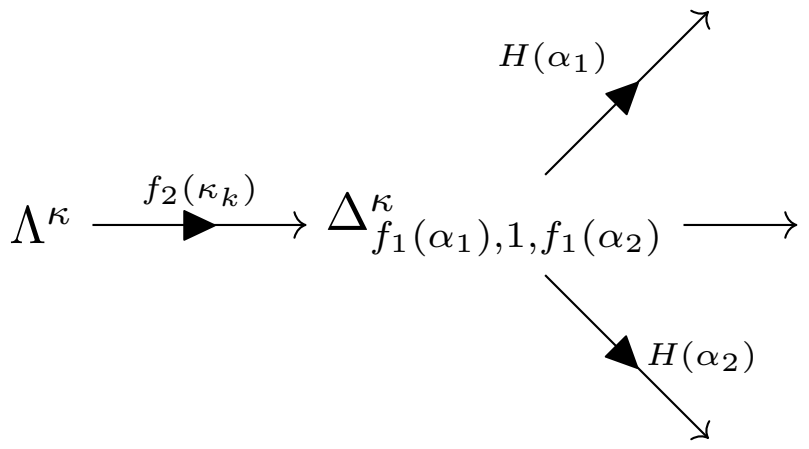
\begin{center}
        \begin{tikzpicture}
            \node (Lambda) at (0,0) {$\Lambda^\kappa$};
            \node (D) at (3,0) {$\Delta^\kappa_{f_1(\alpha_1),1,f_1(\alpha_2)}$};
            \draw[->] (Lambda) --coordinate[pos = 0.5] (a) (D);
            \draw[->] (D) --coordinate[pos = 0.5] (c) ++(45:2);
            \draw[->] (D) -- ++(0:2);
            \draw[->] (D) --coordinate[pos = 0.5] (d) ++(-45:2);
            \node at (a) {$\blacktriangleright$};
            \node[above] at (a) {\tiny{$f_2(\kappa_k)$}};
            \node at (c) {\rotatebox{45}{$\blacktriangleright$}};
            \node at (d) {\rotatebox{-45}{$\blacktriangleright$}};
            \node[above left] at (c) {\tiny{$H(\alpha_1)$}};
            \node[right] at (d) {\tiny{$H(\alpha_2)$}};
        \end{tikzpicture}
    \end{center}

    To finish the proof, notice that in every case, we have the tensor network from the coloring $(f_1,f_2)$ except that at each crossing with $\alpha_i$ for $i = 1,\dots ,g$, we have the tensor

    
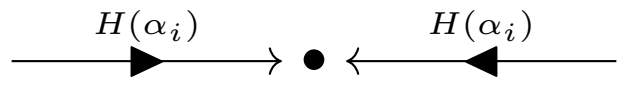
\begin{center}
        \begin{tikzpicture}
            \node (B) at (0,0) {$\bullet$};
            \draw[->] (-2,0) --coordinate[pos = 0.5] (a) (B);
            \draw[->] (2,0) --coordinate[pos = 0.5] (b) (B);
            \node at (a) {$\blacktriangleright$};
            \node[above] at (a) {\tiny{$H(\alpha_i)$}};
            \node at (b) {$\blacktriangleleft$};
            \node[above] at (b) {\tiny{$H(\alpha_i)$}};
        \end{tikzpicture}
    \end{center}

    Recall that for a Hopf $\chi$-doublet $(H,H',\langle\_\rangle)$, the bilinear form defines a Hopf $\chi$-coalgebra morphism $H\to (H')^{*,\mathrm{cop}}$. Recall that $\phi^{\mathrm{cop}}_{g,e} = \phi_{g^{-1},{}^{g^{-1}}e^{-1}}$ so that passing the $H(\alpha_i)$ across the bilinear pairing yields 

    
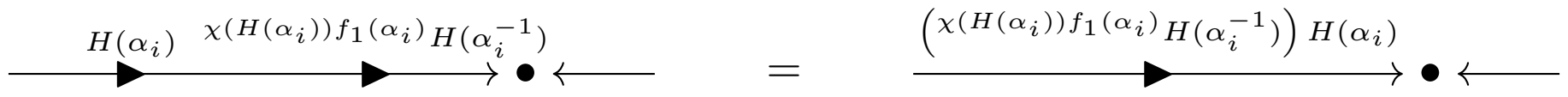
\begin{center}
        \begin{tikzpicture}
            \node (B) at (0,0) {$\bullet$};
            \draw[->] (-4,0) --coordinate[pos = 0.25] (a) coordinate[pos = 0.75] (b) (B);
            \draw[->] (1,0) -- (B);
            \node at (a) {$\blacktriangleright$};
            \node[above] at (b) {\tiny{${}^{\chi(H(\alpha_i))f_1(\alpha_i)}H(\alpha_i^{-1})$}};
            \node at (b) {$\blacktriangleright$};
            \node[above] at (a) {\tiny{$H(\alpha_i)$}};

            \node at (2,0) {$=$};

            \begin{scope}[shift = {(7,0)}]
                \node (B) at (0,0) {$\bullet$};
            \draw[->] (-4,0) --coordinate[pos = 0.5] (a)(B);
            \draw[->] (1,0) -- (B);
            \node at (a) {$\blacktriangleright$};
            \node[above] at (a) {\tiny{$\left ({}^{\chi(H(\alpha_i))f_1(\alpha_i)}H(\alpha_i^{-1})\right )H(\alpha_i)$}};
            \end{scope}
        \end{tikzpicture}
    \end{center}

    This is the identity because \[\left ({}^{\chi(H(\alpha_i))f_1(\alpha_i)}H(\alpha_i^{-1})\right )H(\alpha_i) = H(\alpha_i)({}^{f_1(\alpha_i)} H(\alpha_i^{-1})) H(\alpha_i)^{-1} H(\alpha_i)\] and $H$ is a homotopy.

    Thus coloring by $(f_2',f_1')$ gives the same quantity as coloring by $(f_2,f_1)$, proving invariance under pointed homotopy classes of maps $\Pi_2(X,X^1)\to \chi$. 
\end{proof}

\section{Invariants of flat bundles over 3-manifolds}
\label{sec:3man}

The notion of a Hopf $\chi$-doublet of Hopf $\chi$-coalgebras can be used to define invariants of flat crossed-module bundles over 3-manifolds as in \cite{sozer2026quantum}. 

Given a closed connected oriented 3-manifold $M$ presented as an oriented pointed Heegaard diagram $(\Sigma,\alpha,\beta)$, $\pi_1(M^1,*)$ has a presentation given by the free group on $\{\alpha_1,\dots ,\alpha_g\}$. The $\beta$ curves generate $\Pi_2(X^2,X^1)$ with boundary map given by the words $w^\beta_i$ defined by traversing $\beta_i$ along its orientation from its base point and recording signed intersections with $\alpha$. In \cite{sozer2026quantum}, the authors present an algorithm to find the attaching 3-handle relations which we do not review here.

Let $(H,H',\langle\_\rangle)$ be a Hopf $\chi$-doublet and suppose $\Lambda$ is a $\chi$-cointegral for $H$ and $\Lambda'$ is a cointegral for $H'$. To define an invariant of flat principal $\chi$-bundles, we use $(f_2,f_1)$ to $\chi$-color the Heegaard diagram $(\Sigma,\alpha,\beta)$, and then to each $\alpha_i$, setting $f_1(\alpha_i) = a_i$, assign the tensor

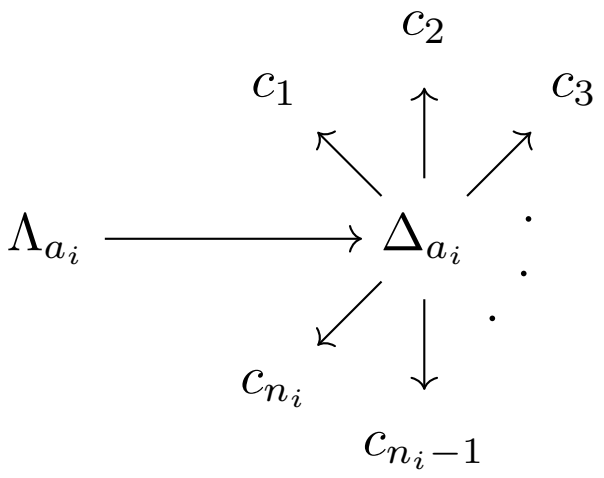
\begin{center}
    \begin{tikzpicture}
        \node at (0,0) (D) {$\Delta_{a_i}$};
        \foreach \angle in {-135, -90,45,90,135} {
            \draw[->] (\angle:0.4) -- (\angle:1);
        }
        \node at (135:1.4) {$c_1$};
        \node at (90:1.4) {$c_2$};
        \node at (45:1.4) {$c_3$};
        \node at (-90:1.4) {$c_{n_i-1}$};
        \node at (-135:1.4) {$c_{n_i}$};
        \foreach \angle in {10, -20, -50} {
            \node at (\angle:0.7) {$\cdot$};
        }
        \node at (-2.5,0) (L) {$\Lambda_{a_i}$};
        \draw[->] (L) -- (D);
    \end{tikzpicture}
\end{center}
where $c_k$ is the $k$th crossing encountered by traversing $\alpha_i$ from the base point along its orientation.

To each $\beta_j$ colored by $e_j\in E$, say, assign the tensor
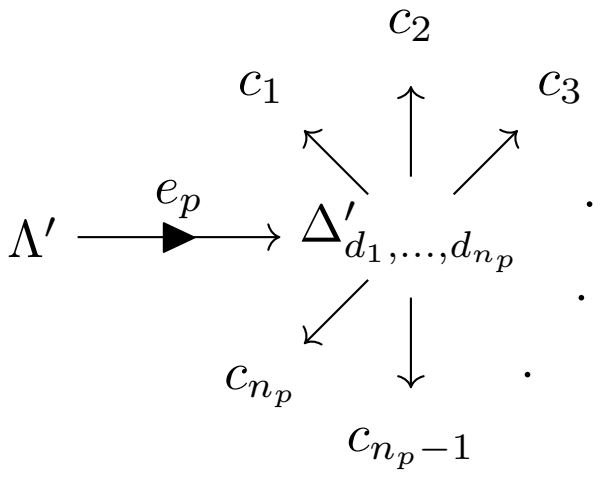
\begin{center}
    \begin{tikzpicture}
        \node at (0,0) (D) {$\Delta'_{d_1,\dots ,d_{n_p}}$};
        \foreach \angle in {-135, -90,45,90,135} {
            \draw[->] (\angle:0.4) -- (\angle:1);
        }
        \node at (135:1.4) {$c_1$};
        \node at (90:1.4) {$c_2$};
        \node at (45:1.4) {$c_3$};
        \node at (-90:1.4) {$c_{n_p-1}$};
        \node at (-135:1.4) {$c_{n_p}$};
        \foreach \angle in {10, -20, -50} {
            \node at (\angle:1.2) {$\cdot$};
        }
        \node at (-2.5,0) (L) {$\Lambda'$};
        \draw[->] (L) --coordinate[pos=0.5](a) (D);
        \node at (a) {$\blacktriangleright$};
        \node[above] at (a) {$e_p$};
    \end{tikzpicture}
\end{center}
where $c_k$ is the $k$th crossing encountered by traversing $\beta_j$ from the basepoint along its orientation, and if $c_k$ is a crossing with $\alpha_l$, then $d_k = a_l^{\nu}$ where $\nu = 1$ if $c_k$ is a positive crossing, and $\nu = -1$ if $c_k$ is a negative crossing.

After contracting using the bilinear form and antipodes as needed as in Section \ref{sec:ColoredDiagramInvariants}, we obtain a number in $\Bbbk$. Normalizing by $\langle \Lambda_1,\Lambda'\rangle^{-g}$ yields an invariant of flat principal $\chi$-bundles on 3-manifolds.

When the Hopf $\chi$-doublet is given by $(H^{*,\mathrm{cop}},H,\langle\_\rangle)$ for a Hopf $\chi$-coalgebra $H$, where the bilinear form is induced by the identity $H^{*,\mathrm{cop}}\to H^{*,\mathrm{cop}}$, then we obtain the invariant $K_H(M,f)$ defined in \cite{sozer2026quantum}.

\section{Examples}
\label{sec:Examples}

Let $\chi = (E\to 1)$ and define the following Hopf $\chi$-coalgebra. Let $G$ be a finite group and let $\omega:E\times G\to \Bbbk^\times$ be a bicharacter. Recall the group algebra $\Bbbk[G]$ with basis $\{g\}_{g\in G}$. Then define a $\chi$-action by $\phi_e(g) = \omega(e,g)g$. Denote this Hopf $\chi$-coalgebra by $\Bbbk^\omega[G]$.

Now consider three abelian groups $G$, $G'$, and $G''$ with group homomorphisms $\phi':G'\to G$, $\phi'':G''\to G$, and $\psi:G'\to G''$ such that $\phi''\circ \psi = \phi'$.

Let $\omega:E\times G\to \Bbbk^\times$, $\omega':E\times G'\to \Bbbk^\times$, and $\omega'':E\times G''\to \Bbbk^\times$ be bicharacters such that $\omega(\Id,\phi') = \omega'$ and $\omega(\Id,\phi'') = \omega''$. 

Write $G\cong \mbb Z/n_1\mbb Z \times \cdots \times \mbb Z/n_r\mbb Z$ and pick a primitive $n_i$-th root of unity $\zeta_i\in \mbb k$ for each $i$. Recall that the dual group algebra $\Bbbk[G]^*$ has basis $\{e_g\}_{g\in G}$ and there is an isomorphism (the Fourier transform) $\mcal F:\Bbbk[G]\to \Bbbk[G]^*$ given by \[\mcal F(x=(x_1,\dots ,x_r)) = \sum_{g=(g_1,\dots ,g_r)\in G} \left (\prod_{i=1}^r \zeta_i^{x_ig_i}\right ) e_g\]

Define the following pairings \[\langle\_\rangle^{\omega,\omega'}: \Bbbk^\omega[G]^*\times \Bbbk^{\omega'}[G'] \to \Bbbk\]
\[\langle\_\rangle^{\omega,\omega''}: \Bbbk^\omega[G]^*\times \Bbbk^{\omega''}[G''] \to \Bbbk\]
\[\langle\_\rangle^{\omega'',\omega'}: \Bbbk^\omega[G'']\times \Bbbk^{\omega'}[G'] \to \Bbbk\] as follows.

\[\langle e_x, y'\rangle^{\omega,\omega'} = \delta_x^{\phi'(y')}\]
\[\langle e_x, y''\rangle^{\omega,\omega''} = \delta_x^{\phi''(y'')}\]
\[\langle x'', y'\rangle^{\omega'',\omega'} = \mcal F(x'')(\psi(y'))\]

Since each of these is comprised only of group homomorphisms, they form Hopf $1$-doublets/ Hopf $1$-pairs, i.e. Hopf doublets. The condition that $\omega(\Id,\phi') = \omega'$ and $\omega(\Id,\phi'') = \omega''$ guarantees that the bilinear pairings $\langle\_\rangle^{\omega,\omega'}$ and $\langle\_\rangle^{\omega,\omega''}$ are compatible with the $\chi$-action. Hence these structures form Hopf $\chi$-doublets/ Hopf $\chi$-pairs, respectively.

\begin{lem}
    The tuple $(\Bbbk^\omega[G]^*, \Bbbk^{\omega'}[G'], \Bbbk^{\omega''}[G''], \langle\_\rangle^{\omega,\omega'}, \langle\_\rangle^{\omega,\omega''}, \langle\_\rangle^{\omega'',\omega'})$ forms a Hopf $\chi$-triplet.
\end{lem}

\begin{proof}
    We just need to check that the equality in part (b) of Lemma \ref{fundlemoftriplets_lem} is satisfied. The left-hand side evaluated at $(x'' \otimes x')$ and post-evaluated at $e_x$ yields 
    \[\mcal F(x'')(\psi(x')) \sum_{\substack{h,k\in G\\ hk = x}}\langle e_h, (x')^{-1}\rangle^{\omega,\omega'} \langle e_k,x''\rangle^{\omega,\omega''}\]
    which is equal to \[\sum_{\substack{h,k\in G\\ hk = x}} \delta_h^{\phi'(x')^{-1}} \delta_k^{\phi''(x'')}\]

    The right-hand side evaluated at the same thing yields
    \[\mcal F((x'')^{-1})(\psi((x')^{-1}))\sum_{\substack{h,k\in G\\hk = x^{-1}}}\langle e_h, x'\rangle^{\omega,\omega'}\langle e_k,(x'')^{-1}\rangle^{\omega,\omega''}\]
    which is equal to the left-hand side (because $G$ is abelian) and all structures come from group homomorphisms.
\end{proof}

A $\chi$-cointegral for $\Bbbk^\omega[G]^*$ is uniquely determined by $\Lambda_1 = e_1$. Cointegrals for $\Bbbk^{\omega'}[G]$ and $\Bbbk^{\omega'}[G]$ are $\Lambda' = \sum_{g'\in G'}g'$ and $\Lambda'' = \sum_{g''\in G''}g''$, respectively.

Computing $\langle T_{\mathrm{st}}\rangle^\chi_{\mcal H, \Lambda}$ yields 

\begin{align*}
    \langle T_{\mathrm{st}}\rangle^\chi_{\mcal H,\Lambda} &= \langle (\Lambda_1)^{(1)}, \Lambda'\rangle^{\omega,\omega'} \langle (\Lambda_1)^{(2)},\Lambda''\rangle^{\omega,\omega''} \langle \Lambda'',(\Lambda')^{(1)}\rangle ^{\omega'',\omega'}\langle \Lambda_1 ,(\Lambda')^{(2)}\rangle^{\omega,\omega'} \langle \Lambda_1,(\Lambda'')^{(1)}\rangle^{\omega,\omega''}\langle (\Lambda'')^{(2)},\Lambda'\rangle^{\omega'',\omega}\\
    &= \sum_{\substack{h,k\in G\\ hk=1\\g_1',g_2',g_3'\in G'\\g_1'',g_2'',g_3''\in G''}} \langle e_h,g_1'\rangle^{\omega,\omega'}\langle e_k, g_1''\rangle^{\omega,\omega''}\langle g_2'',g_2'\rangle^{\omega'',\omega'}\langle e_1,g_2'\rangle^{\omega,\omega'}\langle e_1,g_3''\rangle^{\omega,\omega''}\langle g_3'',g_3'\rangle^{\omega'',\omega'}\\
    &= \sum_{\substack{h,k\in G\\ hk=1\\g_1',g_2',g_3'\in G'\\g_1'',g_2'',g_3''\in G''}}\mcal F(g_2'')(\psi(g_2')) \mcal F(g_3'')(\psi(g_3')) \delta_h^{\phi'(g_1')} \delta_k^{\phi''(g_1'')}  \delta_1^{\phi'(g_2')} \delta_1^{\phi''(g_3'')}\\
    &= \#\{g_1',g_1'' ~|~ \phi'(g_1')\phi''(g_1') = 1\} \cdot \sum_{\substack{g_2',g_3'\in G'\\g_2'',g_3''\in G''}}\mcal F(g_2'')(\psi(g_2')) \mcal F(g_3'')(\psi(g_3'))  \delta_1^{\phi'(g_2')} \delta_1^{\phi''(g_3'')}\\
\end{align*}

Recall that since $\mcal F$ defines a non-degenerate bilinear form, we have that non-degeneracy implies $\sum_{g''}\mcal F(g'')(h) = |G''|$ when $h = 1$ and is 0 otherwise. So we have a copy of $|G''|$ whenever $\psi(g_2') = 1$ and nothing otherwise. When $\psi(g_2') = 1$, we automatically have $\phi'(g_2') = 1$, so we get

\[\#\{g_1',g_1'' ~|~ \phi'(g_1')\phi''(g_1') = 1\} \cdot |G''| \cdot |\mathrm{ker}(\psi)|\sum_{\substack{g_3'\in G'\\ g_3''\in G''}} \mcal F(g_3'')(\psi(g_3'))\delta_1^{\phi''(g_3'')}\]

Note that if $\psi:G'\to G''$ is an isomorphism, then this becomes

\[\#\{g_1',g_1'' ~|~ \phi'(g_1')\phi''(g_1') = 1\} \cdot |G''| \cdot |\mathrm{ker}(\psi)|\cdot |G'|\]

Now, suppose that $E = G = G' = G'' = \mbb Z/4\mbb Z$ written additively with all $\phi',\phi'',\psi$ the identity maps. Fix an $n\in \{0,1,2,3\}$ and let $\xi = i = \sqrt{-1}$. Let $\omega(e,g) = i^{e\cdot g}$. Then we must have $\omega''(e,g'') = i^{ e\cdot g''}$.

Then $\langle T_{\mathrm{st}}\rangle^{\chi}_{\mcal H,\Lambda} = 4\cdot 4 \cdot 1\cdot 4 = 64$ and $z^3 - 64$ has a root $4$ which is always nonzero when $\Bbbk$ has characteristic $p\neq 2$.

Consider now the following trisection diagram for $X = \mbb{CP}^2$:

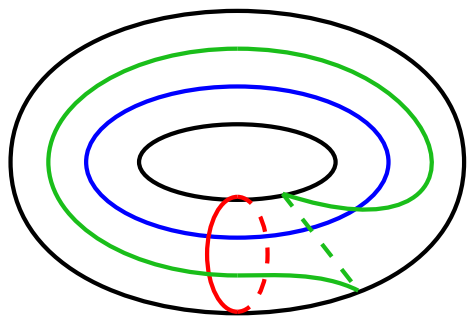
\begin{center}
        \begin{tikzpicture}
        \draw[closed, thick] (0,0) to[curve through = {(1.5,-1) ..  (3,0) .. (1.5,1)}] (0,0);
        \draw[thick] (1.5,0) ellipse (0.65 and 0.25); 
        \draw[blue, thick] (1.5,0) ellipse (1 and 0.5);
        \draw[red, thick] (1.5,-0.23) arc(90:270:0.2 and 0.38);
        \draw[red, thick, dashed] (1.5,-0.23) arc(90:-90:0.2 and 0.38);
        \draw[darkgreen, thick] (1.8,-0.21) .. controls +(1.5,-0.5) and +(1.5,0) .. (1.5,0.75);
        \draw[darkgreen, thick] (1.5,0.75) arc(90:270:1.25 and 0.75);
        \draw[darkgreen, thick] (1.5,-0.75) .. controls +(0.25,0) and +(-0.25,0.125) .. (2.3,-0.85);
        \draw[darkgreen, thick, dashed] (1.8,-0.21) -- (2.3,-0.85);
    \end{tikzpicture}
\end{center}

Using our algorithm, it is easy to see that $\pi_2(X,X^1)$ is generated by a single element $D$ and $\pi_1(X^1,*)$ is trivial. So $\Pi_2(X,X^1) = (\mbb Z \to 1)$ and so principal $(E\to 1)$-bundles are determined by the image of $D$. Say this image is $e$.

The trisection bracket for this diagram is given by the tensor diagram 

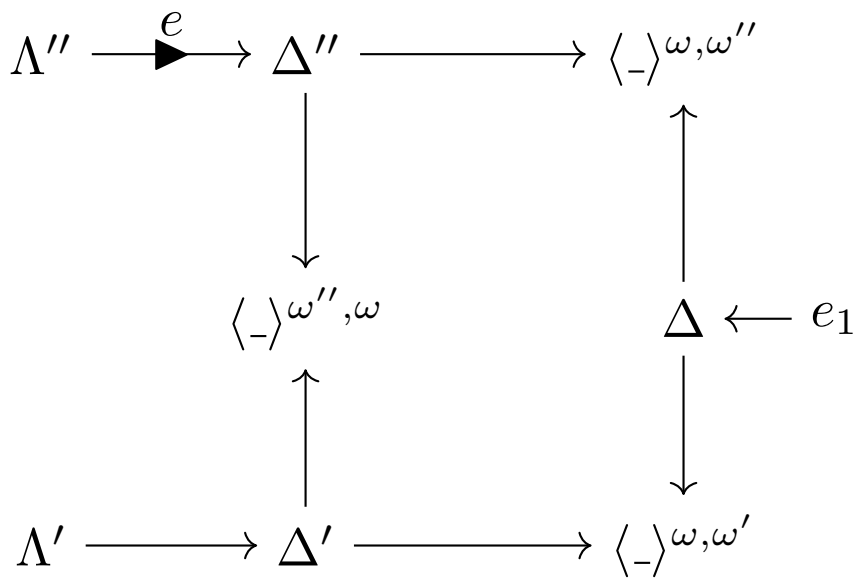
\begin{center}
                \begin{tikzpicture}
                    \node at (-1.25,1.75) (DUL) {$\Delta''$};
                    \node at (-3,1.75) (LUL) {$\Lambda''$};
                    \node at (1.25,1.75) (BUR) {$\langle\_\rangle^{\omega,\omega''}$};
                    \node at (-1.25,0) (BML) {$\langle\_\rangle^{\omega'',\omega}$};
                    \node at (-1.25,-1.5) (DBL) {$\Delta'$};
                    \node at (-3,-1.5) (LBL) {$\Lambda'$};
                    \node at (1.25,-1.5) (BBR) {$\langle\_\rangle^{\omega,\omega'}$};
                    \node at (1.25,0) (DMR) {$\Delta$};
                    \node at (2.25,0) (LMR) {$e_1$};
                    \draw[->] (DUL) -- (BUR);
                    \draw[->] (DUL) -- (BML);
                    \draw[->] (DMR) -- (BUR);
                    \draw[->] (DMR) -- (BBR);
                    \draw[->] (DBL) -- (BML);
                    \draw[->] (DBL) -- (BBR);
                    \draw[<-] (DUL) --coordinate[pos=0.5] (a) (LUL);
                    \draw[<-] (DBL) -- (LBL);
                    \draw[<-] (DMR) -- (LMR);

                    \node at (a) {$\blacktriangleright$};
                    \node[above] at (a) {$e$};
            \end{tikzpicture}
    \end{center}

Which is computed as (now using additive notation)
\begin{align*}
    \langle T(X)\rangle^{\chi}_{\mcal H,\Lambda} &= \sum_{\substack{h,k\in G\\h+k=0\\g'\in G'\\g''\in G''}} \omega(e,g'')\langle g'',g'\rangle^{\omega'',\omega'}\langle e_h,g'\rangle^{\omega,\omega'}\langle e_k,g''\rangle^{\omega,\omega''}\\
    &= \sum_{h+k = 0}i^{ek} i^{hk}\\
    &= 1 + (-1)^e + i^{-e-1} + i^{e-1}
\end{align*}

Thus we have the following values for different bundles:

\begin{center}
    \begin{tabular}{|c|c|}\hline
        $e$ & $\langle T(\mbb{CP}^2)\rangle^{\chi}_{\mcal H,\Lambda}$ \\\hline
        0 & $2-2i$\\\hline
        1 & 0\\\hline
        2 & $2+2i$\\\hline
        3 & 0\\\hline
    \end{tabular}
\end{center}

Hence the invariant is sensitive to the flat bundle structure.

~

\noindent\textbf{Acknowledgments.} The author would like to thank Shawn Cui for helpful discussions.

\bibliographystyle{alpha}

\end{document}